\documentclass[10pt]{article}
\usepackage[a4paper,margin=0.75in]{geometry}
\usepackage{amsmath,amsfonts,amssymb,amsthm,mathtools,bm,enumitem,algorithmic,algorithm}
\usepackage{caption, subcaption,booktabs,graphicx,xcolor}
\usepackage{tikz}
\definecolor{hotpink}{RGB}{255,0,127}

\newcommand{\fergy}[1]{{\color{black}#1}}
\newcommand{\corr}[1]{{\color{black}#1}}

\usepackage[backref=page]{hyperref}
\renewcommand*{\backref}[1]{}
\renewcommand*{\backrefalt}[4]{%
  \ifcase #1 %
    (Not cited.)%
  \or
    (p.~#2.)%
  \else
    (pp.~#2.)%
  \fi
}

\hypersetup{
    colorlinks=true,
    linkcolor=hotpink,
    citecolor=cyan,
    urlcolor=hotpink
}
\usepackage{orcidlink}

\numberwithin{equation}{section}
\theoremstyle{plain}
\newtheorem{theorem}{Theorem}[section]
\newtheorem{proposition}[theorem]{Proposition}
\newtheorem{lemma}[theorem]{Lemma}
\newtheorem{corollary}[theorem]{Corollary}
\theoremstyle{definition}
\newtheorem{definition}[theorem]{Definition}
\newtheorem{assumption}[theorem]{Assumption}
\newtheorem{hypothesis}[theorem]{Hypothesis}
\newtheorem{remark}[theorem]{Remark}
\newtheorem{example}[theorem]{Example}

\newcommand{\topgrad}{\mathsf{TG}}
\newcommand{\RR}{\mathbb{R}}
\newcommand{\ii}{\mathrm{i}}
\newcommand{\Bstar}{B^{\star}}
\newcommand{\calB}{\mathcal B}
\newcommand{\calA}{\mathcal A}
\newcommand{\interval}{I}
\newcommand{\eps}{\varepsilon}
\newcommand{\ueps}{u^{\varepsilon}}
\newcommand{\weps}{w^{\varepsilon}}
\newcommand{\reps}{r^{\varepsilon}}
\DeclareMathOperator*{\argmin}{arg\,min}

\title{A CCBM-based topological sensitivity method for the detection and reconstruction of small Dirichlet obstacles in a scalar wave equation}

\author{
L.~Afraites\thanks{Lekbir Afraites, LM2I, FST, Universit\'{e} Sultan Moulay Slimane, B\'{e}ni-Mellal 23000, Morocco
({\tt l.afraites@usms.ma}).}\, \orcidlink{0000-0001-7182-7986}
\and
A.~Hadri\thanks{Aissam Hadri, Facult\'{e} Polydisciplinaire, Universit\'{e} Ibn Zohr, Agadir 80000, Morocco
({\tt aissamhadri20@gmail.com}).}
\and
M.~Hrizi\thanks{Mourad Hrizi, Monastir University, Department of Mathematics, Faculty of Sciences, Avenue de l'Environnement 5019, Monastir, Tunisia
({\tt mourad-hrizi@hotmail.fr}).}\, \orcidlink{0000-0003-2943-4796}
\and
H.~Kahlaoui\thanks{Hamza Kahlaoui, \'{E}cole Nationale d'Ing\'{e}nieurs de Tunis, Universit\'{e} de Tunis El Manar, Tunis, Tunisia
({\tt hamzakahlaoui9@gmail.com}).}\, \orcidlink{0009-0001-1172-7833}
\and
J.~F.~T.~Rabago\thanks{Julius Fergy Tiongson Rabago, Faculty of Mathematics and Physics, Institute of Science and Engineering, Kanazawa University, Japan
({\tt jfrabago@gmail.com}, {\tt jftrabago@gmail.com}). Corresponding author.}\, \orcidlink{0000-0003-0971-6307}
}

\date{\today}

\begin{document}
\maketitle

\begin{abstract}
This work investigates the recovery of an embedded Dirichlet obstacle in a two-dimensional scalar wave equation from a prescribed Neumann excitation and a measured Dirichlet response.
A weighted coupled complex boundary method (CCBM) combines these data \fergy{into} a complex Robin condition and defines a volume cost functional whose minimum is attained at the true obstacle.
We establish the well-posedness and time regularity of the resulting Robin wave problem, with obstacle-independent stability constants, as well as the spatial regularity of the CCBM state.
For a small obstacle, we derive an asymptotic expansion of the cost under an explicit adjoint regularity assumption.
The leading-order term exhibits inverse-logarithmic scaling and is independent of the obstacle shape.
%
We also give a weaker sufficient condition under which the formula for the topological derivative is well defined\corr{.}
Finally, we propose and numerically test a one-iteration reconstruction method.

\end{abstract}

\section{Introduction}\label{sec:intro}

Recovering an internal obstacle from boundary measurements is a geometric inverse problem.
\fergy{In this work}, we consider a two-dimensional (2D) scalar wave equation with constant coefficients in a homogeneous medium, where the unknown is an embedded Dirichlet obstacle.
This simplified model is motivated by biomedical imaging, where breast elastography uses sonographic measurements to characterize breast lesions; see, e.g., \cite{Barr2012,Goddi2012}.

A wave-equation model proposed for breast-tumor detection was considered in \cite{Kahlaoui2024}, where the detection problem is cast as a geometric inverse problem and a small inclusion is located by topological sensitivity.
The works in \cite{Kahlaoui2025,KahlaouiHrizi2026} consider a similar 2D linear wave equation with an immersed obstacle and overspecified boundary data, and develop a non-iterative reconstruction method based on topology optimization \cite{NovotnySokolowski2013}.
These works provide the wave-equation setting and the topological-sensitivity framework adopted here.
In contrast to \cite{Kahlaoui2024}, which prescribes a Dirichlet condition on the accessible boundary, we prescribe a Neumann excitation and measure the corresponding Dirichlet response, which is the data configuration of \cite{Kahlaoui2025}.
The time-domain topological derivative for wave imaging is developed in \cite{Bonnet2006} for three-dimensional acoustic and elastodynamic media with Neumann-type inclusions (a traction-free cavity in the elastodynamic case, a rigid inclusion in the acoustic case), which differ from the Dirichlet obstacles considered here.

In this work, the Cauchy data are combined into a single complex Robin condition.
This approach is called the \textit{coupled complex boundary method} or CCBM.
It was first proposed in \cite{Chengetal2014} for inverse source problems.
Since then, it \fergy{has also been} applied to conductivity reconstruction \cite{GongChenHan2017}, parameter identification \cite{ZhengChengGong2020}, shape reconstruction \cite{Afraites2022},  free-boundary and free-surface problems \cite{Rabago2023b,RabagoNotsu2024}, inverse Cauchy problems for Stokes systems \cite{Ouiassaetal2022}, obstacle identification in viscous flows \cite{RabagoAfraitesNotsu2025}, localization of an inclusion motivated by tumor detection \cite{Rabago2025}, source approximation for time-fractional equations \cite{HriziPrakashNovotny2025}, potential reconstruction for fractional subdiffusion \cite{Kahlaoui2026}, and bioluminescence tomography \cite{WuGongGongZhangZhu2025}; a numerical comparison with conventional approaches is given in \cite{NainggolanRabagoNotsu2026}.
Here, we use a weighted version of CCBM in which a real parameter $\beta>0$ multiplies the imaginary unit in the Robin condition. The case $\beta=1$ corresponds to the classical coupling, while values $\beta>1$, which have shown empirical advantages in \cite{EssahraouiCherratAfraitesRabago2026,AfraitesHadriHriziRabago2026}, define our proposed method.
The present work applies CCBM to a time-dependent geometric inverse obstacle problem for the scalar wave equation (equation~\eqref{eq:ccbm-state}), analyzes the topological sensitivity of the resulting cost functional, and proposes a one-iteration reconstruction procedure.

Our main contributions are as follows.
\begin{enumerate}[label=(\roman*)]
\item We prove well-posedness and time regularity of the complex Robin wave problem, with constants independent of the obstacle (Theorems~\ref{thm:wp} and~\ref{thm:time}); we derive the regularity of the measured Dirichlet response from that of the excitation (Proposition~\ref{prop:forward}); we prove well-posedness \fergy{of the CCBM state and derive its} fixed-domain $H^2$-regularity in space (Theorems~\ref{thm:ccbm} and~\ref{thm:space}) under a $C^{1,1}$ regularity assumption on the domain; and we reformulate the inverse obstacle problem for the scalar wave equation with a Dirichlet obstacle, a prescribed Neumann excitation and a measured Dirichlet response, through a $\beta$-weighted complex Robin condition and a volume cost that is minimized by the true obstacle (Proposition~\ref{prop:zero-cost}).
\item We use the obstacle-independent stability estimate of Theorem~\ref{thm:wp} to estimate the perturbation of the wave field caused by a small obstacle (Theorem~\ref{thm:estimate}).
\item Under a regularity assumption on the adjoint state (Assumption~\ref{ass:adjoint}), we derive the 2D topological asymptotic expansion of the cost, whose leading term is a state--adjoint interaction independent of the shape of the obstacle (Theorem~\ref{thm:topological}).
On this basis, we propose a one-iteration level-set reconstruction procedure.
\end{enumerate}

The paper is organized as follows.
Section~\ref{sec:inverse} fixes some assumptions and the geometry, and presents the forward and inverse problems.
The section also formulates the CCBM state and the associated minimization problem.
Section~\ref{sec:ccbm-state} establishes well-posedness and time regularity for the complex Robin problem and derives the spatial regularity of the CCBM state.
Section~\ref{sec:adjoint-problem} defines the adjoint problem and states the regularity required for the expansion.
Section~\ref{sec:topological} proves the small-obstacle estimate and the topological asymptotic expansion.
It also defines the topological derivative used in the reconstruction method.
Section~\ref{sec:numerics} describes the reconstruction heuristic and numerical setting; Section~\ref{sec:conclusion} concludes.
%
Appendix~\ref{app:proofs} collects the statements and proofs for the Robin and CCBM state problems\corr{.}
%

\section{Forward and inverse problems, and CCBM reformulation}\label{sec:inverse}
\subsection{Geometry and notation}\label{subsec:notation}

Let $\varOmega\subset\RR^2$ be a bounded connected domain with boundary $\varGamma \coloneqq \partial\varOmega$ of class $C^{1,1}$ and outward unit normal $n$; the wave speed is normalized to one.
$H^{1/2}(\varGamma)$ denotes the trace space of $H^1(\varOmega)$ on $\varGamma$,
with the quotient norm $\|\psi\|_{H^{1/2}(\varGamma)}=\inf\{\|w\|_{H^1(\varOmega)} \mid w|_\varGamma=\psi\}$.
\fergy{Let $C_{\ast}, C_F > 0$ be constants such that, for all $\zeta\in H^1(\varOmega)$,}
\begin{align}
\|\zeta\|^2_{L^2(\varGamma)}&\le C_{\ast}\,\|\zeta\|_{L^2(\varOmega)}\,\|\zeta\|_{H^1(\varOmega)}, \label{ineq:trace}\\
\|\zeta\|_{H^1(\varOmega)}&\le C_F\bigl(\|\nabla\zeta\|_{L^2(\varOmega)}+\|\zeta\|_{L^2(\varGamma)}\bigr)\fergy{.} \label{ineq:friedrichs}
\end{align}
The constants depend only on $\varOmega$; see Lemma~\ref{lem:trace-friedrichs}.

We define the set of admissible obstacles as follows.
\begin{definition}\label{def:admissible}
Fix $\mu>0$.
We denote by $\calB$ the class of sets
$B\subset\varOmega$ that are finite unions of bounded
domains with $C^{1,1}$ boundaries and pairwise disjoint
closures, satisfying $\operatorname{dist}(\overline B,\varGamma)\geq\mu$.
$\calB$ includes the empty set. 
\end{definition}

For $B \in \calB$, write $\varOmega_B\coloneqq\varOmega\setminus\overline B$ and $\varSigma\coloneqq\partial B$, so that $\varOmega_\emptyset=\varOmega$ and no condition is imposed on $\varSigma=\emptyset$.
Since $\overline B\subset\varOmega$, the boundary of $\varOmega_B$ is the disjoint union $\varGamma\cup\varSigma$.
On $\varSigma$, $n$ is the unit normal pointing out of $B$, i.e.\ into $\varOmega_B$, and $\nu$ denotes the outward unit normal of $\varOmega_B$ (so $\nu=n$ on $\varGamma$ and $\nu=-n$ on $\varSigma$).
Let
\[
V_B\coloneqq\{\zeta\in H^1(\varOmega_B) \mid \zeta=0\ \text{on }\varSigma\}\qquad(V_\emptyset=H^1(\varOmega)).
\]

By the zero-extension argument (see, e.g., \cite[Thm.~15.29, p.~507]{Leoni2017}), \eqref{ineq:trace} and
\eqref{ineq:friedrichs} hold on $V_B$ with constants independent
of the admissible set $B$. Moreover,
$\|\zeta\|_{H^{1/2}(\varGamma)}\le\|\zeta\|_{H^1}$
for all $\zeta\in V_B$.

The function spaces associated with the \fergy{forward} problem and the data are real-valued, whereas those associated with the CCBM state and its corresponding adjoint problem are complex-valued.
For simplicity of notation, we do not distinguish between real- and complex-valued Sobolev spaces; the underlying scalar field will be clear from the context.
We write $(\zeta,\phi)\coloneqq\int_{\varOmega_B}\zeta\,\overline\phi\,dx$ and $\|\cdot\|$ for the inner product and norm of $L^2(\varOmega_B)$, $\|\cdot\|_{H^1}$ for the norm of $H^1(\varOmega_B)$, and $\|\cdot\|_{\varGamma}$ for the norm of $L^2(\varGamma)$.


\subsection{Data regularities, forward problem, and inverse problem}\label{subsec:inverse}
Fix $T>0$ and let $\interval \coloneqq (0,T)$.
\fergy{For $t_1\in(0,T]$, we write ${{I}}_{1}\coloneqq(0,t_1)$.}
We state two technical assumptions.
\begin{assumption}
\label{ass:datam}
For $m \in \mathbb{N} \cup \{0\}$, let $g\in H^{m+2}(0,T;L^2(\varGamma))$ be real valued, with $\partial_t^jg(\cdot,0)=0$ in $L^2(\varGamma)$ for $0\le j\le m+1$.
If $m\ge1$, moreover $g\in H^{m-1}(0,T;H^{1/2}(\varGamma))$.
\end{assumption}

\begin{assumption}
\label{ass:data}
There is $t_0\in\interval$ such that $g$ is real valued, $g\not\equiv0$, $g$ vanishes on $\varGamma\times[0,t_0]$, and
\[
g\in H^5\bigl(0,T;L^2(\varGamma)\bigr)\cap H^2\bigl(0,T;H^{1/2}(\varGamma)\bigr).
\]
\end{assumption}

\begin{remark}\label{rem:assumption_implies_assumption}
Assumption~\ref{ass:data} implies Assumption~\ref{ass:datam} with $m=3$: since $g\in H^5(0,T;L^2(\varGamma))\subset C^4([0,T];L^2(\varGamma))$ vanishes on $[0,t_0]$, $\partial_t^jg(\cdot,0)=0$ for $0\le j\le4$\fergy{, and the requirement $g\in H^{m-1}(0,T;H^{1/2}(\varGamma))=H^2(0,T;H^{1/2}(\varGamma))$ is part of Assumption~\ref{ass:data}}.
\end{remark}

For $B \in \calB$, the wave field $\phi_B$ is the \textit{energy solution} (see Definition~\ref{def:energy} with $\beta=0$, $F=0$ and $q=g$) of the forward problem
\begin{equation}\label{eq:forward}\tag{\textbf{FP}}
\left\{
\begin{aligned}
\partial_t^2\phi_B-\Delta\phi_B &= 0 &&\text{in }\varOmega_B\times\interval,\\
\partial_n\phi_B &= g &&\text{on }\varGamma\times\interval,\\
\phi_B &= 0 &&\text{on }\varSigma\times\interval,\\
\phi_B(\cdot,0)=\partial_t\phi_B(\cdot,0) &= 0 &&\text{in }\varOmega_B.
\end{aligned}
\right.
\end{equation}
We fix the unknown obstacle $\Bstar\in\calB$ throughout and define the measured response by
$f\coloneqq\phi_{\Bstar}|_{\varGamma\times\interval}$.
\begin{proposition}
\label{prop:forward}
Let Assumption~\ref{ass:datam} hold for some $m\ge0$, and let $B \in \calB$.
Then,
\begin{enumerate}[label=(\alph*)]
\item System \eqref{eq:forward} has exactly one energy solution $\phi_B$; it is real valued, and, for every $t_1\in(0,T]$, $\phi_B=0$ on ${{I}}_{1}$ if $g=0$ on ${{I}}_{1}$.
\item For $0\le j\le m$, $\partial_t^j\phi_B\in C([0,T];V_B)$ with $\partial_t^j\phi_B(\cdot,0)=0$, and $\partial_t^{m+1}\phi_B\in L^2(0,T;V_B)$.
\item The response $f$ is real valued and satisfies
\[
f\in H^{m+1}(0,T;H^{1/2}(\varGamma))
\subset H^{m+1}(0,T;L^2(\varGamma)),\qquad
\partial_t^jf(\cdot,0)=0\quad(0\le j\le m).
\]
For $0\le j\le m+1$,
\[
\|\partial_t^jf\|_{L^2(0,T;H^{1/2}(\varGamma))}
\le C_0(T)C_{\ast}^{1/2}(1+T)^{1/2}
\left(
\|\partial_t^jg\|_{L^2(0,T;L^2(\varGamma))}
+\|\partial_t^{j+1}g\|_{L^2(0,T;L^2(\varGamma))}
\right),
\]
where $C_0(T)$ is the constant $C_\beta(T)$ in \eqref{eq:constants_sub_beta} with $\beta=0$.
This bound is independent of $\Bstar$.
\end{enumerate}
\end{proposition}
Under Assumption~\ref{ass:data}, Proposition~\ref{prop:forward} gives that $f$ is real valued, vanishes for $t\le t_0$, and satisfies $f\in H^4(0,T;H^{1/2}(\varGamma))$ with $\partial_t^jf(\cdot,0)=0$ for $0\le j\le3$; no separate assumption on $f$ is made.

The inverse data are the pair $(g,f)$, and the inverse problem is to
\begin{equation}\label{eq:ip}\tag{\textbf{IP}}
\text{recover an admissible obstacle $B$ \quad such that }\quad  \phi_B=f\quad\text{on }\varGamma\times\interval.
\end{equation}
Equivalently, one seeks $B$ and a wave field $w$ on $\varOmega_B$ with the same homogeneous Dirichlet condition on $\varSigma$ and the same initial data, whose Cauchy data on $\varGamma\times\interval$ are $(\partial_nw, w)=(g,f)$.
Since $\partial_nw=g$ makes $w$ the energy solution of \eqref{eq:forward}, $w=\phi_B$ by uniqueness (Theorem~\ref{thm:wp}(a)), and the two formulations agree.
The obstacle $B=\Bstar$ is a solution.
The problem is overdetermined and geometrically nonlinear, since the domain of the wave equation is itself unknown.

Problem \eqref{eq:ip} raises three fundamental questions: uniqueness, stability, and reconstruction.
The uniqueness question was investigated in \cite[Sec.~3]{KahlaouiHrizi2026}.
For the wave equation posed over a finite time interval, \cite{BourgeoisPonomarevDarde2019} establishes the uniqueness of the unknown obstacle from lateral boundary measurements.
The present work addresses reconstruction, by combining the $\beta$-CCBM formulation with topological sensitivity analysis \cite{NovotnySokolowski2013}.


\subsection{The CCBM reformulation in an optimization setting}\label{subsec:ccbm}
For elliptic problems, the standard CCBM construction couples the Dirichlet datum $f$ and the Neumann datum $g$ through $\partial_nu+\ii u=g+\ii f$ \cite{Chengetal2014}.
We use the time-dependent analogue with a weight $\beta>0$.
For each $B \in \calB$, the CCBM state problem seeks a complex-valued field $u_B=u_r+\ii u_i$ that satisfies
\begin{equation}\label{eq:ccbm-state}
\tag{\textbf{SP}}
\left\{
\begin{aligned}
\partial_t^2u_B-\Delta u_B &= 0 &&\text{in }\varOmega_B\times\interval,\\
\partial_nu_B+\ii\beta u_B &= g+\ii\beta f &&\text{on }\varGamma\times\interval,\\
u_B &= 0 &&\text{on }\varSigma\times\interval,\\
u_B(\cdot,0)=\partial_tu_B(\cdot,0) &= 0 &&\text{in }\varOmega_B.
\end{aligned}
\right.
\end{equation}
The same data $(g,f)$ enter for every candidate $B$, and $f$ is generated by $(g,\Bstar)$.

Since $g$ and $f$ are real valued, the Robin condition splits into the real system
\begin{align}\label{eq:ccbm-components}
\partial_nu_r-\beta u_i &= g, &
\partial_nu_i+\beta u_r &= \beta f
&&\text{on }\varGamma\times\interval,
\end{align}
and the components satisfy
\begin{align}\label{eq:real-imag-state}
\partial_t^2u_r-\Delta u_r &= 0, &
\partial_t^2u_i-\Delta u_i &= 0
&&\text{in }\varOmega_B\times\interval,
\end{align}
with $u_r=u_i=0$ on $\varSigma\times\interval$ and zero initial data. If $u_i=0$, then $u_i=\partial_nu_i=0$ on $\varGamma\times\interval$ and \eqref{eq:ccbm-components} gives $u_r=f$ and $\partial_nu_r=g$.
This suggests the volume cost
\begin{equation}\label{eq:ccbm-cost}
J(B)\coloneqq\frac12\int_0^T\!\!\int_{\varOmega_B}|u_i(x,t)|^2\,dx\,dt.
\end{equation}

To formulate an identifiable optimization problem, we define
\[
\calA\coloneqq\{B \in\calB \mid \varOmega_B\text{ is connected}\}.
\]
If $\varOmega_{\Bstar}$ is connected, we restrict the optimization problem to this class and seek
\begin{equation}\label{eq:inverse-ccbm}
B\in\calA\quad\text{such that}\quad J(B)\le J(B')\qquad\forall B'\in\calA.
\end{equation}
The exact-data property $J(\Bstar)=0$ is proved in Proposition~\ref{prop:zero-cost}, after \eqref{eq:ccbm-state} has been shown to be well posed.
\section{The CCBM state problem}\label{sec:ccbm-state}

The forward, CCBM, and adjoint states solve wave equations with the Robin condition $\partial_n\zeta+\ii\kappa\beta\zeta=q$ ($\beta=0$ for the forward state).
Since the imaginary Robin coefficient is not dissipative, the standard energy estimate does not apply.
We therefore establish well-posedness and time regularity for this Robin problem and apply these results to the CCBM state.
Auxiliary results and proofs are collected in Appendix~\ref{app:proofs}.

In this section, we establish well-posedness and time-regularity results that provide the stability and regularity needed for the subsequent analysis.
Theorem~\ref{thm:wp} gives well-posedness with obstacle-independent stability constants; it defines the forward, CCBM, and adjoint states (Sections~\ref{subsec:inverse}, \ref{subsec:ccbm}, and~\ref{sec:adjoint-problem}) and yields the uniform estimates for small obstacles in Theorem~\ref{thm:estimate}.
Theorem~\ref{thm:time} permits time differentiation of these problems; it yields the regularity of the measured response (Proposition~\ref{prop:forward}) and, together with elliptic regularity on each fixed $C^{1,1}$ candidate domain, the regularity of the CCBM state used in Section~\ref{sec:topological} (Theorems~\ref{thm:ccbm} and~\ref{thm:space}).

\subsection{The general Robin wave problem}\label{sec:robin}

For a Hilbert space $X$, $H^k(0,T;X)\subset C^{k-1}([0,T];X)$ (see, e.g., \cite[Cor.~1.13, p.~5]{Motreanu2018} and also \cite[Sec.~5.9.2, Thm.~2, p.~302]{Evans2010}), so traces at $t=0$ of derivatives of order $\le k-1$ are defined.
For a function $\zeta$ on $\varOmega_B\times\interval$ and a datum $q$ on $\varGamma\times\interval$ set
\begin{align}
\|\zeta\|_{\mathcal Y}
&\coloneqq
\|\partial_t\zeta\|_{L^2(0,T;L^2(\varOmega_B))}
+\|\zeta\|_{L^2(0,T;H^1(\varOmega_B))},
\label{eq:Y-norm}\\[2mm]
\mathcal Q
&\coloneqq
\bigl\{q\in H^1(0,T;L^2(\varGamma)) \mid q(\cdot,0)=0\bigr\},
\label{eq:Q-space}\\[2mm]
\|q\|_{\mathcal Q}
&\coloneqq
\bigl(
\|q\|^2_{L^2(0,T;L^2(\varGamma))}
+\|\partial_tq\|^2_{L^2(0,T;L^2(\varGamma))}
\bigr)^{1/2}.\label{eq:Q-norm}
\end{align}

Fix $\beta\ge0$ and $\kappa\in\{+1,-1\}$.
For $B \in \calB$, $F\in L^2(0,T;L^2(\varOmega_B))$ and $q\in L^2(0,T;L^2(\varGamma))$ consider
\begin{equation}\label{eq:robin-wave}
\left\{
\begin{aligned}
\partial_t^2\zeta-\Delta\zeta &= F &&\text{in }\varOmega_B\times\interval,\\
\partial_n\zeta+\ii\kappa\beta\zeta &= q &&\text{on }\varGamma\times\interval,\\
\zeta &= 0 &&\text{on }\varSigma\times\interval,\\
\zeta(\cdot,0)=\partial_t\zeta(\cdot,0) &= 0 &&\text{in }\varOmega_B.
\end{aligned}
\right.
\end{equation}
The case $F=0$ and $\beta=0$ is used for the forward problem \eqref{eq:forward}, and the case $F=0$, $\beta > 0$, $\kappa=+1$ \fergy{and $q=g+\ii\beta f$} for the CCBM state \eqref{eq:ccbm-state}.
The time-reversed adjoint problem of Section~\ref{sec:adjoint-problem} is the case $B=\emptyset$, $\beta>0$, $\kappa=-1$, $q=0$, with the source $F(\cdot,t)=\ii\operatorname{Im}u_\emptyset(\cdot,T-t)$, which is nonzero in general; its Robin condition reads $\partial_n\zeta=\ii\beta\zeta$.

Let
\begin{equation}\label{eq:sesquilinear_a_kappa}
a_\kappa(\zeta,\phi)\coloneqq\int_{\varOmega_B}\nabla\zeta\cdot\nabla\overline\phi\,dx+\ii\kappa\beta\int_\varGamma\zeta\,\overline\phi\,ds,\qquad\zeta,\phi\in V_B .
\end{equation}
Since $\|\zeta\|_\varGamma\|\phi\|_\varGamma\le C_{\ast}\|\zeta\|_{H^1}\|\phi\|_{H^1}$ by \eqref{ineq:trace}, the form $a_\kappa$ is bounded:
\begin{equation}\label{eq:a-bound}
|a_\kappa(\zeta,\phi)|\le(1+\beta C_{\ast})\|\zeta\|_{H^1}\|\phi\|_{H^1},\qquad\zeta,\phi\in V_B .
\end{equation}

We define the energy solution of \eqref{eq:robin-wave} as follows.
\begin{definition}
\label{def:energy}
A function $\zeta\in H^1(0,T;L^2(\varOmega_B))\cap L^2(0,T;V_B)$ is an \emph{energy solution} of \eqref{eq:robin-wave} if $\zeta(\cdot,0)=0$ and
\begin{equation}\label{eq:weak}
\int_0^T\Bigl[-(\partial_t\zeta,\phi)\,\theta'+a_\kappa(\zeta,\phi)\,\theta\Bigr]dt=\int_0^T\Bigl[(F,\phi)+\int_\varGamma q\,\overline\phi\,ds\Bigr]\theta\,dt
\end{equation}
for all $\phi\in V_B$ and all $\theta\in W^{1,\infty}(\interval)$ with $\theta(T)=0$.
\end{definition}
Definition~\ref{def:energy} is consistent with the variational
formulation of a second-order evolution equation obtained by
integrating by parts once in time.
In the abstract setting, the variational identity is first tested
with finite sums of separated functions $\tilde{v}(x,t)=\sum_j\phi_j(x)\theta_j(t)$; see, e.g., \cite[Vol.~I, Ch.~3, \S8, (8.22)--(8.23)]{LionsMagenes1972Nonhomogeneous}.
A related separation for the wave equation, using spatial eigenfunctions and scalar temporal test functions, is employed
in \cite[Sec.~5, proof of Thm.~5.1]{SteinbachZank2020}.
In the present definition, the initial displacement is imposed strongly, while the zero initial velocity is encoded weakly in the variational identity.


\begin{remark}\label{rem:energy}
We record some elementary consequences of Definition~\ref{def:energy}, which are used repeatedly.
\begin{enumerate}[label=(\roman*)]
\item \emph{Meaning of \eqref{eq:weak}.} Test functions $\theta\in C^\infty_c(\interval)$ give the wave equation in the sense of distributions on $\interval$ with values in $V_B'$; the Robin condition on $\varGamma$ is a natural boundary condition; the Dirichlet condition on $\varSigma$ is contained in $\zeta(t)\in V_B$; and test functions with $\theta(0)\ne0$ encode the initial condition $\partial_t\zeta(\cdot,0)=0$, while $\zeta(\cdot,0)=0$ is imposed explicitly.
\item \emph{Complex test functions.} Identity \eqref{eq:weak} is linear in $\theta$, and $\theta$ is not conjugated.
Hence, if \eqref{eq:weak} holds for all real-valued $\theta$, it also holds for all complex-valued $\theta\in W^{1,\infty}(\interval)$ with $\theta(T)=0$.
\item \emph{Differences and restrictions.} Two energy solutions with the same data differ by an energy solution with zero data.
The restriction of an energy solution to a subinterval $(0,T')$ is an energy solution there, because a test function on $(0,T')$ that vanishes at $T'$, extended by zero, is admissible on $\interval$.
\item \emph{Strong solutions are energy solutions.} Let $\zeta\in H^2(0,T;L^2(\varOmega_B))\cap L^2(0,T;H^2(\varOmega_B))\cap L^2(0,T;V_B)$ satisfy $\zeta(\cdot,0)=\partial_t\zeta(\cdot,0)=0$ and \eqref{eq:robin-wave} for almost every $t$, with the Robin condition in $L^2(\varGamma)$. For $\phi\in V_B$, Green's formula, $\phi=0$ on $\varSigma$ and the Robin condition give
\[
(-\Delta\zeta,\phi)=\int_{\varOmega_B}\nabla\zeta\cdot\nabla\overline\phi\,dx-\int_\varGamma\partial_n\zeta\,\overline\phi\,ds=a_\kappa(\zeta,\phi)-\int_\varGamma q\,\overline\phi\,ds,
\]
so that $(\partial_t^2\zeta,\phi)+a_\kappa(\zeta,\phi)=(F,\phi)+\int_\varGamma q\,\overline\phi\,ds$ for almost every $t$. Multiplying by $\theta$ and integrating by parts in $t$, using $\partial_t\zeta(\cdot,0)=0$ and $\theta(T)=0$, gives \eqref{eq:weak}. Hence $\zeta$ is an energy solution.
\end{enumerate}
\end{remark}

\subsection{Well-posedness and time regularity}\label{subsec:stability}
Most assumptions in the theorems below are technical and similar to those in \cite[Sec.~3]{KahlaouiHrizi2026}; they suffice for our proofs, and we do not claim that they are sharp.
To the best of our knowledge, the well-posedness and obstacle-independent stability of the time-domain wave problem with a purely imaginary, non-dissipative Robin coefficient, mixed outer Robin and obstacle Dirichlet conditions, and constants uniform over the admissible obstacle class have not been established in the form required here.
We therefore give a self-contained proof using Laplace-domain coercivity and the Paley--Wiener theorem, following \cite{BaoGaoLi2018}; see Appendix~\ref{app:proofs}.

Let
\begin{equation}\label{eq:C1_and_sigma0}
C_1\coloneqq\max\{1,\,C_{\ast}+C_{\ast}^2/4\},
\qquad\qquad
\sigma_0\coloneqq2\max\{1,\beta\}\sqrt{C_1},
\end{equation}
and for $T>0$ let
\begin{equation}\label{eq:constants_sub_beta}
C_\beta(T)\coloneqq2\sqrt2\,(1+T)\,\sigma_0^{-1}e^{\sigma_0T},
\qquad\qquad
C^{\ast}_{\beta}(T)\coloneqq C_\beta(T)\max\bigl\{1,\,2C_{\ast}^{1/2}(1+T)^{1/2}\bigr\}.
\end{equation}
These quantities depend only on $\varOmega$, $\beta$ and $T$, and not on the obstacle or on $\kappa\in\{+1,-1\}$.

For $m\ge0$, $F\in H^m(0,T;L^2(\varOmega_B))$, and $q\in H^{m+1}(0,T;L^2(\varGamma))$, we write
\[
\mathcal D_m(F,q)\coloneqq\sum_{j=0}^m\|\partial_t^jF\|_{L^2(0,T;L^2(\varOmega_B))}+\sum_{j=0}^{m+1}\|\partial_t^jq\|_{L^2(0,T;L^2(\varGamma))}.
\]

\begin{theorem}\label{thm:wp}
Let $\beta\ge0$, $\kappa\in\{\pm1\}$, let $B \in \calB$, $F\in L^2(0,T;L^2(\varOmega_B))$ and $q\in\mathcal Q$.
Then,
\begin{enumerate}[label=(\alph*)]
\item \eqref{eq:robin-wave} has exactly one energy solution $\zeta$.
\item $\displaystyle\|\zeta\|_{\mathcal Y}\le C_\beta(T)\Bigl(\|F\|_{L^2(0,T;L^2(\varOmega_B))}+C_{\ast}^{1/2}(1+T)^{1/2}\|q\|_{\mathcal Q}\Bigr)\le C^{\ast}_{\beta}(T)\,\mathcal D_0(F,q)$.
\item If $F=0$ and $q=0$ on ${{I}}_{1}$ for some $t_1\in(0,T]$, then $\zeta=0$ on ${{I}}_{1}$.
\end{enumerate}
\end{theorem}

\begin{theorem}
\label{thm:time}
Let $\beta\ge0$, $\kappa\in\{\pm1\}$, $m\ge1$, let $B \in \calB$, $F\in H^m(0,T;L^2(\varOmega_B))$ and $q\in H^{m+1}(0,T;L^2(\varGamma))$, and assume $\partial_t^jF(\cdot,0)=0$ for $0\le j\le m-1$ and $\partial_t^jq(\cdot,0)=0$ for $0\le j\le m$.
For $0\le j\le m$ let $\zeta_j$ be the energy solution of \eqref{eq:robin-wave} with data $(\partial_t^jF,\partial_t^jq)$.
Then,
\begin{enumerate}[label=(\alph*)]
\item $\partial_t\zeta_j=\zeta_{j+1}$ for $0\le j\le m-1$; thus $\partial_t^j\zeta_0=\zeta_j$.
\item  It holds that
\begin{itemize}
\item $\zeta_j\in H^1(0,T;V_B)\cap C^1([0,T];L^2(\varOmega_B))$ for $0\le j\le m-1$, and
\item $\zeta_m\in H^1(0,T;L^2(\varOmega_B))\cap L^2(0,T;V_B)$.
\end{itemize}
\item $\displaystyle\sum_{j=0}^{m-1}\Bigl(\|\zeta_j\|_{L^\infty(0,T;V_B)}+\|\partial_t\zeta_j\|_{L^\infty(0,T;L^2(\varOmega_B))}\Bigr)+\|\zeta_m\|_{\mathcal Y}\le(1+m\sqrt T)\,C^{\ast}_{\beta}(T)\,\mathcal D_m(F,q)$.
\end{enumerate}
\end{theorem}

For $m\ge0$, we introduce the notation
\[
\mathcal D_m^{\rm in}\coloneqq\sum_{j=0}^{m+2}\|\partial_t^jg\|_{L^2(0,T;L^2(\varGamma))}.
\]

For the CCBM state \eqref{eq:ccbm-state}, Theorems~\ref{thm:wp} and~\ref{thm:time} give the following.
\begin{theorem}
\label{thm:ccbm}
Let Assumption~\ref{ass:datam} hold for some $m\ge0$, let $\beta>0$, and let $q\coloneqq g+\ii\beta f$.
Then $q\in H^{m+1}(0,T;L^2(\varGamma))$ with $\partial_t^jq(\cdot,0)=0$ for $0\le j\le m$ (so $q\in\mathcal Q$), and for every $B \in \calB$:
\begin{enumerate}[label=(\alph*)]
\item \eqref{eq:ccbm-state} has exactly one energy solution $u_B$.
\item For $m=0$: $u_B\in H^1(0,T;L^2(\varOmega_B))\cap L^2(0,T;V_B)$.
For $m\ge1$:
\begin{itemize}
\item $\partial_t^ju_B$ is the energy solution of \eqref{eq:robin-wave} with $\kappa=+1$, $F=0$ and datum $\partial_t^jq$, for $0\le j\le m$;
\item $\partial_t^ju_B\in H^1(0,T;V_B)\cap C^1([0,T];L^2(\varOmega_B))$ for $j\le m-1$, and
\item $\partial_t^mu_B\in H^1(0,T;L^2(\varOmega_B))\cap L^2(0,T;V_B)$.
\end{itemize}
\item $\displaystyle\sum_{j=0}^{m-1}\Bigl(\|\partial_t^ju_B\|_{L^\infty(0,T;V_B)}+\|\partial_t^{j+1}u_B\|_{L^\infty(0,T;L^2(\varOmega_B))}\Bigr)+\|\partial_t^mu_B\|_{\mathcal Y}\le C\,\mathcal D_m^{\rm in}$, with $C=C(\varOmega,\beta,T,m)$ independent of $B$ and of $\Bstar$ (for $m=0$ the sum is empty).
\item If $g=0$ on ${{I}}_{1}$ for some $t_1\in(0,T]$, then $\phi_{\Bstar}=0$, $f=0$ and $u_B=0$ on ${{I}}_{1}$.
\end{enumerate}
\end{theorem}
%
%
%
%
\fergy{Standard elliptic regularity on the fixed domain $\varOmega_B$, applied at each time, yields the following spatial regularity of the CCBM state; its proof is outlined in Appendix~\ref{app:space}.}
\begin{theorem}
\label{thm:space}
Let Assumption~\ref{ass:datam} hold for some $m\ge1$, let $\beta>0$, and let $B \in \calB$.
Then
\[
	\partial_t^ju_B\in C([0,T];H^2(\varOmega_B)) \quad\text{for } 0\le j\le m-2
	\qquad\text{and}\quad
	\partial_t^{m-1}u_B\in L^2(0,T;H^2(\varOmega_B)).
\]
Moreover,
\[
\left\{
\begin{aligned}
\partial_t^2u_B-\Delta u_B &= 0
&&\text{in }L^2(\varOmega_B),
&&\text{for a.e. }t\in(0,T)
\text{ (for every }t\text{ if }m\ge2),\\
\partial_nu_B+\ii\beta u_B &= g+\ii\beta f
&&\text{in }H^{1/2}(\varGamma),
&&\text{for a.e. }t\in(0,T),\\
u_B &= 0
&&\text{on }\varSigma.
\end{aligned}
\right.
\]
There is $C=C(\varOmega,B,\beta,T,m)$, independent of $\Bstar$, with
\[
\sum_{j=0}^{m-2}\|\partial_t^ju_B\|_{C([0,T];H^2(\varOmega_B))}+\|\partial_t^{m-1}u_B\|_{L^2(0,T;H^2(\varOmega_B))}\le C\,\mathcal D_m^{\rm in\,\prime},
\]
where $\mathcal D_m^{\rm in\,\prime}\coloneqq\mathcal D_m^{\rm in}+\sum_{j=0}^{m-1}\|\partial_t^jg\|_{L^2(0,T;H^{1/2}(\varGamma))}$.
\end{theorem}
%
%
%
%
We obtain the following corollary on the CCBM state under Assumption~\ref{ass:data}; its proof is in Appendix~\fergy{\ref{app:space}}.
\begin{corollary}\label{cor:ccbm-reg}
Let Assumption~\ref{ass:data} hold, let $\beta>0$, and let $B \in \calB$.
Then
\begin{equation}\label{eq:uB_H2H2_is_CL2}
	u_B\in H^2(0,T;H^2(\varOmega_B)) \subset C^1([0,T];H^2(\varOmega_B)).
\end{equation}
Moreover,
\[
\left\{
\begin{aligned}
\partial_t^2u_B-\Delta u_B &= 0
&&\text{in }L^2(\varOmega_B),
&&\text{for every }t,\\
\partial_nu_B+\ii\beta u_B &= g+\ii\beta f
&&\text{in }H^{1/2}(\varGamma),
&&\text{for a.e. }t,\\
u_B &= 0
&&\text{on }\varSigma,\\
u_B &= 0
&&\text{for }t\le t_0.
\end{aligned}
\right.
\]
In particular, for every $z\in\overline{\varOmega_B}$ the point values $u_B(z,\cdot)$ and $\partial_tu_B(z,\cdot)$ are continuous on $[0,T]$, and $\partial_t^2u_B(z,\cdot)\in L^2(\interval)$.
\end{corollary}

\begin{remark}\label{rem:data}
Assumption~\ref{ass:datam} with $m=0$ suffices for the forward and CCBM states to exist (Proposition~\ref{prop:forward} and Theorem~\ref{thm:ccbm}).
The additional time derivative of $g$ in Assumption~\ref{ass:datam} is needed because the Robin datum contains the response $f$, which has one time derivative less than $g$ (Proposition~\ref{prop:forward}(c)).
Assumption~\ref{ass:data} is the level used in Section~\ref{sec:topological}; there, the $B$-dependent constant of Theorem~\ref{thm:space} is never used uniformly in $\eps$, and all $\eps$-uniform estimates rely on Theorem~\ref{thm:wp} and Lemma~\ref{lem:stationary}.
The regularity theory of \cite{LasieckaTriggiani1991} for non-homogeneous Neumann problems \corr{is not directly formulated for} the mixed Neumann--Dirichlet problem on $\varOmega_B$, which is why Proposition~\ref{prop:forward} is proved directly.
\end{remark}
%
%
%
%
\begin{proposition}\label{prop:zero-cost}
Let Assumption~\ref{ass:data} hold, let $\beta>0$ and let $B \in \calB$.
\begin{enumerate}[label=(\roman*)]
\item The following conditions are equivalent:
	\begin{itemize}
	\item[(a)] $J(B)=0$;
	\item[(b)] $\phi_B=f$ on $\varGamma\times\interval$;
	\item[(c)] $u_r=f$ and $\partial_nu_r=g$ on $\varGamma\times\interval$.
	\end{itemize}
In this case $u_B=\phi_B$.
\item $J(\Bstar)=0$. Hence $\Bstar$ minimizes $J$ over $\calB$ and, if $\varOmega_{\Bstar}$ is connected, solves \eqref{eq:inverse-ccbm}.
\end{enumerate}
\end{proposition}
%
%
%
%
\begin{proof}
We prove (a)$\Rightarrow$(c)$\Rightarrow$(b)$\Rightarrow$(a).
\fergy{The last two implications identify} a solution by the uniqueness of energy solutions (Theorem~\ref{thm:wp}(a)), and the regularity of Corollary~\ref{cor:ccbm-reg} ensures that all traces used below are defined.

We first note that, by Corollary~\ref{cor:ccbm-reg}, $u_B\in H^2(0,T;H^2(\varOmega_B))\subset C^1([0,T];H^2(\varOmega_B))$, and the Robin condition holds in $H^{1/2}(\varGamma)$ for almost every $t$.
Hence the traces of $u_r$, $u_i$, $\partial_nu_r$ and $\partial_nu_i$ on $\varGamma$ are defined, and \eqref{eq:ccbm-components} holds for almost every $t$.
Since $g\in\mathcal Q$, $\phi_B$ is the unique energy solution of \eqref{eq:forward} (Proposition~\ref{prop:forward}).

(i) (a)$\Rightarrow$(c). If $J(B)=0$, then $u_i=0$ a.e. in $\varOmega_B\times\interval$. Since $t\mapsto u_i(t)\in H^2(\varOmega_B)$ is continuous, $u_i(t)=0$ for every $t$, and therefore $u_i=\partial_nu_i=0$ on $\varGamma\times\interval$.
The second equation in \eqref{eq:ccbm-components} then reduces to $\beta u_r=\beta f$, so $u_r=f$ because $\beta>0$; the first reduces to $\partial_nu_r=g$.

(c)$\Rightarrow$(b). The real part inherits the regularity of $u_B$: $u_r\in H^2(0,T;H^2(\varOmega_B))$, $u_r=0$ on $\varSigma$, and $u_r(\cdot,0)=\partial_tu_r(\cdot,0)=0$.
By \eqref{eq:real-imag-state} and (c),
\[
\partial_t^2u_r-\Delta u_r=0\quad\text{a.e. in }\varOmega_B\times\interval,\qquad
\partial_nu_r=g\quad\text{on }\varGamma\times\interval.
\]
By Remark~\ref{rem:energy}(iv) with $\beta=0$, $u_r$ is an energy solution of \eqref{eq:forward}.
By uniqueness, $u_r=\phi_B$, and so $\phi_B|_\varGamma=u_r|_\varGamma=f$.

(b)$\Rightarrow$(a). We show that $\phi_B$ is also an energy solution of \eqref{eq:ccbm-state}. If $\phi_B=f$ on $\varGamma\times\interval$, then $\int_\varGamma\phi_B\overline\phi\,ds=\int_\varGamma f\overline\phi\,ds$ for all $\phi\in V_B$ and almost every $t$, and therefore
\[
a_{+1}(\phi_B,\phi)=\int_{\varOmega_B}\nabla\phi_B\cdot\nabla\overline\phi\,dx+\ii\beta\int_\varGamma f\,\overline\phi\,ds .
\]
The first term on the right is the form of \eqref{eq:forward}. Hence, adding $\ii\beta\int_0^T\!\int_\varGamma f\overline\phi\,ds\,\theta\,dt$ to both sides of the weak formulation \eqref{eq:weak} of \eqref{eq:forward} turns it into the weak formulation of \eqref{eq:ccbm-state}, whose Robin datum is $g+\ii\beta f$. Thus $\phi_B$ is an energy solution of \eqref{eq:ccbm-state}, and uniqueness gives $u_B=\phi_B$. Since $\phi_B$ is real valued (Proposition~\ref{prop:forward}(a)), $u_i=0$ and $J(B)=0$.
This argument also shows that $u_B=\phi_B$ whenever (a)--(c) hold.

(ii) By definition of $f$, $\phi_{\Bstar}=f$ on $\varGamma\times\interval$, so (b) holds for $B=\Bstar$ and (i) gives $J(\Bstar)=0$.
Since $J\ge0$, $J(\Bstar)\le J(B)$ for every admissible $B$.
In particular, $\Bstar$ solves \eqref{eq:inverse-ccbm} if $\varOmega_{\Bstar}$ is connected.
\end{proof}

Proposition~\ref{prop:zero-cost} shows that $\Bstar$ minimizes $J$, not that it is the only minimizer.
The latter is an identifiability property, which we record as a hypothesis.

\begin{hypothesis}
\label{hyp:ident}
Let $\varOmega_{\Bstar}$ be connected. If $B\in\calA$ and $J(B)=0$, then $B=\Bstar$.
\end{hypothesis}

Under this hypothesis, $\Bstar$ is the unique zero-cost candidate and hence the unique minimizer of $J$ over $\calA$.
No uniqueness over the full admissible class is asserted.
Connectedness is needed: a component of $\varOmega_B$ enclosed by $B$ is not seen from $\varGamma$, so obstacles that differ only in such an unobserved component can produce the same boundary data.
The hypothesis is a unique-continuation problem for the wave equation from Cauchy data (Holmgren--John--Tataru theorem; see \cite{Tataru1995} and \cite[Ch.~3]{isakov2006inverse}): if $J(B)=0$, then $u_r$ and $\phi_{\Bstar}$ solve the same homogeneous wave equation and have the same Cauchy data on $\varGamma\times\interval$.
See also \cite[Rem.~3.7]{KahlaouiHrizi2026}.

For a candidate class whose obstacle perimeters are uniformly bounded by $P$, a sufficient condition for identifiability of Dirichlet obstacles with this data configuration is $T>P+2\ell(\varOmega,\varGamma)$, where $\ell(\varOmega,\varGamma)$ is the largest geodesic distance in $\varOmega$ to $\varGamma$; see \cite[Lem.~2.2]{Kahlaoui2025}.
%
%
%
\section{The adjoint problem}\label{sec:adjoint-problem}
%
%
Throughout, $u\coloneqq u_\emptyset$ denotes the CCBM state for $B=\emptyset$ and $u_i\coloneqq\operatorname{Im}u$. Since $J$ depends on the state only through $u_i$, and $\operatorname{Re}(\ii u_i\overline\eta)=u_i\operatorname{Im}\eta$ for real $u_i$, a perturbation $\eta$ of the state changes the cost, to first order, by $\operatorname{Re}\int_0^T\!\!\int_{\varOmega}\ii u_i\overline\eta\,dx\,dt$.
To avoid computing the state perturbation caused by a small hole (Section~\ref{sec:topological}), we introduce an adjoint state, defined in the unperturbed domain as in \cite{SokolowskiZochowski1999,Kahlaoui2024}.

Let $h(x,t)\coloneqq\ii\,u_i(x,T-t)$, and let $\check v$ be the energy solution (Proposition~\ref{prop:adjoint-wp} below) of
\begin{equation*}
\left\{
\begin{aligned}
\partial_t^2\check v-\Delta\check v &= h &&\text{in }\varOmega\times\interval,\\
\partial_n\check v-\ii\beta\check v &= 0 &&\text{on }\varGamma\times\interval,\\
\check v(\cdot,0)=\partial_t\check v(\cdot,0) &= 0 &&\text{in }\varOmega.
\end{aligned}
\right.
\end{equation*}
The \emph{adjoint state} is $v(x,t)\coloneqq\check v(x,T-t)$. It satisfies $v\in H^1(0,T;L^2(\varOmega))\cap L^2(0,T;H^1(\varOmega))$, $v(\cdot,T)=\partial_tv(\cdot,T)=0$ (the latter in the sense of Definition~\ref{def:energy}), and solves the backward problem
\begin{equation}
\label{eq:adjoint}\tag{\textbf{AP}}
\left\{
\begin{aligned}
\partial_t^2v-\Delta v &= \ii\,u_i &&\text{in }\varOmega\times\interval,\\
\partial_nv-\ii\beta v &= 0 &&\text{on }\varGamma\times\interval,\\
v(\cdot,T)=\partial_tv(\cdot,T) &= 0 &&\text{in }\varOmega,
\end{aligned}
\right.
\end{equation}
in the weak sense.
%
%
%
\begin{proposition}
\label{prop:adjoint-wp}
Let Assumption~\ref{ass:data} hold and let $\beta>0$.
Then the time-reversed adjoint problem has a unique energy solution
\[
\check v\in H^1(0,T;L^2(\varOmega))
\cap L^2(0,T;H^1(\varOmega)),
\]
satisfying
\[
\|\check v\|_{\mathcal Y}
\le C_\beta(T)\,
\|u_i\|_{L^2(0,T;L^2(\varOmega))}.
\]
\end{proposition}
\begin{proof}
The time-reversed adjoint problem is \eqref{eq:robin-wave} with $B=\emptyset$, $\kappa=-1$, $F=h$ and $q=0$.
By Corollary~\ref{cor:ccbm-reg}, $h\in L^2(0,T;L^2(\varOmega))$ with $\|h\|_{L^2(0,T;L^2(\varOmega))}=\|u_i\|_{L^2(0,T;L^2(\varOmega))}$, and $q=0\in\mathcal Q$.
Hence Theorem~\ref{thm:wp} applies and gives existence, uniqueness and, by part~(b) with $q=0$, the bound.
\end{proof}

Theorem~\ref{thm:wp} does not provide the higher regularity of $v$ used in Section~\ref{sec:topological}; we state it as Assumption~\ref{ass:adjoint}.
Since $h(\cdot,0)=\ii u_i(\cdot,T)$ need not vanish, Theorem~\ref{thm:time} does not apply directly.
Part~(a) \fergy{of Assumption~\ref{ass:adjoint}} can nevertheless be proved by lifting the initial velocity $h(\cdot,0)\in H^2(\varOmega)$ of $\partial_t\check v$ (Corollary~\ref{cor:ccbm-reg}), arguing as in Lemma~\ref{lem:diff}, and applying the analogue of Lemma~\ref{lem:elliptic} for $\kappa=-1$, which rests on \fergy{\cite[Cor.~2.2.2.6, p.~92]{Grisvard1985}}; we omit the details for economy of space.
The local bound on $\nabla v$ in part~(b) requires more regularity than these arguments give; see \cite{LasieckaLionsTriggiani1986,LasieckaTriggiani1991,LasieckaTriggiani1994}, \cite[Chap.~3, Sec.~8--9]{LionsMagenes1972Nonhomogeneous} and \cite[Sec.~7.2, p.~398]{Evans2010} for the regularity theory of hyperbolic problems with non-homogeneous data.
%
%
\begin{assumption}
\label{ass:adjoint}
The adjoint state satisfies
\begin{enumerate}[label=(\alph*)]
\item $v\in L^2(0,T;H^2(\varOmega))$;
\item $v,\nabla v\in L^\infty(\interval\times\mathcal K)$
for every compact set $\mathcal K\Subset\varOmega$.
\end{enumerate}
\end{assumption}
%
%
\noindent Assumption~\ref{ass:adjoint}(b) provides the local pointwise
bounds used in Lemma~\ref{lem:flux} and Proposition~\ref{prop:A1}.
%
%
%
\begin{remark}\label{rem:adjoint-reg}
By Proposition~\ref{prop:adjoint-wp},
\[
v\in H^1(0,T;L^2(\varOmega))
\cap L^2(0,T;H^1(\varOmega)).
\]
Under Assumption~\ref{ass:adjoint}(a), this regularity improves as follows. We argue for $\check v$; the statements for $v$ follow by the change of variable $t\mapsto T-t$.
\begin{enumerate}[label=(\roman*)]
\item 
Testing the weak form with $\phi\in C_c^\infty(\varOmega)$ and $\theta\in C_c^\infty(\interval)$, and using $\int_\varOmega\nabla\check v\cdot\nabla\overline\phi\,dx=(-\Delta\check v,\phi)$, shows that the distributional time derivative of $\partial_t\check v$ is $\Delta\check v+h\in L^2(0,T;L^2(\varOmega))$. Hence
\[
v\in H^2(0,T;L^2(\varOmega))
\cap L^2(0,T;H^2(\varOmega)),\qquad
\partial_t^2v=\Delta v+\ii u_i .
\]
\item 
With this regularity, the weak form holds for almost every $t$ in the form $(\partial_t^2\check v,\phi)+a_{-1}(\check v,\phi)=(h,\phi)$, $\phi\in H^1(\varOmega)$; together with Green's formula and~(i), it gives $\partial_n\check v-\ii\beta\check v=0$ in $L^2(\varGamma)$ for almost every $t$.
Comparing it with \eqref{eq:weak} for test functions $\theta$ with $\theta(0)\neq0$ gives $\partial_t\check v(\cdot,0)=0$ in $L^2(\varOmega)$.
Thus \eqref{eq:adjoint} holds a.e. in $\varOmega\times\interval$, with the Robin condition in the trace sense and $v(\cdot,T)=\partial_tv(\cdot,T)=0$ in $L^2(\varOmega)$.
\item 
Theorem 2.3 in \cite[p.~15]{LionsMagenes1972Nonhomogeneous}, together with the interpolation identity
$[H^2(\varOmega),L^2(\varOmega)]_{1/2}=H^1(\varOmega)$,
gives $v\in H^1(0,T;H^1(\varOmega))$.
\fergy{Moreover, $v\in C^1([0,T];L^2(\varOmega))$ by~(i).}
\end{enumerate}
\end{remark}
\section{Topological sensitivity analysis}\label{sec:topological}

Throughout this section Assumption~\ref{ass:data} holds and $\beta>0$.
The topological sensitivity method quantifies the change in a cost functional due to the creation of a small hole \cite{Eschenauer1994,SokolowskiZochowski1999,Masmoudi2002,NovotnySokolowski2013}; for wave imaging, see \cite{Bonnet2006,GuzinaChikichev2007}.
Here, the hole is subject to a homogeneous Dirichlet condition. 
\subsection{Topological asymptotic expansion}\label{subsec:topological_asymptotic_expansion}
Let $z\in\varOmega$, \fergy{let} $\omega\subset\RR^2$ be a fixed bounded domain of class $C^\infty$ containing the origin, and \fergy{let} $0<\eps\ll1$.
Put
\begin{equation}\label{eq:small-obstacle}
B_\eps\coloneqq z+\eps\,\omega,\qquad\varOmega_\eps\coloneqq\varOmega\setminus\overline{B_\eps},\qquad\varSigma_\eps\coloneqq\partial B_\eps,\qquad
\rho(\eps)\coloneqq-\frac{1}{\log\eps}=\frac{1}{|\log\eps|}. 
\end{equation}
Our main objective is to prove the expansion \eqref{eq:topological-expansion} of Theorem~\ref{thm:topological}.
\begin{figure}[ht]
\centering
\begin{tikzpicture}[
    scale=0.5,
    every node/.style={inner sep=3pt},
    callout/.style={thin,->}
]
\draw[thick] (0,0) circle (4.5);

\coordinate (z) at (0,0);
\draw[dashed, thick] (z) circle (2.25);   
\draw[dotted, thick] (z) circle (1);      

\begin{scope}[shift={(0.15,0.26)}]
  \path[fill=gray!35, draw, thick]
      (-0.18,-0.08)
      .. controls (-0.42,-0.02) and (-0.50,-0.28) ..
      (-0.32,-0.48)
      .. controls (-0.12,-0.61) and (0.10,-0.45) ..
      (0.06,-0.22)
      .. controls (0.03,-0.04) and (-0.02,-0.12) ..
      cycle;
\end{scope}

\fill (z) circle (2pt);
\node[anchor=east] at (0.2,0.5) {$z$};

\draw[->] (z) -- (4.5,0);
\node at (3.1,0.38) {$d_z$};

\node[anchor=east] (Klabel) at (-2.95,1.55) {$\mathcal K_z$};
\draw[callout] (Klabel.east) -- (-1.59,1.59);

\node[anchor=south] (Dlabel) at (0.7,2.75) {$D(z,\varepsilon R_\omega)$};
\draw[callout] (Dlabel.south) -- (0.32,0.95);

\node[anchor=north west] (Blabel) at (1.35,-2.7) {$\overline{B_\varepsilon}$};
\draw[thin] (Blabel.north west) -- (-0.115,-0.16);
\fill (-0.115,-0.16) circle (0.7pt);

\node[anchor=north west] (Slabel) at (2.0,-1.9) {$\varSigma_\varepsilon$};
\draw[callout] (Slabel.north west) -- (0.151,-0.188);

\node at (-2.4,-2.5) {$\varOmega$};
\node[anchor=south west] at (40:4.5) {$\varGamma$};
\end{tikzpicture}
\caption{Geometric setting around the point $z$.}
\label{fig:geometric-setting}
\end{figure}
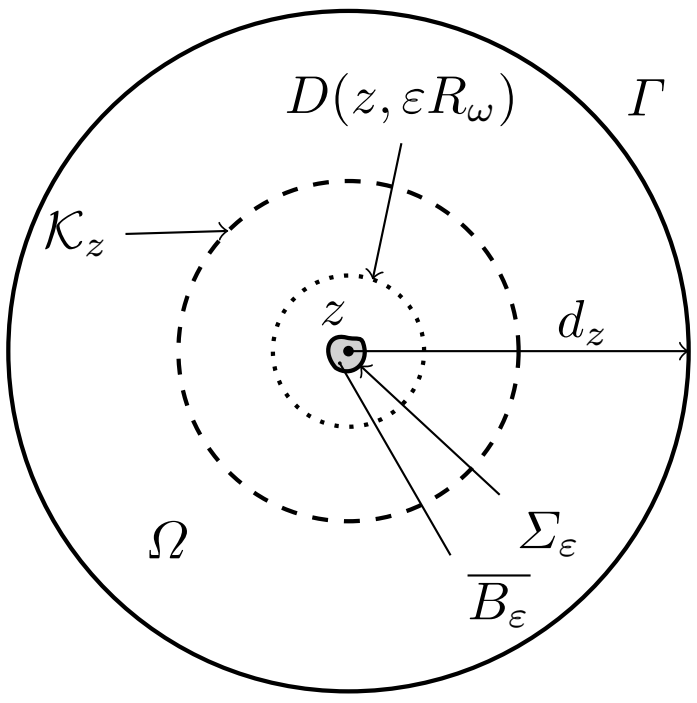


Throughout, $D(a,r)$ is the open disc of center $a$ and radius $r$, $R_\omega>0$ satisfies $\overline\omega\subset D(0,R_\omega)$, $d_z\coloneqq\operatorname{dist}(z,\varGamma)$, $\mathcal K_z\coloneqq\overline{D(z,d_z/2)}\Subset\varOmega$, and $\eps_0\in(0,1)$ is fixed with $\eps_0R_\omega<\tfrac12d_z$.
Then, for $0<\eps<\eps_0$ (see Figure~\ref{fig:geometric-setting}),
\begin{equation}\label{eq:inclusions}
\overline{B_\eps}\subset D(z,\eps R_\omega)\subset \mathcal K_z 
\Subset\varOmega ,
\end{equation}
and in particular $\operatorname{dist}(\overline{B_\eps},\varGamma)>d_z/2$.
None of the results of Sections~\ref{sec:inverse} and~\ref{sec:ccbm-state} depends on the value of $\mu$ in Definition~\ref{def:admissible}: their constants depend only on $\varOmega$, $\beta$, $T$, $m$ and, in Theorem~\ref{thm:space}, on $B$.
We may therefore assume $\mu\le d_z/2$, so that $B_\eps\in\calB$ for $0<\eps<\eps_0$.
The notation $a\lesssim b$ means $a\le Cb$ with a constant $C>0$ independent of $\eps$ that may vary at each occurrence; it may depend on $\varOmega$, $\omega$, $z$, $\beta$, $T$ and the data.
Write
\begin{equation}\label{eq:epsilon_functions}
u\coloneqq u_\emptyset,
\qquad\ueps\coloneqq u_{B_\eps},
\qquad\weps\coloneqq\ueps-u\ \text{ in }\varOmega_\eps\times[0,T],
\end{equation}
so that $u$ solves \eqref{eq:ccbm-state} with $B=\emptyset$ and $\ueps$ solves it with $B=B_\eps$.

By Corollary~\ref{cor:ccbm-reg}, $u\in H^2(0,T;H^2(\varOmega))$ and $\ueps\in H^2(0,T;H^2(\varOmega_\eps))$, and both vanish for $t\le t_0$; hence
\begin{equation}\label{eq:regularity_w_epsilon}
\weps\in H^2(0,T;H^2(\varOmega_\eps))
\qquad \text{and} \qquad
\weps=0 \ \text{ for $t\le t_0$}.
\end{equation}
The quantity
\[
M_u\coloneqq\|u\|_{L^\infty(0,T;H^2(\varOmega))}+\sum_{k=0}^{2}\|\partial_t^ku\|_{L^2(0,T;H^2(\varOmega))}<\infty
\]
does not depend on $\eps$.

Let $C_S > 0$ be a constant such that, for all $\zeta\in H^2(\varOmega)$,
\begin{align}
\|\zeta\|_{L^\infty(\varOmega)}
&\le C_S\|\zeta\|_{H^2(\varOmega)},\label{eq:H2eta_estimate_1}\\
\|\nabla\zeta\|_{L^4(\varOmega)}
&\le C_S\|\zeta\|_{H^2(\varOmega)},\label{eq:H2eta_estimate_2}\\
|\zeta(x)-\zeta(x')|
&\le C_S|x-x'|^{1/2}\|\zeta\|_{H^2(\varOmega)},
\qquad x,x'\in D(z,d_z).\label{eq:H2eta_estimate_3}
\end{align}
These bounds follow from extension theorems and the Sobolev and Morrey embeddings in 2D \cite[Thm.~1, p.~268, Thm.~6, p.~284, Thm.~4, p.~280]{Evans2010}, $H^2\subset W^{1,4}\subset C^{0,1/2}$.
In particular, $\partial_t^ku(z,\cdot)$, $k\le2$, are well-defined functions, $u(z,\cdot)\in H^2(\interval)$, and
\begin{align}
\|u(z,\cdot)\|_{L^2(\interval)}
&\le C_S\sqrt{T}\,M_u,\label{ineq:estimate_1}\\[0.2em]
\|\partial_t^k u(z,\cdot)\|_{L^2(\interval)}
&\le C_SM_u,\quad k=1,2,\label{ineq:estimate_2}\\[0.2em]
\|u\|_{L^\infty(\mathcal K_z\times\interval)}
&\le C_SM_u.\label{ineq:estimate_3}
\end{align}
Subtracting the two problems, $\weps$ satisfies (cf.~\cite[Eq.~(A.1)]{KahlaouiHrizi2026} and \cite[Lem.~4.6, Eq.~(4.19)]{Kahlaoui2025})
\begin{equation}\label{eq:Z-problem}
\left\{
\begin{aligned}
\partial_t^2\weps-\Delta\weps &= 0 &&\text{in }\varOmega_\eps\times\interval,\\
\partial_n\weps+\ii\beta\weps &= 0 &&\text{on }\varGamma\times\interval,\\
\weps &= -u &&\text{on }\varSigma_\eps\times\interval,\\
\weps(\cdot,0)=\partial_t\weps(\cdot,0) &= 0 &&\text{in }\varOmega_\eps.
\end{aligned}
\right.
\end{equation}

Since $|x-z|<\eps R_\omega$ \fergy{for $x\in\varSigma_\eps$} and $u(\cdot,t)\in H^2(\varOmega)\subset C^{0,1/2}(\overline\varOmega)$, $u(x,t)=u(z,t)+O(\eps^{1/2})$ on $\varSigma_\eps$.
So, to leading order, $\weps$ is driven by the constant Dirichlet datum $-u(z,t)$ on the small hole.
In 2D, the exterior problem $-\Delta\xi=0$ in $\RR^2\setminus\overline\omega$, $\xi=-u(z,t)$ on $\partial\omega$, $\xi\to0$ at infinity has no solution unless $u(z,t)=0$, so the leading term of $\weps$ is governed by the fundamental solution of the Laplacian \cite[Eq.~(6), p.~22]{Evans2010}:
\begin{align}\label{eq:K}
E(y) &\coloneqq-\frac{1}{2\pi}\log|y|,\quad y\in\RR^2\setminus\{0\}, &
K(x,t) &\coloneqq2\pi\,u(z,t)\,E(x-z).
\end{align}
Theorem~\ref{thm:estimate} below makes this precise: $\weps\approx-\rho(\eps)K$.
Since $-\Delta E=\delta_0$ \cite[p.~25]{Evans2010} and $\partial_rE(y)=-\tfrac1{2\pi|y|}$, for every $r>0$ with $\overline{D(z,r)}\subset B_\eps$ the function $E(\cdot-z)$ is harmonic in $B_\eps\setminus\overline{D(z,r)}$, and the divergence theorem gives
\begin{equation}\label{eq:flux}
\int_{\varSigma_\eps}\partial_nE(x-z)\,ds(x)=\int_{\partial D(z,r)}\partial_rE(x-z)\,ds(x)=-\frac{1}{2\pi r}\cdot2\pi r=-1,
\end{equation}
with $n$ the normal pointing out of $B_\eps$.

\begin{lemma}\label{lem:stationary}
There is $C>0$, independent of $\eps$, such that for all $\eps\in(0,\eps_0)$, $\psi\in H^{1/2}(\varSigma_\eps)$ and $\gamma\in L^2(\varGamma)$, the weak formulation of
\begin{equation}\label{eq:stationary}
-\Delta\zeta_\eps = 0 \quad \text{ in }\varOmega_\eps,\qquad
\partial_n\zeta_\eps+\ii\beta\zeta_\eps = \gamma \quad \text{ on }\varGamma,\qquad
\zeta_\eps = \psi \quad \text{ on }\varSigma_\eps\fergy{,}
\end{equation}
namely, find $\zeta_\eps\in H^1(\varOmega_\eps)$ with $\zeta_\eps=\psi$ on $\varSigma_\eps$ and
\[
	a_{+1}(\zeta_\eps,\phi)=\int_\varGamma\gamma\overline\phi\,ds \qquad \forall\phi\in V_{B_\eps}
\]
has a unique solution, and
\[
\|\zeta_\eps\|_{H^1(\varOmega_\eps)}\le C\Bigl(\|\psi(z+\eps\,\cdot)\|_{H^{1/2}(\partial\omega)}+\|\gamma\|_{L^2(\varGamma)}\Bigr),
\]
where $\psi(z+\eps\,\cdot)\in H^{1/2}(\partial\omega)$ is the rescaled datum.
\end{lemma}
%

\begin{proof}
The argument is standard (see, e.g., \cite{Chengetal2014,Rabago2023b}), so we only indicate the main steps.
Fix $\eps\in(0,\eps_0)$.
We lift the Dirichlet datum by extending $\psi(z+\eps\,\cdot)$ from $\partial\omega$ and rescaling this extension to the hole, and we then apply the (complex) Lax--Milgram lemma \cite[p.~376]{DautrayLionsv21998} (see also \cite[Lem.~2.1.51, p.~40]{SauterSchwab2011}) to the remainder in $V_{B_\eps}$.
The constants are independent of $\eps$ because the Dirichlet integral is scale invariant in 2D and, by~\eqref{ineq:friedrichs} and since $\beta>0$, the form $e^{-\ii\pi/4}a_{+1}$ is coercive on $V_{B_\eps}$ uniformly in $\eps$.
\end{proof}

\begin{lemma}\label{lem:K}
For $\eps\in(0,\eps_0)$, $\|E(\cdot-z)\|_{L^2(\varOmega_\eps)}\lesssim1$.
Consequently, $\|K\|_{L^2(0,T;L^2(\varOmega_\eps))}\lesssim1$.
\end{lemma}

\begin{proof}
Since $\varOmega$ is bounded, there is $r_{\mathrm{out}}>0$ with $D(z,r_{\mathrm{out}}) \supset \varOmega$, so in polar coordinates centered at $z$
\[
\int_{\varOmega_\eps}|E(x-z)|^2dx\le\int_{|y|<r_{\mathrm{out}}}|E(y)|^2dy=\frac1{2\pi}\int_0^{r_{\mathrm{out}}}|\log r|^2\,r\,dr<\infty .
\]
By \eqref{eq:K}, $K=2\pi u(z,t)E(x-z)$; hence $\|K\|_{L^2(0,T;L^2(\varOmega_\eps))}\le2\pi\|u(z,\cdot)\|_{L^2(\interval)}\|E(\cdot-z)\|_{L^2(\varOmega_\eps)}$, which is bounded independently of $\eps$ by \eqref{ineq:estimate_1} and the first part.
\end{proof}

The next theorem is the analogue of \cite[Prop.~4.8]{Kahlaoui2025}, with the $L^\infty$-in-time norm there replaced by the $L^2$-in-time norm $\|\cdot\|_{\mathcal Y}$, because Theorem~\ref{thm:wp} is obtained by the Laplace transform and not by an energy estimate; this bound suffices for Proposition~\ref{prop:A23} and Lemma~\ref{lem:flux} (see also Remark~\ref{rem:Linfty}).

\begin{theorem}\label{thm:estimate}
Let $\weps$ and $K$ be given by \eqref{eq:epsilon_functions} and \eqref{eq:K}. Then for every $\eps\in(0,\eps_0)$,
\begin{equation}\label{eq:estimate}
\bigl\|\weps+\rho(\eps)K\bigr\|_{\mathcal Y}\lesssim\rho(\eps),
\end{equation}
where $\|\cdot\|_{\mathcal Y}$ is the norm defined in \eqref{eq:Y-norm} on $\varOmega_\eps$.
\end{theorem}

\begin{proof}
For convenience, we write
\begin{equation}\label{eq:rho_notations}
	\rho=\rho(\eps),
	\qquad
	\reps\coloneqq\weps+\rho K
	\qquad\text{and}\qquad E_\eps(x)\coloneqq E\bigl(\tfrac{x-z}{\eps}\bigr),
\end{equation}
and all norms and inner products are taken over $\varOmega_\eps$.

Our proof strategy is as follows.
By \eqref{eq:Z-problem}, $\reps$ solves a wave equation with a source of order $\rho$ and Robin data of order $\rho$ on $\varGamma$, but with nonzero Dirichlet data on the hole $\varSigma_\eps$.
Theorem~\ref{thm:wp}, whose constant does not depend on the obstacle, covers only homogeneous Dirichlet data on the obstacle.
We therefore remove the Dirichlet data of $\reps$ by two stationary liftings, whose $H^1$ norms are bounded uniformly in $\eps$ by Lemma~\ref{lem:stationary}, and apply Theorem~\ref{thm:wp} to the remainder.
That is, we construct the decomposition (cf.~\cite[Eq.~(23)]{Amstutz2006nonlinear})\fergy{:}
\begin{equation}\label{eq:R-decomposition}
\reps=\varLambda_\eps d+r_2^\eps+s^\eps,
\end{equation}
where
\begin{itemize}
\item $\varLambda_\eps d$ lifts the defect $d=u(z,t)-u$ on $\varSigma_\eps$, which is of order $\eps^{1/2}$;
\item $r_2^\eps$ lifts the remaining boundary values on $\varSigma_\eps$ and on $\varGamma$, which are of order $\rho$; and
\item $s^\eps$ solves \eqref{eq:robin-wave} with homogeneous boundary data and a source of order $\rho$.
\end{itemize}
We first derive the problem satisfied by $\reps$, then construct \eqref{eq:R-decomposition}, and finally bound its three terms.

We begin with the problem for $\reps$.
Since $z\in B_\eps$, i.e.\ $z\notin\overline{\varOmega_\eps}$, \eqref{eq:K} shows that $K(\cdot,t)\in C^\infty(\overline{\varOmega_\eps})$ is harmonic, and $\partial_t^kK=2\pi\,\partial_t^ku(z,t)\,E(\cdot-z)$ for $k\le2$.
Hence, by \eqref{eq:regularity_w_epsilon},
\[
\reps\in H^2(0,T;H^2(\varOmega_\eps))
\qquad \text{and} \qquad
\reps=0 \ \text{ for $t\le t_0$}.
\]
In view of \eqref{eq:Z-problem}, for almost every $t$, $\reps$ solves
\begin{equation}\label{eq:R-problem}
\left\{
\begin{aligned}
\partial_t^2\reps-\Delta\reps &= \rho\,\partial_t^2K &&\text{in }\varOmega_\eps,\\
\partial_n\reps+\ii\beta\,\reps &= \rho\,(\partial_nK+\ii\beta K) &&\text{on }\varGamma,\\
\reps &= -u+\rho K &&\text{on }\varSigma_\eps,
\end{aligned}
\right.
\end{equation}
with $\reps(\cdot,0)=\partial_t\reps(\cdot,0)=0$.

We also need the variational form of these equations.
By Corollary~\ref{cor:ccbm-reg}, $\ueps$ and $u$ satisfy \eqref{eq:ccbm-state} for almost every $t$ on $\varOmega_\eps$ and on $\varOmega$, respectively, with $H^2$ regularity in space.
Let $\phi\in V_{B_\eps}$, extended by zero to $B_\eps$, so that $\phi\in H^1(\varOmega)$.
Green's formula, applied to $\ueps$ on $\varOmega_\eps$ and to $u$ on $\varOmega$, shows that both satisfy $(\partial_t^2\cdot,\phi)+a_{+1}(\cdot,\phi)=\int_\varGamma(g+\ii\beta f)\overline\phi\,ds$ for almost every $t$; for $u$, the integrals over $\varOmega$ reduce to integrals over $\varOmega_\eps$ because $\phi=0$ in $B_\eps$.
Subtracting the two identities, we obtain for almost every $t$
\begin{equation}\label{eq:w-weak}
(\partial_t^2\weps,\phi)+a_{+1}(\weps,\phi)=0\qquad\forall\phi\in V_{B_\eps}.
\end{equation}
On the other hand, since $K(\cdot,t)$ is harmonic and $\phi=0$ on $\varSigma_\eps$, Green's formula gives
\begin{equation}\label{eq:K-weak}
a_{+1}(K,\phi)=\int_\varGamma(\partial_nK+\ii\beta K)\,\overline\phi\,ds .
\end{equation}

Finally, we compute the Dirichlet data of $\reps$ on $\varSigma_\eps$, separating the logarithmic scaling of $E$.
By \eqref{eq:K} and \eqref{eq:rho_notations},
\[
E(x-z)=-\frac1{2\pi}\log\frac{|x-z|}{\eps}-\frac{\log\eps}{2\pi}=E_\eps(x)-\frac{\log\eps}{2\pi},
\]
and $-\rho\log\eps=1$ by \eqref{eq:small-obstacle}.
Since $\weps=-u$ on $\varSigma_\eps$ by \eqref{eq:Z-problem}, and $K=2\pi\,u(z,t)\,E(\cdot-z)$ by \eqref{eq:K}, we obtain for $x\in\varSigma_\eps$
\begin{align}
\reps=\weps+\rho K\nonumber
&=-u+2\pi\rho\,u(z,t)\,E(x-z)\nonumber\\
&=-u+2\pi\rho\,u(z,t)\Bigl(E_\eps(x)-\frac{\log\eps}{2\pi}\Bigr)\nonumber\\
&=-u-\rho\log\eps\;u(z,t)+2\pi\rho\,u(z,t)\,E_\eps(x)\nonumber\\
&=-u+u(z,t)+2\pi\rho\,u(z,t)\,E_\eps(x)\qquad\qquad\text{on }\varSigma_\eps.\label{eq:R-hole}
\end{align}

We next construct the decomposition \eqref{eq:R-decomposition}.
For $\psi\in H^{1/2}(\varSigma_\eps)$, let $\varLambda_\eps\psi\in H^1(\varOmega_\eps)$ be the solution of \eqref{eq:stationary} with $\gamma=0$ and $\zeta_\eps|_{\varSigma_\eps}=\psi$ (Lemma~\ref{lem:stationary}).
The defect
\[
d(x,t)\coloneqq u(z,t)-u(x,t),\quad x\in\varSigma_\eps ,
\]
satisfies $d\in H^2(0,T;H^{1/2}(\varSigma_\eps))$ because $u\in H^2(0,T;H^2(\varOmega))$.
Since $\varLambda_\eps$ is linear and bounded, $\varLambda_\eps d\in H^2(0,T;H^1(\varOmega_\eps))$ and $\partial_t^k\varLambda_\eps d=\varLambda_\eps\partial_t^kd$.

Let $\chi_\eps$ be the solution, in the sense of Lemma~\ref{lem:stationary} with $\psi=E_\eps|_{\varSigma_\eps}$, of (cf.~\eqref{eq:stationary})
\[
\left\{
\begin{aligned}
-\Delta\chi_\eps &= 0 &&\text{in }\varOmega_\eps,\\
\partial_n\chi_\eps+\ii\beta\chi_\eps &= \gamma &&\text{on }\varGamma,\\
\chi_\eps &= E_\eps &&\text{on }\varSigma_\eps,
\end{aligned}
\right.
\qquad
\gamma\coloneqq(\partial_nE+\ii\beta E)(\cdot-z)\big|_{\varGamma}\in L^2(\varGamma),
\]
where $\gamma$ is independent of $t$ and $\eps$.
Put
\[
r_2^\eps\coloneqq2\pi\rho\,u(z,t)\,\chi_\eps,\qquad s^\eps\coloneqq\reps-\varLambda_\eps d-r_2^\eps,\qquad Q_\eps\coloneqq2\pi\rho\,\partial_t^2u(z,t)\bigl(E(\cdot-z)-\chi_\eps\bigr),
\]
so that \eqref{eq:R-decomposition} holds.
We claim that $s^\eps$ is the energy solution of \eqref{eq:robin-wave} on $\varOmega_\eps$ with $\kappa=+1$, $q=0$ and source
\begin{equation}\label{eq:S_epsilon}
	S_\eps\coloneqq Q_\eps-\partial_t^2\varLambda_\eps d\in L^2(0,T;L^2(\varOmega_\eps)).
\end{equation}
First, $s^\eps\in H^2(0,T;L^2(\varOmega_\eps))\cap L^2(0,T;H^1(\varOmega_\eps))$, and $s^\eps=0$ for $t\le t_0$ because $\reps$, $d$ and $u(z,\cdot)$ vanish there. On $\varSigma_\eps$ we have $\varLambda_\eps d=d$ and $\chi_\eps=E_\eps$, so \eqref{eq:R-hole} gives $s^\eps=0$ on $\varSigma_\eps$; thus $s^\eps(t)\in V_{B_\eps}$.
Next, let $\phi\in V_{B_\eps}$. By the definitions of $K$ and $\gamma$, $\rho(\partial_nK+\ii\beta K)=2\pi\rho\,u(z,t)\,\gamma$ on $\varGamma$. Using \eqref{eq:w-weak}, \eqref{eq:K-weak}, $a_{+1}(\varLambda_\eps d,\phi)=0$ and $a_{+1}(\chi_\eps,\phi)=\int_\varGamma\gamma\overline\phi\,ds$, we find that the boundary terms on $\varGamma$ cancel and, for almost every $t$,
\[
(\partial_t^2s^\eps,\phi)+a_{+1}(s^\eps,\phi)=\rho(\partial_t^2K,\phi)-(\partial_t^2\varLambda_\eps d,\phi)-2\pi\rho\,\partial_t^2u(z,t)(\chi_\eps,\phi)=(S_\eps,\phi),
\]
since $\rho\,\partial_t^2K=2\pi\rho\,\partial_t^2u(z,t)E(\cdot-z)$.
Multiplying by $\theta\in W^{1,\infty}(\interval)$ with $\theta(T)=0$ and integrating by parts in $t$, using $\partial_ts^\eps=0$ near $t=0$, gives \eqref{eq:weak}. This proves the claim.
Consequently, Theorem~\ref{thm:wp}(b) with $q=0$ gives
\begin{equation}\label{eq:s-bound}
\|s^\eps\|_{\mathcal Y}\le C_\beta(T)\,\|S_\eps\|_{L^2(0,T;L^2(\varOmega_\eps))},
\end{equation}
where $C_\beta(T)>0$ is given in \eqref{eq:constants_sub_beta} and does not depend on $\eps$.

We next derive bounds for $\varLambda_\eps d$, $r_2^\eps$, and $S_\eps$.
We first bound $\varLambda_\eps d$ by rescaling to a fixed annulus, on which the defect is small because $u(\cdot,t)$ is H\"older continuous.
Fix $k\in\{0,1,2\}$ and let $t\in(0,T)$ be such that
\begin{equation}\label{eq:Upsilon}
	\Upsilon\coloneqq\partial_t^ku(\cdot,t)\in H^2(\varOmega);
\end{equation}
by Corollary~\ref{cor:ccbm-reg} (with $B=\emptyset$) this holds for every $t$ if $k\le1$ and for almost every $t$ if $k=2$.

Let
\begin{equation}\label{eq:A_and_Psi_k}
A\coloneqq D(0,2R_\omega)\setminus\overline\omega
\qquad\qquad\text{and}\qquad\qquad
{\tilde{\Psi}_k}(y)\coloneqq \Upsilon(z)-\Upsilon(z+\eps y),\quad y\in A.
\end{equation}
Its trace on $\partial\omega$ is ${\Psi}_k\coloneqq\partial_t^kd(z+\eps\,\cdot,t)$.
For $y\in A$ we have $|y|<2R_\omega$, hence $|(z+\eps y)-z|=\eps|y|<2\eps R_\omega<d_z$
(see Figure~\ref{fig:geometric-setting}).
Thus $z+\eps y$ and $z$ both belong to $D(z,d_z)$, and $z+\eps A\subset D(z,2\eps R_\omega)$.
Applying \eqref{eq:H2eta_estimate_3} to $\Upsilon$ with $x=z+\eps y$ and $x'=z$ gives
\[
	|{\tilde{\Psi}_k}(y)|
	=|\Upsilon(z)-\Upsilon(z+\eps y)|
	\le C_S\,(\eps|y|)^{1/2}\,\|\Upsilon\|_{H^2(\varOmega)}
	\le C_S\,(2\eps R_\omega)^{1/2}\,\|\Upsilon\|_{H^2(\varOmega)},
	\qquad y\in A,
\]
where the last inequality uses $|y|<2R_\omega$.
Since the right side is independent of $y$ and $|A|\le4\pi R_\omega^2$, we get
\[
	\|{\tilde{\Psi}_k}\|_{L^2(A)}\le|A|^{1/2}\,C_S\,(2\eps R_\omega)^{1/2}\,\|\Upsilon\|_{H^2(\varOmega)}\lesssim\eps^{1/2}\,\|\Upsilon\|_{H^2(\varOmega)}.
\]
By the chain rule, the change of variables $x=z+\eps y$, Hölder's inequality, the bound $|z+\eps A|\le4\pi\eps^2R_\omega^2$, and \eqref{eq:H2eta_estimate_2}, we obtain
\[
\begin{aligned}
\|\nabla_y{\tilde{\Psi}_k}\|^2_{L^2(A)}
&=\int_{z+\eps A}|\nabla \Upsilon|^2\,dx\\
&\le |z+\eps A|^{1/2}\,\|\nabla \Upsilon\|^2_{L^4(\varOmega)}\\
&\le 2\sqrt\pi\,R_\omega\,C_S^2\,\eps\,\|\Upsilon\|^2_{H^2(\varOmega)}.
\end{aligned}
\]
Hence $\|{\tilde{\Psi}_k}\|_{H^1(A)}\lesssim\eps^{1/2}\|\Upsilon\|_{H^2(\varOmega)}$.
By Lemma~\ref{lem:stationary} (with $\gamma=0$) and the trace theorem on the fixed domain $A$,
\begin{equation}\label{eq:lifting}
\|\partial_t^k\varLambda_\eps d(t)\|_{H^1(\varOmega_\eps)}\lesssim\|{\Psi}_k\|_{H^{1/2}(\partial\omega)}\lesssim\|{\tilde{\Psi}_k}\|_{H^1(A)}\lesssim\eps^{1/2}\,\|\partial_t^ku(t)\|_{H^2(\varOmega)},\qquad k=0,1,2.
\end{equation}
Squaring \eqref{eq:lifting} and integrating over $\interval$ give
\begin{equation}\label{eq:Lambda_eps}
	\|\varLambda_\eps d\|_{\mathcal Y}\lesssim\eps^{1/2}M_u
	\qquad\text{and}\qquad
	\|\partial_t^2\varLambda_\eps d\|_{L^2(0,T;L^2(\varOmega_\eps))}\lesssim\eps^{1/2}M_u.
\end{equation}
Finally, $\eps^{1/2}|\log\eps|$ is bounded on $(0,1)$, so $\eps^{1/2}\lesssim\rho$.

We next bound $r_2^\eps$.
On $\partial\omega$ we have $E_\eps(z+\eps y)=E(y)$, so the rescaled Dirichlet datum of $\chi_\eps$ is the fixed function $E|_{\partial\omega}\in H^{1/2}(\partial\omega)$ (recall that $\omega$ is open and $0\in\omega$, so $0\notin\partial\omega$).
The datum $\gamma$ is independent of $\eps$ and $t$, and belongs to $L^2(\varGamma)$ because $z\notin\varGamma$.
By Lemma~\ref{lem:stationary}, $\|\chi_\eps\|_{H^1(\varOmega_\eps)}\lesssim1$.
Since $\chi_\eps$ does not depend on $t$, \eqref{ineq:estimate_1} and \eqref{ineq:estimate_2} give
\begin{equation}\label{eq:r2_eps}
\|r_2^\eps\|_{\mathcal Y}
=2\pi\rho\bigl(\|\partial_tu(z,\cdot)\|_{L^2(\interval)}\|\chi_\eps\|_{L^2(\varOmega_\eps)}+\|u(z,\cdot)\|_{L^2(\interval)}\|\chi_\eps\|_{H^1(\varOmega_\eps)}\bigr)
\lesssim\rho\,M_u .
\end{equation}

Lastly, we bound $S_\eps$, which also bounds $s^\eps$ by \eqref{eq:s-bound}.
By \eqref{ineq:estimate_2}, Lemma~\ref{lem:K} and $\|\chi_\eps\|_{L^2(\varOmega_\eps)}\lesssim1$,
\[
\|Q_\eps\|_{L^2(0,T;L^2(\varOmega_\eps))}
=2\pi\rho\,\|\partial_t^2u(z,\cdot)\|_{L^2(\interval)}\,\|E(\cdot-z)-\chi_\eps\|_{L^2(\varOmega_\eps)}
\lesssim\rho\,M_u .
\]
Hence, by \eqref{eq:S_epsilon}, \eqref{eq:s-bound}, the bound for $\partial_t^2\varLambda_\eps d$ that follows from \eqref{eq:lifting}, and $\eps^{1/2}\lesssim\rho$,
\begin{equation}\label{eq:small_s_eps}
\|s^\eps\|_{\mathcal Y}
\le C_\beta(T)\bigl(\|Q_\eps\|_{L^2(0,T;L^2(\varOmega_\eps))}+\|\partial_t^2\varLambda_\eps d\|_{L^2(0,T;L^2(\varOmega_\eps))}\bigr)
\lesssim(\rho+\eps^{1/2})M_u
\lesssim\rho\,M_u .
\end{equation}
Finally, by \eqref{eq:R-decomposition}, the triangle inequality, and the bounds \eqref{eq:Lambda_eps}, \eqref{eq:r2_eps}, and \eqref{eq:small_s_eps} for $\varLambda_\eps d$, $r_2^\eps$, and $s^\eps$, respectively, we obtain
\[
\|\reps\|_{\mathcal Y}\le\|\varLambda_\eps d\|_{\mathcal Y}+\|r_2^\eps\|_{\mathcal Y}+\|s^\eps\|_{\mathcal Y}\lesssim(\eps^{1/2}+\rho)M_u\lesssim\rho ,
\]
which is \eqref{eq:estimate}.
\end{proof}

\begin{remark}\label{rem:Linfty}
The $L^\infty$-in-time analogue of \eqref{eq:estimate},
\[
\|\reps\|_{L^\infty(0,T;H^1(\varOmega_\eps))}+\|\partial_t\reps\|_{L^\infty(0,T;L^2(\varOmega_\eps))}\lesssim\rho(\eps),
\]
which corresponds to \cite[Prop.~4.8]{Kahlaoui2025} and implies \eqref{eq:estimate}, holds under additional time regularity of the data.
In the proof of Theorem~\ref{thm:estimate}, $\varLambda_\eps d$ and $r_2^\eps$ are bounded pointwise in $t$, by \eqref{eq:lifting} and $u,\partial_tu\in C([0,T];H^2(\varOmega))$.
For $s^\eps$, Theorem~\ref{thm:time}(c) with $m=1$, $q=0$ and $F=S_\eps$ replaces Theorem~\ref{thm:wp}(b).
It requires $S_\eps(\cdot,0)=0$, which holds because $S_\eps=0$ on $(0,t_0)$, and $S_\eps\in H^1(0,T;L^2(\varOmega_\eps))$, which holds if $\partial_t^3u\in L^2(0,T;H^2(\varOmega))$.
By Theorem~\ref{thm:space} with $B=\emptyset$ and $m=4$, the latter is true if, in addition to Assumption~\ref{ass:data}, $g\in H^6(0,T;L^2(\varGamma))\cap H^3(0,T;H^{1/2}(\varGamma))$.
We do not pursue this, since only the $L^2$-in-time bound is used below.
\end{remark}

\begin{lemma}\label{lem:duality}
Let Assumption~\ref{ass:adjoint}(a) hold, let $\eps\in(0,\eps_0)$, and let $\eta\in H^2(0,T;L^2(\varOmega_\eps))\cap L^2(0,T;H^2(\varOmega_\eps))$ be complex valued, satisfying for a.e.\ $t$
\begin{equation*}
\left\{
\begin{aligned}
\partial_t^2\eta-\Delta\eta &= 0 &&\text{in }\varOmega_\eps\times\interval,\\
\partial_n\eta+\ii\beta\eta &= 0 &&\text{on }\varGamma\times\interval,\\
\eta(\cdot,0)=\partial_t\eta(\cdot,0) &= 0 &&\text{in }\varOmega_\eps.
\end{aligned}
\right.
\end{equation*}
Let $n$ be the unit normal on $\varSigma_\eps$ pointing out of $B_\eps$. Then
\begin{equation}\label{eq:duality}
\int_0^T\!\!\int_{\varOmega_\eps}\ii\,u_i\,\overline\eta\,dx\,dt
=\int_0^T\!\!\int_{\varSigma_\eps}\bigl(\partial_nv\,\overline\eta-v\,\partial_n\overline\eta\bigr)\,ds\,dt.
\end{equation}
\end{lemma}

\begin{proof}
We move the wave operator from $v$ to $\eta$ by two integrations by parts (IBPs) in time and Green's second identity in space. The time boundary terms vanish because of the initial conditions of $\eta$ and the final conditions of $v$, and the contribution of $\varGamma$ vanishes because of the two Robin conditions; only the boundary $\varSigma_\eps$ of the hole remains.

Let $\nu$ be the outward unit normal of $\varOmega_\eps$, so $\nu=n$ on $\varGamma$ and $\nu=-n$ on $\varSigma_\eps$.
By Remark~\ref{rem:adjoint-reg} \fergy{and the hypothesis on $\eta$}, $v,\eta\in H^2(0,T;L^2(\varOmega_\eps))\cap L^2(0,T;H^2(\varOmega_\eps))$, so all integrals below are defined.
Using $\ii u_i=\partial_t^2v-\Delta v$ from \eqref{eq:adjoint} (Remark~\ref{rem:adjoint-reg}), two IBPs in $t$, and $\partial_t^2\overline\eta=\Delta\overline\eta$ (the conjugate of the equation for $\eta$),
\begin{align*}
\int_0^T\!\!\int_{\varOmega_\eps}\ii\,u_i\,\overline\eta\,dx\,dt
&=\int_0^T\!\!\int_{\varOmega_\eps}\bigl(\partial_t^2v-\Delta v\bigr)\overline\eta\,dx\,dt\\
&=\int_0^T\!\!\int_{\varOmega_\eps}\bigl(v\,\partial_t^2\overline\eta-\Delta v\,\overline\eta\bigr)\,dx\,dt
+\Bigl[\int_{\varOmega_\eps}\bigl(\partial_tv\,\overline\eta-v\,\partial_t\overline\eta\bigr)\,dx\Bigr]_{t=0}^{t=T}\\
&=\int_0^T\!\!\int_{\varOmega_\eps}\bigl(v\,\Delta\overline\eta-\Delta v\,\overline\eta\bigr)\,dx\,dt,
\end{align*}
where the bracket vanishes because $v(\cdot,T)=\partial_tv(\cdot,T)=0$ and $\eta(\cdot,0)=\partial_t\eta(\cdot,0)=0$.
Green's second identity on $\varOmega_\eps$, with $\partial\varOmega_\eps=\varGamma\cup\varSigma_\eps$, gives
\begin{align*}
\int_0^T\!\!\int_{\varOmega_\eps}\bigl(v\,\Delta\overline\eta-\Delta v\,\overline\eta\bigr)\,dx\,dt
&=\int_0^T\!\!\int_{\partial\varOmega_\eps}\bigl(v\,\partial_\nu\overline\eta-\partial_\nu v\,\overline\eta\bigr)\,ds\,dt\\
&=\int_0^T\!\!\int_{\varGamma}\bigl(v\,\partial_n\overline\eta-\partial_nv\,\overline\eta\bigr)\,ds\,dt
-\int_0^T\!\!\int_{\varSigma_\eps}\bigl(v\,\partial_n\overline\eta-\partial_nv\,\overline\eta\bigr)\,ds\,dt .
\end{align*}
On $\varGamma$, $\partial_n\overline\eta=\overline{-\ii\beta\eta}=\ii\beta\,\overline\eta$ (since $\beta\in\RR$) and $\partial_nv=\ii\beta\,v$ (Remark~\ref{rem:adjoint-reg}), so
\[
v\,\partial_n\overline\eta-\partial_nv\,\overline\eta=\ii\beta\,v\,\overline\eta-\ii\beta\,v\,\overline\eta=0
\quad\text{on }\varGamma,
\]
and the $\varGamma$-integral vanishes.
Combining the two displays gives \eqref{eq:duality}.
\end{proof}

\begin{lemma}\label{lem:exact}
Let Assumption~\ref{ass:adjoint}(a) hold and $\eps\in(0,\eps_0)$. Then
\begin{equation}\label{eq:exact-identity}
J(B_\eps)-J(\emptyset)=A_1(\eps)+A_2(\eps)+A_3(\eps),
\end{equation}
where
\begin{equation}\label{eq:A-terms}
\left\{
\begin{aligned}
A_1(\eps) &\coloneqq\operatorname{Re}\int_0^T\!\!\int_{\varSigma_\eps}\bigl(\partial_nv\,\overline{\weps}-v\,\partial_n\overline{\weps}\bigr)\,ds\,dt,\\
A_2(\eps) &\coloneqq\frac12\int_0^T\!\!\int_{\varOmega_\eps}|\operatorname{Im}\weps|^2\,dx\,dt,\\
A_3(\eps) &\coloneqq-\frac12\int_0^T\!\!\int_{B_\eps}|u_i|^2\,dx\,dt.
\end{aligned}
\right.
\end{equation}
\end{lemma}

\begin{proof}
We expand the difference of the costs to second order in $\operatorname{Im}\weps$ and express the first-order term through the adjoint state by Lemma~\ref{lem:duality}.
The lemma applies to $\eta=\weps$ (see~\eqref{eq:epsilon_functions}): $\weps$ has the required regularity $\weps\in H^2(0,T;H^2(\varOmega_\eps))$ by \eqref{eq:regularity_w_epsilon}, and satisfies the three conditions of that lemma by \eqref{eq:Z-problem}.

Since $\ueps_i\coloneqq\operatorname{Im}\ueps=u_i+\operatorname{Im}\weps$ and $u_i$ is real valued,
\[
|\ueps_i|^2-|u_i|^2
=2u_i\operatorname{Im}\weps
+|\operatorname{Im}\weps|^2.
\]
Hence, by \eqref{eq:ccbm-cost}, $\varOmega=\varOmega_\eps\cup\overline{B_\eps}$ and $|\partial B_\eps|=0$,
\begin{align*}
J(B_\eps)-J(\emptyset)
&=\frac12\int_0^T\int_{\varOmega_\eps}
\bigl(|\ueps_i|^2-|u_i|^2\bigr)\,dx\,dt
-\frac12\int_0^T\int_{B_\eps}|u_i|^2\,dx\,dt\\
&=\int_0^T\int_{\varOmega_\eps}
u_i\operatorname{Im}\weps\,dx\,dt
+\frac12\int_0^T\int_{\varOmega_\eps}
|\operatorname{Im}\weps|^2\,dx\,dt
-\frac12\int_0^T\int_{B_\eps}|u_i|^2\,dx\,dt\\
&=\operatorname{Re}\int_0^T\int_{\varOmega_\eps}
\ii u_i\overline{\weps}\,dx\,dt
+A_2(\eps)+A_3(\eps),
\end{align*}
where the last equality uses $\operatorname{Re}(\ii u_i\overline{\weps})=u_i\operatorname{Im}\weps$ for real $u_i$.
Finally, Lemma~\ref{lem:duality} gives
\[
\operatorname{Re}\int_0^T\int_{\varOmega_\eps}
\ii u_i\overline{\weps}\,dx\,dt
=A_1(\eps).
\]
Combining these identities proves \eqref{eq:exact-identity}.
\end{proof}

\begin{proposition}\label{prop:A23}
We have
\[
	A_2(\eps)+A_3(\eps)=O(\rho(\eps)^2)+O(\eps^2)=o(\rho(\eps)),
	\qquad \text{as }\eps\to0.
\]
\end{proposition}

\begin{proof}
The term $A_3$ is bounded by the area of the hole, and $A_2$, which is quadratic in $\weps$, is bounded by Theorem~\ref{thm:estimate}.

For $A_3$, we bound the integrand by its supremum on $\mathcal K_z\supset B_\eps$ (see~\eqref{ineq:estimate_3}) and use $|B_\eps|=\eps^2|\omega|$ (see~\eqref{eq:small-obstacle}):
\[
|A_3(\eps)|
\le\frac T2\,\|u_i\|^2_{L^\infty(\mathcal K_z\times\interval)}\,|B_\eps|
\le\frac T2\,\|u_i\|^2_{L^\infty(\mathcal K_z\times\interval)}\,|\omega|\, \eps^2
=O(\eps^2).
\]
For $A_2$, we have $\weps=\reps-\rho K$ by \eqref{eq:rho_notations}. Since $|\operatorname{Im}\weps|\le|\weps|$, the triangle inequality in $L^2(0,T;L^2(\varOmega_\eps))$, Theorem~\ref{thm:estimate} and Lemma~\ref{lem:K} give
\[
A_2(\eps)\le\frac12\,\|\weps\|^2_{L^2(0,T;L^2(\varOmega_\eps))}\le\frac12\Bigl(\|\reps\|_{\mathcal Y}+\rho\,\|K\|_{L^2(0,T;L^2(\varOmega_\eps))}\Bigr)^2\lesssim\rho^2 .
\]
Finally, $\rho^2=o(\rho)$ because $\rho\to0$, and $\eps^2=o(\rho)$ because $\eps^2|\log\eps|\to0$.
\end{proof}

For the next two results, let
\begin{equation}\label{eq:def_Mv_omegav}
M_v\coloneqq\|v\|_{L^\infty(\interval\times\mathcal K_z)}+\|\nabla v\|_{L^\infty(\interval\times\mathcal K_z)},\qquad\omega_v(\delta)\coloneqq\|\partial_t^2v\|_{L^2(\interval\times D(z,\delta))}.
\end{equation}
Here $M_v<\infty$ by Assumption~\ref{ass:adjoint}(b), and $\omega_v(\delta)\to0$ as $\delta\to0$ by Assumption~\ref{ass:adjoint}(a), Remark~\ref{rem:adjoint-reg} and the absolute continuity of the integral.

\begin{lemma}\label{lem:flux}
Let Assumption~\ref{ass:adjoint} hold.
Then, as $\eps\to0$,
\begin{equation}\label{eq:flux_rate_order}
\int_0^T\!\!\int_{\varSigma_\eps}v\,\partial_n\overline{\reps}\,ds\,dt=O\bigl(\rho(\eps)^{3/2}\bigr)+O\bigl(\rho(\eps)\,\omega_v(\eps^{1/4})\bigr)=o(\rho(\eps)).
\end{equation}
\end{lemma}

\begin{proof}
We again write $\rho = \rho(\eps)$, and throughout $\|\cdot\|_{L^2L^2}$ denotes the norm of $L^2(0,T;L^2(\varOmega_\eps))$.
Theorem~\ref{thm:estimate} controls $\reps$ only in the energy norm, which does not control the normal derivative $\partial_n\reps$ on $\varSigma_\eps$.
We therefore test the conjugate equation of $\reps$ against $\psi=\vartheta_\delta v$, where $\vartheta_\delta$ is a logarithmic cut-off equal to $1$ in a neighborhood of $\overline{B_\eps}$.
This turns the boundary integral into volume integrals (identity \eqref{eq:flux-identity}), which are estimated with Theorem~\ref{thm:estimate}; the logarithmic profile of $\vartheta_\delta$ makes $\|\nabla\vartheta_\delta\|_{L^2}$ small.

We shall use the following facts.
\begin{enumerate}[label=(\roman*)]
\item $\reps\in H^2(0,T;H^2(\varOmega_\eps))$ and $\reps(\cdot,0)=\partial_t\reps(\cdot,0)=0$.
Indeed, $\weps$ has these properties by \eqref{eq:regularity_w_epsilon}.
Moreover $z\in B_\eps$, so $E(\cdot-z)\in C^\infty(\overline{\varOmega_\eps})$, and $u(z,\cdot)\in H^2(\interval)$ vanishes on $[0,t_0]$ by Corollary~\ref{cor:ccbm-reg}; hence $K=2\pi\,u(z,\cdot)\,E(\cdot-z)$ has the same properties.
\item $v\in H^2(0,T;L^2(\varOmega))\cap L^2(0,T;H^2(\varOmega))$ and $v(\cdot,T)=\partial_tv(\cdot,T)=0$ (Remark~\ref{rem:adjoint-reg}); $\partial_t^2v\in L^2(\interval\times\varOmega)$; and $M_v<\infty$ (Assumption~\ref{ass:adjoint}(b)).
\item The function $\varsigma\mapsto\varsigma^{1/2}|\log\varsigma|$ on $(0,1)$ has its maximum $2/\mathrm e<1$ at $\varsigma=\mathrm e^{-2}$. Hence $\eps^{1/2}|\log\eps|<1$, i.e.\ $\eps^{1/2}<\rho$, and therefore $\eps^{1/4}<\rho^{1/2}$.
\end{enumerate}

We now construct the cut-off function $\vartheta_\delta$.
For $\delta\in(0,1)$ with $\delta<d_z/2$, let
\[
\vartheta_\delta(x)\coloneqq\begin{cases}1,&|x-z|\le\delta^2,\\[2pt]\dfrac{\log(\delta/|x-z|)}{\log(1/\delta)},&\delta^2\le|x-z|\le\delta,\\[6pt]0,&|x-z|\ge\delta.\end{cases}
\]
The function $\vartheta_\delta$ is Lipschitz, radial, $0\le\vartheta_\delta\le1$, and $|\vartheta_\delta'(r)|=\tfrac{1}{r\log(1/\delta)}$ on $(\delta^2,\delta)$. Hence
\begin{equation}\label{eq:vartheta_L2_norm}
\|\nabla\vartheta_\delta\|^2_{L^2(\RR^2)}=\frac{2\pi}{\log^2(1/\delta)}\int_{\delta^2}^{\delta}\frac{dr}{r}=\frac{2\pi}{\log(1/\delta)}.
\end{equation}
Choose $\delta\coloneqq\eps^{1/4}$ and let $\eps<\min\{\eps_0,\,R_\omega^{-2},\,(d_z/2)^4\}$.
Then $\delta<\min\{1,d_z/2\}$ and $\eps R_\omega<\eps^{1/2}=\delta^2$.
Since $\overline{B_\eps}\subset D(z,\eps R_\omega)$, we get $\overline{B_\eps}\subset D(z,\delta^2)$, and $\vartheta_\delta=1$ on $D(z,\delta^2)$.

Put $\psi\coloneqq\vartheta_\delta v$. Then:
\begin{itemize}
\item $\operatorname{supp}\psi(\cdot,t)\subset\overline{D(z,\delta)}\subset\mathcal K_z$ and $\operatorname{dist}(\mathcal K_z,\varGamma)=d_z/2>0$, so $\psi=0$ near $\varGamma$;
\item $\psi=v$ on $D(z,\delta^2)\supset\overline{B_\eps}$, so $\psi=v$ on $\varSigma_\eps$;
\item by (ii), $\partial_t^j\psi=\vartheta_\delta\,\partial_t^jv$, $\psi\in H^2(0,T;L^2(\varOmega_\eps))$ and $\psi(\cdot,T)=\partial_t\psi(\cdot,T)=0$;
\item $\psi(\cdot,t)\in H^1(\varOmega_\eps)$ for almost every $t$, because $v(\cdot,t)\in H^2(\varOmega)$ and $\vartheta_\delta$ is bounded and Lipschitz.
\end{itemize}

We next derive the identity \eqref{eq:flux-identity}, which expresses the boundary integral in \eqref{eq:flux_rate_order} by volume integrals.
Conjugating \eqref{eq:R-problem} (the wave operator is real and $\rho\in\RR$) gives
\begin{equation}\label{eq:bar_r_epsilon}
	\partial_t^2\overline{\reps}-\Delta\overline{\reps}=\rho\,\partial_t^2\overline K\quad \text{ a.e.\ in $\varOmega_\eps\times\interval$}.
\end{equation}
We multiply \eqref{eq:bar_r_epsilon} by $\psi$ (without conjugation) and integrate over $\varOmega_\eps\times\interval$.
Since $\overline{\reps}, \psi \in H^2(0,T;L^2(\varOmega_\eps))$, two IBPs in $t$ give
\begin{equation}\label{eq:two_IBPs}
\int_0^T\!\!\int_{\varOmega_\eps}
\partial_t^2\overline{\reps}\,\psi\,dx\,dt
=
\int_0^T\!\!\int_{\varOmega_\eps}
\overline{\reps}\,\partial_t^2\psi\,dx\,dt
+
\Bigl[
\int_{\varOmega_\eps}
\bigl(
\partial_t\overline{\reps}\,\psi
-\overline{\reps}\,\partial_t\psi
\bigr)\,dx
\Bigr]_{t=0}^{t=T},
\end{equation}
and the bracket vanishes because $\reps(\cdot,0)=\partial_t\reps(\cdot,0)=0$ by (i) and $\psi(\cdot,T)=\partial_t\psi(\cdot,T)=0$.
For almost every $t$ we have $\overline{\reps}(\cdot,t)\in H^2(\varOmega_\eps)$ and $\psi(\cdot,t)\in H^1(\varOmega_\eps)$, so Green's first formula gives
\begin{equation}\label{eq:Greens_first_formula}
-\int_{\varOmega_\eps}\Delta\overline{\reps}\,\psi\,dx
=\int_{\varOmega_\eps}\nabla\overline{\reps}\cdot\nabla\psi\,dx-\int_{\varGamma\cup\varSigma_\eps}\partial_\nu\overline{\reps}\,\psi\,ds .
\end{equation}
On $\varGamma$, $\psi=0$. On $\varSigma_\eps$, $\nu=-n$ and $\psi=v$, so $-\int_{\varSigma_\eps}\partial_\nu\overline{\reps}\,\psi\,ds=\int_{\varSigma_\eps}v\,\partial_n\overline{\reps}\,ds$.
Combining \eqref{eq:bar_r_epsilon}, \eqref{eq:two_IBPs}, and \eqref{eq:Greens_first_formula}, we get
\begin{align*}
\rho\int_0^T\!\!\int_{\varOmega_\eps}\partial_t^2\overline K\,\psi\,dx\,dt
&=\int_0^T\!\!\int_{\varOmega_\eps}
\bigl(\overline{\reps}\,\partial_t^2\psi-\Delta\overline{\reps}\,\psi\bigr)\,dx\,dt\\
&=\int_0^T\!\!\int_{\varOmega_\eps}
\bigl(\overline{\reps}\,\partial_t^2\psi
+\nabla\overline{\reps}\cdot\nabla\psi\bigr)\,dx\,dt
+\int_0^T\!\!\int_{\varSigma_\eps}
v\,\partial_n\overline{\reps}\,ds\,dt.
\end{align*}
Rearranging gives
\begin{equation}\label{eq:flux-identity}
\int_0^T\!\!\int_{\varSigma_\eps}v\,\partial_n\overline{\reps}\,ds\,dt
=\rho\int_0^T\!\!\int_{\varOmega_\eps}\partial_t^2\overline K\,\psi\,dx\,dt-\int_0^T\!\!\int_{\varOmega_\eps}\Bigl(\nabla\overline{\reps}\cdot\nabla\psi+\overline{\reps}\,\partial_t^2\psi\Bigr)dx\,dt.
\end{equation}

We now bound the factors on the right-hand side of \eqref{eq:flux-identity}.
\begin{itemize}
\item[(J1)] Recall that $\psi = \vartheta_\delta v$; we use \eqref{eq:vartheta_L2_norm} and the notation \eqref{eq:def_Mv_omegav}.
Since $\nabla\psi=\vartheta_\delta\nabla v+v\nabla\vartheta_\delta$, $\operatorname{supp}\vartheta_\delta\subset\overline{D(z,\delta)}\subset\mathcal K_z$, $0\le\vartheta_\delta\le1$, $|v|,|\nabla v|\le M_v$ a.e.\ in $\interval\times\mathcal K_z$, and $|D(z,\delta)|^{1/2}=\sqrt\pi\,\delta$, we have
\begin{align*}
\|\vartheta_\delta\nabla v\|_{L^2L^2}&\le M_v\bigl(T\,|D(z,\delta)|\bigr)^{1/2}=\sqrt{\pi T}\,M_v\,\delta,\\
\|v\,\nabla\vartheta_\delta\|_{L^2L^2}&\le\sqrt T\,M_v\,\|\nabla\vartheta_\delta\|_{L^2(\RR^2)}=\sqrt{2\pi T}\,M_v\bigl(\log(1/\delta)\bigr)^{-1/2}.
\end{align*}
Hence
\[
\|\nabla\psi\|_{L^2L^2}\le\sqrt{\pi T}\,M_v\,\delta+\sqrt{2\pi T}\,M_v\bigl(\log(1/\delta)\bigr)^{-1/2}.
\]

\item[(J2)] Since $\partial_t^2\psi=\vartheta_\delta\,\partial_t^2v$ and $0\le\vartheta_\delta\le1$ with $\operatorname{supp}\vartheta_\delta\subset\overline{D(z,\delta)}$, we get, using \eqref{eq:def_Mv_omegav},
\[
\|\partial_t^2\psi\|_{L^2L^2}\le\|\partial_t^2v\|_{L^2(\interval\times D(z,\delta))}=\omega_v(\delta).
\]

\item[(J3)] Since $E$ is real, $\partial_t^2\overline K(x,t)=2\pi\,\overline{\partial_t^2u(z,t)}\,E(x-z)$, and $|\psi|\le M_v\mathbf 1_{D(z,\delta)}$ a.e.\ in $\interval\times\varOmega_\eps$.
For $\delta<1$, polar coordinates give
\[
\int_{D(z,\delta)}|E(x-z)|\,dx=\int_0^\delta r\,|\log r|\,dr=\frac{\delta^2}{2}|\log\delta|+\frac{\delta^2}{4}\le\Bigl(\frac1{2\mathrm e}+\frac14\Bigr)\delta\le\delta,
\]
where we used $\delta|\log\delta|\le1/\mathrm e$.
By the Cauchy--Schwarz inequality in $t$ and \eqref{ineq:estimate_2},
\[
\Bigl|\int_0^T\!\!\int_{\varOmega_\eps}\partial_t^2\overline K\,\psi\,dx\,dt\Bigr|
\le2\pi M_v\,\sqrt T\,\|\partial_t^2u(z,\cdot)\|_{L^2(\interval)}\int_{D(z,\delta)}|E(x-z)|\,dx
\le c_K\,\delta,
\]
where $c_K\coloneqq2\pi\sqrt T\,C_S\,M_u\,M_v$.

\item[(J4)] By (i) and Theorem~\ref{thm:estimate}, with $C_R$ the constant in \eqref{eq:estimate} (independent of $\eps$),
\[
\|\reps\|_{L^2L^2}+\|\nabla\reps\|_{L^2L^2}\le2\,\|\reps\|_{L^2(0,T;H^1(\varOmega_\eps))}\le2\,\|\reps\|_{\mathcal Y}\le2\,C_R\,\rho .
\]
\end{itemize}

It remains to combine these bounds. Applying the Cauchy--Schwarz inequality to the volume terms in \eqref{eq:flux-identity} and using (J1)--(J4),
\[
\Bigl|\int_0^T\!\!\int_{\varSigma_\eps}v\,\partial_n\overline{\reps}\,ds\,dt\Bigr|
\le\rho\,c_K\,\delta
+2C_R\,\rho\Bigl(\sqrt{\pi T}\,M_v\,\delta+\sqrt{2\pi T}\,M_v\bigl(\log(1/\delta)\bigr)^{-1/2}\Bigr)
+2C_R\,\rho\,\omega_v(\delta).
\]
Since $\delta=\eps^{1/4}$, we have $\log(1/\delta)=\tfrac14\log(1/\eps)=\tfrac{1}{4\rho}$, so $(\log(1/\delta))^{-1/2}=2\rho^{1/2}$; moreover, $\delta<\rho^{1/2}$ by (iii).
Therefore
\[
\Bigl|\int_0^T\!\!\int_{\varSigma_\eps}v\,\partial_n\overline{\reps}\,ds\,dt\Bigr|
\le C\,\rho^{3/2}+2C_R\,\rho\,\omega_v(\eps^{1/4}),
\qquad
C\coloneqq c_K+2C_R\sqrt{\pi T}\,M_v+4C_R\sqrt{2\pi T}\,M_v ,
\]
and $C$ does not depend on $\eps$.
Finally, $\rho^{3/2}=\rho\cdot\rho^{1/2}=o(\rho)$, and $\omega_v(\eps^{1/4})\to0$ as $\eps\to0$ because $\partial_t^2v\in L^2(\interval\times\varOmega)$ by (ii) and $|\interval\times D(z,\eps^{1/4})|\to0$ (absolute continuity of the integral).
This proves \eqref{eq:flux_rate_order}.
\end{proof}

To complete our preparation, we \fergy{derive the asymptotic expansion of} $A_1(\eps)$.
\begin{proposition}\label{prop:A1}
Let Assumption~\ref{ass:adjoint} hold. Then, as $\eps\to0$,
\begin{equation}\label{eq:order_of_A1}
A_1(\eps)=-2\pi\,\rho(\eps)\operatorname{Re}\int_0^Tv(z,t)\,\overline{u(z,t)}\,dt+o(\rho(\eps)).
\end{equation}
\end{proposition}

\begin{proof}
We split $A_1$ into three terms and show that only the flux of $K$ through $\varSigma_\eps$ contributes at order $\rho$. We write $\rho = \rho(\varepsilon)$.
By \eqref{eq:A-terms}, and since $\overline{\weps}=-\rho\overline K+\overline{\reps}$ by \eqref{eq:rho_notations} and $\rho\in\RR$, we have
\[
A_1(\eps)
=\underbrace{\operatorname{Re}\int_0^T\!\!\int_{\varSigma_\eps}\partial_nv\,\overline{\weps}\,ds\,dt}_{A_{11}}
+\underbrace{\rho\operatorname{Re}\int_0^T\!\!\int_{\varSigma_\eps}v\,\partial_n\overline K\,ds\,dt}_{A_{12}}
\underbrace{-\operatorname{Re}\int_0^T\!\!\int_{\varSigma_\eps}v\,\partial_n\overline{\reps}\,ds\,dt}_{A_{13}}.
\]

For $A_{13}$, \fergy{Lemma~\ref{lem:flux} gives} $A_{13}=o(\rho)$.

Meanwhile, for $A_{11}$, we note the following\fergy{:}
\begin{itemize}
\item $\weps=-u$ on $\varSigma_\eps$ by \eqref{eq:Z-problem};
\item $\varSigma_\eps\subset\overline{B_\eps}\subset\mathcal K_z$ by \eqref{eq:inclusions};
\item $|\varSigma_\eps|=\eps|\partial\omega|$ by \eqref{eq:small-obstacle};
\item $\|u\|_{L^\infty(\mathcal K_z\times\interval)}\le C_SM_u$ by \eqref{ineq:estimate_3}; and,
\item for almost every $t$, $\nabla v(\cdot,t)\in H^1(\varOmega)$ by Assumption~\ref{ass:adjoint}(a), with $|\nabla v(\cdot,t)|\le M_v$ a.e. in $\mathcal K_z$ by \eqref{eq:def_Mv_omegav} and Assumption~\ref{ass:adjoint}(b).
\end{itemize}
The last property implies $|\partial_nv|\le M_v$ on $\varSigma_\eps$, since traces of $H^1$ functions inherit almost-everywhere bounds valid in a neighborhood of the surface.
Hence
\[
|A_{11}|\le\int_0^T\!\!\int_{\varSigma_\eps}|\partial_nv|\,|u|\,ds\,dt\le T\,M_v\,\|u\|_{L^\infty(\mathcal K_z\times\interval)}\,|\varSigma_\eps|=O(\eps).
\]

Lastly, for $A_{12}$, we argue as follows.
Since $\overline K(x,t)=2\pi\,\overline{u(z,t)}\,E(x-z)$ with $E$ real by \eqref{eq:K}, and $z\in B_\eps$ because $0\in\omega$, \eqref{eq:flux} gives $\int_{\varSigma_\eps}\partial_n\overline K\,ds=-2\pi\overline{u(z,t)}$.
Adding and subtracting $v(z,t)$, we obtain
\[
A_{12}= -2\pi\,\rho\operatorname{Re}\int_0^T v(z,t)\,\overline{u(z,t)}\,dt\ +\ \rho\,\mathfrak R_\eps,
\qquad \qquad
\mathfrak R_\eps\coloneqq\operatorname{Re}\int_0^T\!\!\int_{\varSigma_\eps}\bigl(v(x,t)-v(z,t)\bigr)\,\partial_n\overline K\,ds\,dt .
\]
The first term is the leading term in \eqref{eq:order_of_A1}.
Thus, it remains to show that $\mathfrak R_\eps=O(\eps)$.

Since $\omega$ is open and $0\in\omega$, there is $r_{\mathrm{in}}>0$ with $D(0,r_{\mathrm{in}})\subset\omega$; hence $|y|\ge r_{\mathrm{in}}$ for $y\in\partial\omega$.
Since $\varSigma_\eps=z+\eps\,\partial\omega$ by \eqref{eq:small-obstacle}, we get $|x-z|\ge\eps r_{\mathrm{in}}$ on $\varSigma_\eps$, and $\int_{\varSigma_\eps}|x-z|^{-1}ds\le|\partial\omega|/r_{\mathrm{in}}$ (because $|\varSigma_\eps|=\eps|\partial\omega|$).
For almost every $t$, $v(\cdot,t)\in H^2(\varOmega)\subset C(\overline\varOmega)$ (Assumption~\ref{ass:adjoint}(a) and \eqref{eq:H2eta_estimate_1}) and $|\nabla v(\cdot,t)|\le M_v$ a.e. in the convex set $D(z,d_z/2)$ (by \eqref{eq:def_Mv_omegav}), so $v(\cdot,t)$ is $M_v$-Lipschitz there.
Since $\varSigma_\eps\subset\overline{B_\eps}\subset D(z,\eps R_\omega)\subset D(z,d_z/2)$ (see \eqref{eq:inclusions} and note that $\eps R_\omega<\eps_0R_\omega<d_z/2$), this gives
\[
	|v(x,t)-v(z,t)|\le M_v\,\eps R_\omega, \qquad \text{for $x\in\varSigma_\eps$}.
\]
Moreover, by \eqref{eq:K} and $|\nabla E(y)|=1/(2\pi|y|)$,
\[
	|\partial_n\overline K|\le2\pi|u(z,t)||\nabla E(x-z)|=|u(z,t)|/|x-z|.
\]
Hence
\[
|\mathfrak R_\eps|\le\int_0^T\eps R_\omega M_v\,|u(z,t)|\int_{\varSigma_\eps}\frac{ds}{|x-z|}\,dt\le\eps R_\omega M_v\,T\,\|u\|_{L^\infty(\mathcal K_z\times\interval)}\,\frac{|\partial\omega|}{r_{\mathrm{in}}}=O(\eps).
\]

Combining the three terms, $A_1(\eps)=-2\pi\rho\operatorname{Re}\int_0^Tv(z,t)\overline{u(z,t)}\,dt+O(\eps)+O(\eps\rho)+o(\rho)$.
Since $\rho=1/|\log\eps|$ by \eqref{eq:small-obstacle}, $\eps/\rho=\eps|\log\eps|\to0$, so $O(\eps)+O(\eps\rho)=o(\rho)$, and
\[
A_1(\eps)=-2\pi\,\rho\operatorname{Re}\int_0^T v(z,t)\,\overline{u(z,t)}\,dt+o(\rho).
\]
\end{proof}

Now we present the main result of this section.
\begin{theorem}\label{thm:topological}
Let Assumptions~\ref{ass:data} and~\ref{ass:adjoint} hold, let $\beta>0$, $z\in\varOmega$, let $\omega\subset\RR^2$ be a bounded domain of class $C^\infty$ containing $0$, and let $B_\eps=z+\eps\omega$. Then, as $\eps\to0$,
\begin{equation}\label{eq:topological-expansion}
J(B_\eps)=J(\emptyset)-2\pi\rho(\eps)\operatorname{Re}\int_0^Tv(z,t)\,\overline{u(z,t)}\,dt+o(\rho(\eps)),
\qquad\rho(\eps)=1/|\log\eps|.
\end{equation}
\end{theorem}

\begin{proof}
By Lemma~\ref{lem:exact}, we see that $J(B_\eps)-J(\emptyset)=A_1+A_2+A_3$.
Proposition~\ref{prop:A1} gives the expansion of $A_1$, and Proposition~\ref{prop:A23} shows that $A_2+A_3=o(\rho)$.
Hence, we obtain \eqref{eq:topological-expansion}.
\end{proof}

\subsection{Topological derivative}\label{subsec:topological-derivative}
Under Assumption~\ref{ass:adjoint}, Theorem~\ref{thm:topological} shows that the limit below exists for every fixed profile $\omega$ in the perturbation setting of Section~\ref{sec:topological}, and that its value is independent of $\omega$.
We define the topological derivative at $z$ by
\begin{equation}\label{eq:ccbm-topological-gradient}
\begin{aligned}
\topgrad(z)
\coloneqq\lim_{\eps\downarrow0}\frac{J(B_\eps)-J(\emptyset)}{\rho(\eps)}
&=-2\pi\operatorname{Re}\int_0^T v(z,t)\,\overline{u(z,t)}\,dt\\
&=-2\pi\int_0^T\bigl[v_r(z,t)\,u_r(z,t)+v_i(z,t)\,u_i(z,t)\bigr]\,dt,
\end{aligned}
\end{equation}
where $u=u_\emptyset=u_r+\ii u_i$ satisfies \eqref{eq:ccbm-state} with $B=\emptyset$ and $v=v_r+\ii v_i$ is the adjoint state; the last identity follows from $\operatorname{Re}(v\,\overline u)=v_ru_r+v_iu_i$.

\begin{proposition}\label{prop:welldef}
Let $U\Subset\varOmega$ be a disc with $z\in U$.
\begin{enumerate}[label=(\roman*)]
\item If $u(z,\cdot),\,v(z,\cdot)\in L^2(\interval)$,  then the integral in \eqref{eq:ccbm-topological-gradient} exists.
More generally, the integral exists whenever $v(z,\cdot)\overline{u(z,\cdot)}\in L^1(\interval)$.
\item If $u,v\in L^2(0,T;H^{1+\delta}(U))$ for some $\delta\in(0,1)$, then $u(z,\cdot),v(z,\cdot)\in L^2(\interval)$.
\end{enumerate}
\end{proposition}

\begin{proof}
(i) follows from Cauchy--Schwarz.
For (ii), the embedding $H^{1+\delta}(U)\hookrightarrow C^{0,\alpha}(\overline U)$, valid in 2D for every $\alpha<\delta$, gives
$|w(z,t)|\le C\|w(t)\|_{H^{1+\delta}(U)}$ for a.e. $t$ and $w\in\{u,v\}$, with $C$ independent of $t$.
\fergy{Squaring and integrating over $\interval$ gives the claim; the integral in \eqref{eq:ccbm-topological-gradient} then exists by~(i).}
\end{proof}

By Proposition~\ref{prop:welldef}(ii), Assumption~\ref{ass:data} and Assumption~\ref{ass:adjoint}(a) suffice for the integral in \eqref{eq:ccbm-topological-gradient} to be well defined; Assumption~\ref{ass:adjoint}(b) is used only for the expansion.
%
%
%
\begin{remark}\label{rem:remainder}
Any dependence on $\omega$ is contained in the remainder.
The topological derivative $\topgrad$ is the space--time correlation of $u$ and $v$, both linear in $(g,f)$, and hence quadratic in the data.
If moreover $\partial_t^2v\in L^2(0,T;L^\infty(\mathcal K_z))$, then $\omega_v(\delta)\le\sqrt\pi\,\delta\,\|\partial_t^2v\|_{L^2(0,T;L^\infty(\mathcal K_z))}$, Lemma~\ref{lem:flux} gives $O(\rho^{3/2})$, and the remainders in Propositions~\ref{prop:A23} and~\ref{prop:A1} combine to
\[
J(B_\eps)-J(\emptyset)-\rho(\eps)\,\topgrad(z)=O\bigl(\rho(\eps)^{3/2}\bigr)\qquad\text{as }\eps\to0;
\]
without this additional assumption, Theorem~\ref{thm:topological} gives only $o(\rho)$.
\end{remark}
%
%
\section{Reconstruction procedure and numerical implementation}\label{sec:numerics}

To implement Theorem~\ref{thm:topological}, we follow the one-shot reconstruction procedure of \cite{Kahlaoui2024,Kahlaoui2025,KahlaouiHrizi2026}.

\subsection{Reconstruction algorithm}\label{subsec:alg}

Under the assumptions of Theorem~\ref{thm:topological}, if $\topgrad(z)<0$, then $J(B_\eps)<J(\emptyset)$ for all sufficiently small $\eps$.
We use this as a heuristic selection rule: the obstacle is sought where the topological derivative is most negative.
To keep the sampling points at a positive distance from $\varGamma$, fix $\mu>0$ and let $\varOmega^\mu\coloneqq\{x\in\varOmega \mid \operatorname{dist}(x,\varGamma)\ge\mu\}$.
Let $\topgrad_{\min}<0$ be the most negative value of $\topgrad$ in $\varOmega^\mu$ (if $\topgrad\ge0$ on $\varOmega^\mu$, the rule is void).
In all experiments, we set $\mu=0.1$.

For each $\theta\in[0,1]$, define the level set
\[
B_\theta\coloneqq\bigl\{x\in\varOmega^\mu \mid \topgrad(x)\le\theta\,\topgrad_{\min}\bigr\},\qquad
\varOmega_\theta\coloneqq\varOmega\setminus\overline{B_\theta},
\]
which satisfies $B_\theta\Subset\varOmega$ by construction.
We assume that \corr{the interior of} $B_\theta$ is an admissible candidate obstacle. 

The threshold $\theta^\dagger$ is chosen as a minimizer of the CCBM cost $J(B_\theta)$, which uses only the measured data $(g,f)$: for each $\theta$, one solves the CCBM state \eqref{eq:ccbm-state} on $\varOmega_\theta$ and evaluates \eqref{eq:ccbm-cost}.
The exact obstacle $\Bstar$ is never used to select a reconstruction; it enters only the error functional
\begin{equation}\label{eq:errorOmega}
\textsf{Err}(B)\coloneqq\frac{|\Bstar\cup B|-|\Bstar\cap B|}{|\Bstar|},
\end{equation}
a ground-truth-based evaluation measure for synthetic experiments, used in \cite[(4.1)]{Kahlaoui2024} and \cite[(5.82)]{Kahlaoui2025}.
See also \cite[(5.9)]{KahlaouiHrizi2026}.

\begin{algorithm}[H]
\caption{}
\label{alg:ccbm}
\begin{algorithmic}[1]
\STATE Prescribe $g$, measure $f$ on $\varGamma$, and fix $\beta>0$.
\STATE Solve \eqref{eq:ccbm-state} with $B=\emptyset$ for $u$.
\STATE Solve \eqref{eq:adjoint} for $v$.
\STATE Evaluate $\topgrad(x)$ at each $x\in\varOmega^\mu$ using \eqref{eq:ccbm-topological-gradient}.
\STATE For a finite set $\varTheta\subset(0,1)$, find $\theta^\dagger\in\argmin_{\theta\in\varTheta}J(B_\theta)$ and return $B_{\theta^\dagger}$.
\end{algorithmic}
\end{algorithm}

The threshold $\theta^\dagger$ is selected from a finite set $\varTheta$ because each value of $\theta$ requires a separate solve of the state problem; the endpoints $\theta=0$ and $\theta=1$ are excluded.

Let us consider the case of a single disc.
The boundary of $B_\theta$ is mesh dependent, and a level set is poorly resolved when the obstacle is small compared with the mesh.
For obstacles that are discs, we therefore use $\topgrad$ only to localize the obstacle and determine its size from the cost.
The unknown is the pair $(z,r)$ and the candidate is $D(z,r)$.
The center $z^\dagger$ is either a minimizer $z_{\min}$ of $\topgrad$ over $\varOmega^\mu$ (the location rule of \fergy{\cite[Sec.~5.2]{Kahlaoui2025}}), or the centroid of the set $\{x\in\varOmega^\mu\cap D(z_{\min},R_c) \mid \topgrad(x)\le\theta_c\,\topgrad_{\min}\}$, which is less sensitive to a single nodal value.
The radius is then obtained from the one-dimensional problem $\min_rJ(D(z^\dagger,r))$.
Since $J(\Bstar)=0\le J(B)$ for every admissible $B$ (Proposition~\ref{prop:zero-cost}), if $z^\dagger$ were the exact center, the exact radius would minimize $r\mapsto J(D(z^\dagger,r))$; in general, $r^\dagger$ is the best radius for the estimated center.
This variant is formulated for a single disc\fergy{;} see Algorithm~\ref{alg:disc}.
%
%
%
\begin{algorithm}[H]
\caption{}
\label{alg:disc}
\begin{algorithmic}[1]
\STATE Prescribe $g$, measure $f$, fix $\beta>0$, and compute $u$, $v$ and $\topgrad$ on $\varOmega^\mu$ as in Algorithm~\ref{alg:ccbm}.
\STATE Compute the center $z^\dagger$ (minimizer $z_{\min}$ of $\topgrad$ over $\varOmega^\mu$, or centroid rule above).
\STATE Fix an equispaced grid $\mathcal R=\{r_1<\dots<r_{N_r}\}\subset[r_{\min},r_{\max}]$ and discard radii with $\operatorname{dist}(D(z^\dagger,r),\varGamma)<d_{\min}$.
\STATE Compute $J(D(z^\dagger,r))$ for $r\in\mathcal R$ and let $\bar r$ be a minimizer on the grid.
\STATE If $\bar r$ is not an endpoint of $\mathcal R$, fit a parabola through the values of $J$ at $\bar r$ and its two neighbors and let $r^\dagger$ be its minimizer, provided that this lowers $J$; otherwise set $r^\dagger=\bar r$.
\STATE Return $D(z^\dagger,r^\dagger)$.
\end{algorithmic}
\end{algorithm}
%
%
%
Here, we choose $r_{\min}$ and $r_{\max}$ by trial and error; if the minimizer occurs at an endpoint, the interval is adjusted and the scan repeated. 
Algorithm~\ref{alg:ccbm} applies unchanged to several obstacles.
\subsection{Numerical setting}\label{subsec:setting}

We consider $\varOmega=D(0,1)$ as the computational domain.
All computations are performed in {\sc FreeFem++} \cite{Hecht2012} on an Apple M1 MacBook Pro with 16\,GB of RAM.
All wave problems are discretized in space using $\mathbb P_1$ finite elements and in time using the Newmark average-acceleration scheme, with time step $\Delta t=T/N_T$ and $t_n=n\Delta t$; see, e.g., \cite{zank2021newmark} and the references therein.
Throughout, we set $\Delta t=0.01$. Smaller time steps are expected to improve accuracy, but their effect is not investigated here.
%
%
%


The data are synthetically generated.
The excitation is
\[
g(x,t)=a_0\,p(t)\,(1+a_1x_1+a_2x_2),\qquad
p(t)=\begin{cases}\exp\!\bigl(1-\tfrac{1}{1-s^2}\bigr),& s\coloneqq\tfrac{t-t_c}{h_p},\ |s|<1,\\[2pt] 0,&\text{otherwise,}\end{cases}
\]
where $p\in C^\infty(\RR)$ is supported in $[t_c-h_p,t_c+h_p]$.
Hence $g$ vanishes on $[0,t_0]$ with $t_0\coloneqq t_c-h_p$, and the excitation satisfies Assumption~\ref{ass:data}.
The noise-free response $f$ is the trace of the forward state for the Dirichlet obstacle $\Bstar=D(z^{\star},r^{\star})$.
%
\fergy{To} avoid spatial inverse crimes (see \cite[p.~154]{ColtonKress2013}), the data-generating problem is solved on a finer mesh with twice as many boundary nodes on $\varGamma$ as the reconstruction meshes.
Its trace $f_h$ is then interpolated onto the reconstruction boundary nodes, with the same time step and scheme.

For noisy measurements, we set
\[
f_h^{\delta}(x_j,t_n)
=f_h(x_j,t_n)
+\delta_{\mathrm{noise}}\|\phi_h\|_\infty\xi_{j,n},
\qquad
\xi_{j,n}\sim\mathcal N(0,1)\ \text{i.i.d.},
\]
where $\|\phi_h\|_\infty$ is the maximum modulus of the discrete data-generating field over all nodes and time levels.
The random seed is fixed, and noise is added at every time level, including $[0,t_0]$; consequently, noisy measurements are not traces of forward states.

We discretize \eqref{eq:ccbm-cost} and \eqref{eq:ccbm-topological-gradient} as follows.
First, we compute the state $u_h$ and the time-reversed adjoint $\check v_h$ on the same obstacle-free mesh using the measured data.
Let $U^n$ and $\check V^n$ denote their respective nodal vectors at $t_n$. Since $\check V^{N_T-n}$ approximates $v(\cdot,t_n)$, the topological \fergy{derivative} at each mesh node $x_j$ is computed using the trapezoidal rule:
\[
\topgrad_h(x_j)
=-2\pi\sum_{n=0}^{N_T}
\varpi_n\operatorname{Re}\bigl(
\check V^{N_T-n}_j\,\overline{U^n_j}
\bigr),
\qquad
\varpi_n=
\begin{cases}
\Delta t/2, & n=0,N_T,\\
\Delta t, & 0<n<N_T.
\end{cases}
\]
The sampling set $\varOmega^\mu$ consists of mesh nodes at distance at least $\mu$ from $\varGamma$.
\fergy{For} each candidate obstacle $B$, we then solve the state problem on the corresponding mesh of $\varOmega_B$ and evaluate the discrete cost as
\[
J_h(B)
=\frac12\sum_{n=0}^{N_T}
\varpi_n\int_{\varOmega_B}
\bigl|\operatorname{Im}u_h^n\bigr|^2\,dx,
\]
where the state is computed using the same measured data, interpolated onto $\varGamma$.

We next specify the candidate domains and error measures.
For Algorithm~\ref{alg:ccbm}, we set $\varTheta=\{i/(|\varTheta|+1) \mid i=1,\dots,|\varTheta|\}$.
Unless otherwise specified, we set $|\varTheta|=40$.
For each $\theta\in\varTheta$, $B_\theta$ consists of the mesh elements in $\varOmega^\mu$ satisfying $\topgrad_h\le\theta\,\topgrad_{\min}$.
We solve the state problem on the mesh obtained by removing these elements and impose the homogeneous Dirichlet condition on the new boundary.
Candidates with area below $10^{-4}$ are discarded.
For Algorithm~\ref{alg:disc}, each candidate disc is meshed with $\max\{16,\operatorname{round}(2\pi r/h_{\mathrm{hole}})\}$ boundary nodes.
We evaluate \eqref{eq:errorOmega} numerically: on a uniform $400\times400$ grid of $[-1,1]^2$ for discs and on the state mesh for level sets.

Table~\ref{tab:params} lists the default numerical parameters.
%
\begin{table}[H]
\centering
\caption{Default numerical parameters.}
\label{tab:params}
\begin{tabular}{@{}lp{0.85\textwidth}@{}}
\hline
Meshes & $180$ boundary nodes on $\varGamma$ for the state, adjoint and candidate meshes; for the data mesh, $360$ nodes on $\varGamma$ and $60$ on $\partial\Bstar$\\
Excitation & $a_0=1$, $a_1=a_2=0$ (uniform in space), $t_c=0.3$, $h_p=0.2$ (\fergy{$t_0=0.1$})\\
Alg.~\ref{alg:disc} & $\theta_c=0.5$, $R_c=0.3$, $N_r=24$, $[r_{\min},r_{\max}]=[0.02,\,0.25]$, $d_{\min}=0.05$, $h_{\mathrm{hole}}=0.02$\\
\hline
\end{tabular}
\end{table}
\fergy{For single-obstacle cases, we set $T=4$; this final time satisfies} the sufficient condition stated after Hypothesis~\ref{hyp:ident}\fergy{,} since $\ell(\varOmega,\varGamma)=1$ for the unit disc and $P\leq 2\pi r_{\max}\approx 1.57$ for all candidate discs, \fergy{so that} $T=4>P+2\ell(\varOmega,\varGamma)$.
\fergy{For multiple-obstacle cases, we set $r_{\max}=0.1$ and $T=3$.}

\subsection{Numerical tests}\label{subsec:tests}
In all examples, the obstacles are reconstructed as discs; for a single obstacle, we use Algorithm~\ref{alg:disc}.
The tables list $\topgrad_{\min}$, the computed center $z^\dagger$ and radius $r^\dagger$, the center error $|z^\dagger-z^{\star}|$, the relative radius error $|r^\dagger-r^{\star}|/r^{\star}$ in percent, and the cost $J_h$ of the reconstruction.
A center error above $r^{\star}$ means that $z^\dagger\notin\Bstar$.
The figures show $\topgrad_h$ on $\varOmega$, the cost as a function of the radius, and the exact and reconstructed obstacles.
In all displayed cases, $\topgrad_h<0$ on $\varOmega$, so the sign of $\topgrad_h$ does not localize the obstacle; the location is obtained from the minimizer of $\topgrad_h$.
\fergy{In Examples~\ref{example1}--\ref{example4}, we use the center rule $z^\dagger=z_{\min}$ in Algorithm~\ref{alg:disc}; the centers in Example~\ref{example5} are computed by the centroid rule.}
Examples~\ref{example1} and~\ref{example2} use noise-free data.
\begin{example}\label{example1}
Let $\Bstar=D(z^{\star},r^{\star})$ with $z^{\star}=(0.5,\,0)$ and $r^{\star}=0.03$.
We compare $\beta=1$ and $\beta=1.5$ (Table~\ref{tab:ex1} and Figure~\ref{fig:ex1}).
For $\beta=1.5$, $\topgrad_h$ has a single minimum near $z^{\star}$ (Figure~\ref{fig:ex1_b}, left), and the computed disc overlaps $\Bstar$.
For $\beta=1$, the smallest values of $\topgrad_h$ occur near $\varGamma$: the minimum of $\topgrad_h$ over $\varOmega$ (Figure~\ref{fig:ex1_a}, left) is smaller than $\topgrad_{\min}$ and is therefore attained within distance $\mu$ of $\varGamma$.
The computed center is displaced from $z^{\star}$, and the corresponding disc does not intersect $\Bstar$ (Figure~\ref{fig:ex1_a}, right).
Since $r^\dagger$ minimizes $r\mapsto J_h(D(z^\dagger,r))$ at this center, the center error also shifts the minimizing radius well above $r^{\star}$ for $\beta=1$, whereas for $\beta=1.5$ it remains close to $r^{\star}$ (Figures~\ref{fig:ex1_a} and \ref{fig:ex1_b}, middle).
In this example, the choice of $\beta$ thus affects mainly the localization of the obstacle.
The smaller errors for $\beta=1.5$ are consistent with the advantages of $\beta>1$ reported in \cite{AfraitesHadriHriziRabago2026} for a stationary reaction--diffusion problem.
Even for $\beta=1.5$, $z^\dagger$ lies outside $\Bstar$.
%
%
%
%
\begin{table}[h!]
\centering
\caption{Reconstruction results for Example~\ref{example1} under noise-free data.}
\label{tab:ex1}
\resizebox{\textwidth}{!}{%
\begin{tabular}{ccccccc}
\hline
$\beta$
& $\topgrad_{\min}$
& Computed center $z^\dagger$
& Computed radius $r^\dagger$
& $|z^\dagger-z^{\star}|$
& $|r^\dagger-r^{\star}|/r^{\star}$ (\%)
&\fergy{$J_h$} \\ 
\hline
$1$
& $-26.7044$
& $(0.7499,\,0.1102)$
& $0.0645$
& $0.2731$
& $115.12$
& $0.0505$ \\

$1.5$
& $-19.1303$
& $(0.5536,\,-0.0025)$
& $0.0349$
& $0.0537$
& $16.24$
& $0.0149$ \\
\hline
\end{tabular}%
}
\end{table}
\begin{figure}[htp!]
\centering
\begin{subfigure}[b]{\columnwidth}
    \centering
    \raisebox{0.25\height}{\includegraphics[width=0.175\linewidth]{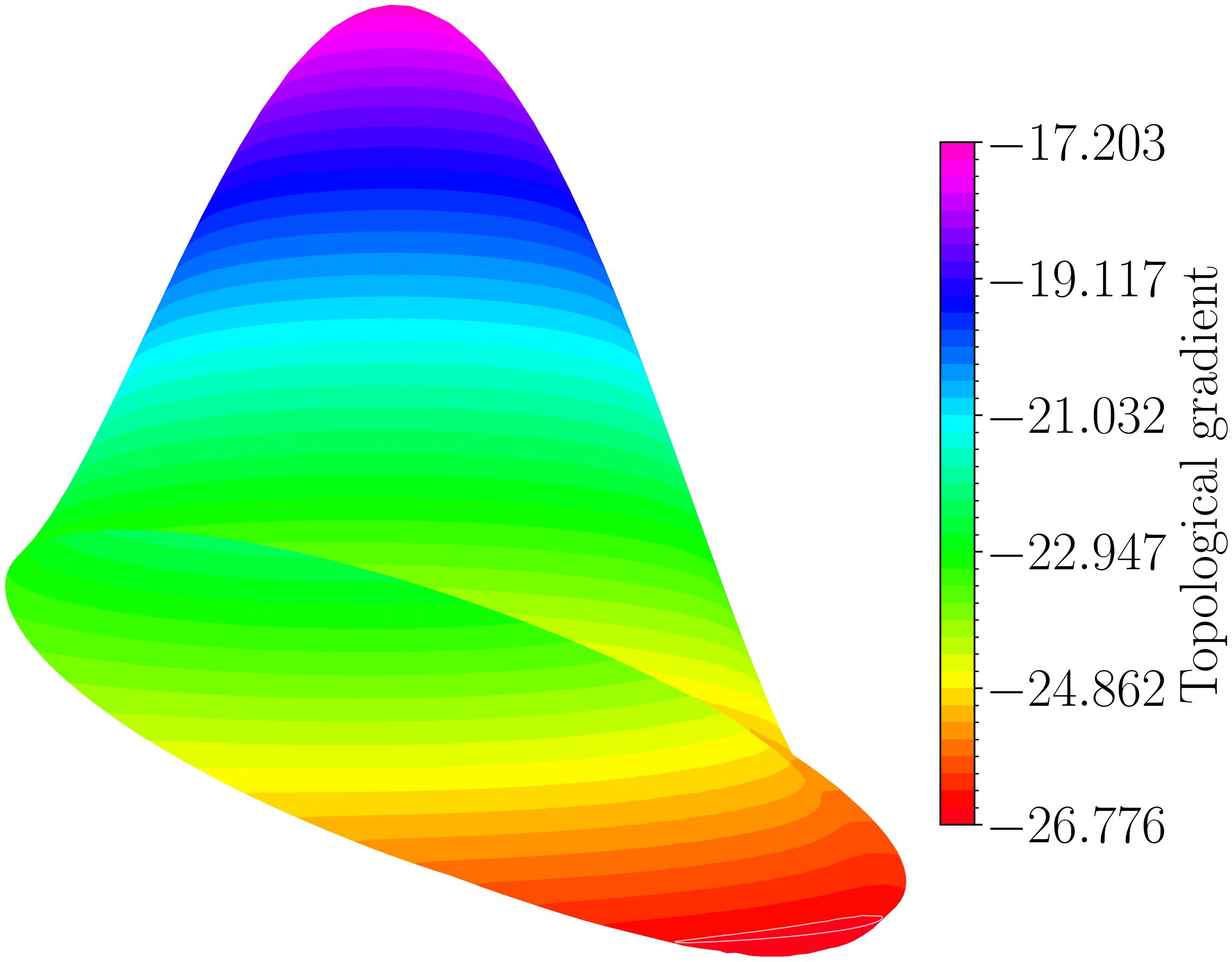}}
    \qquad
    \includegraphics[width=0.175\linewidth]{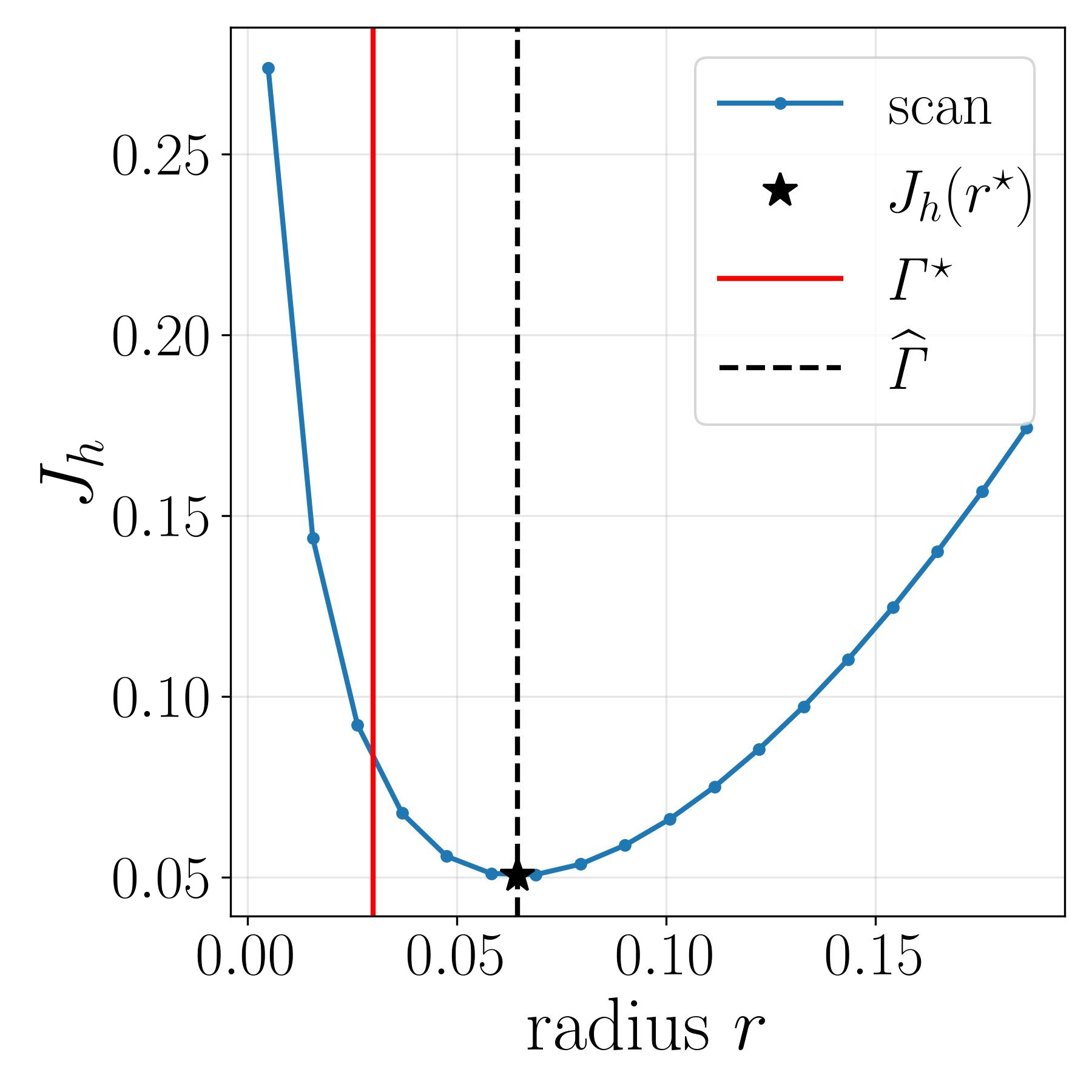}
    \qquad
    \includegraphics[width=0.175\linewidth]{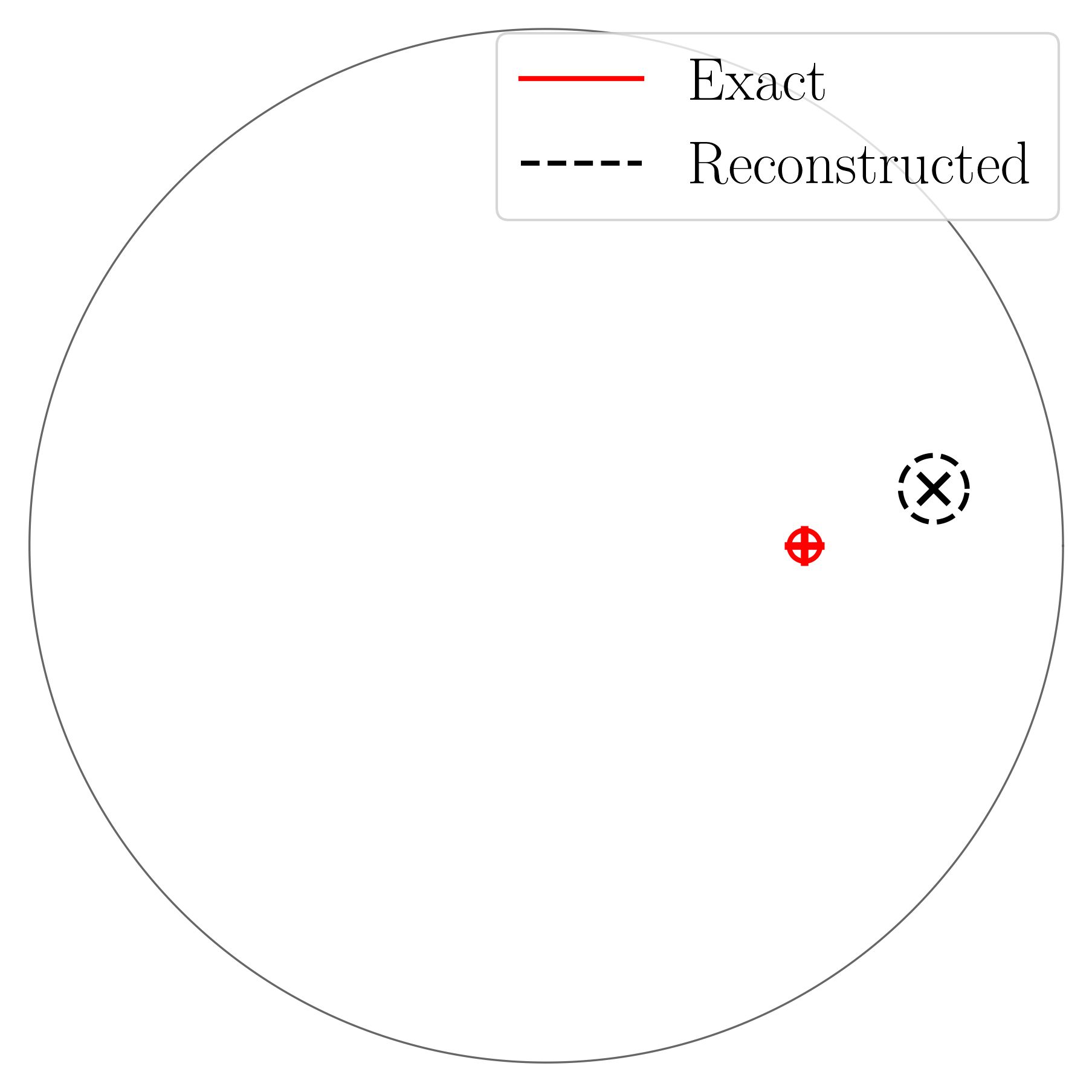}
    \caption{CCBM parameter $\beta = 1$}
    \label{fig:ex1_a}
\end{subfigure}
\\[1em]
\begin{subfigure}[b]{\columnwidth}
    \centering
    \raisebox{0.25\height}{\includegraphics[width=0.175\linewidth]{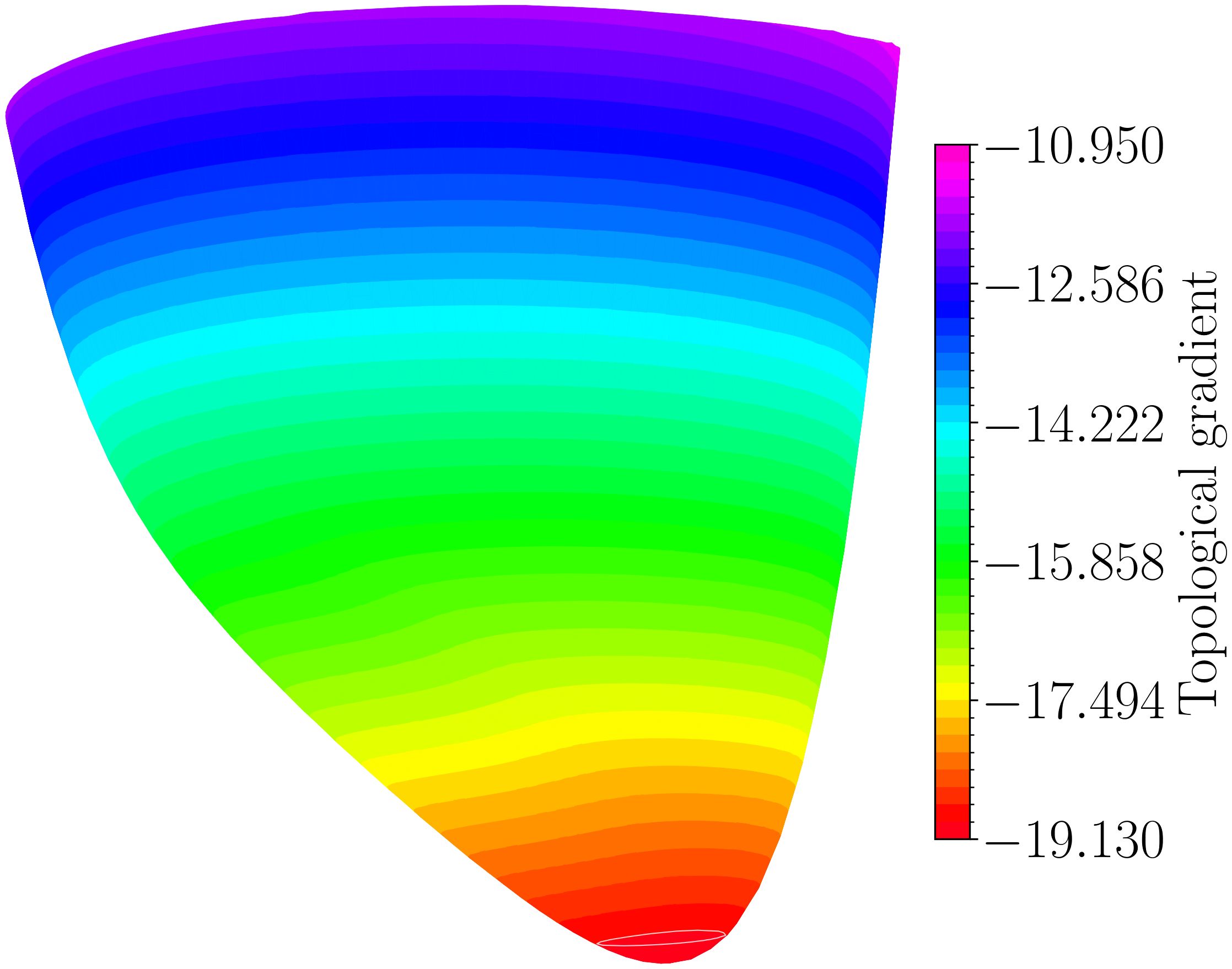}}
    \qquad
    \includegraphics[width=0.175\linewidth]{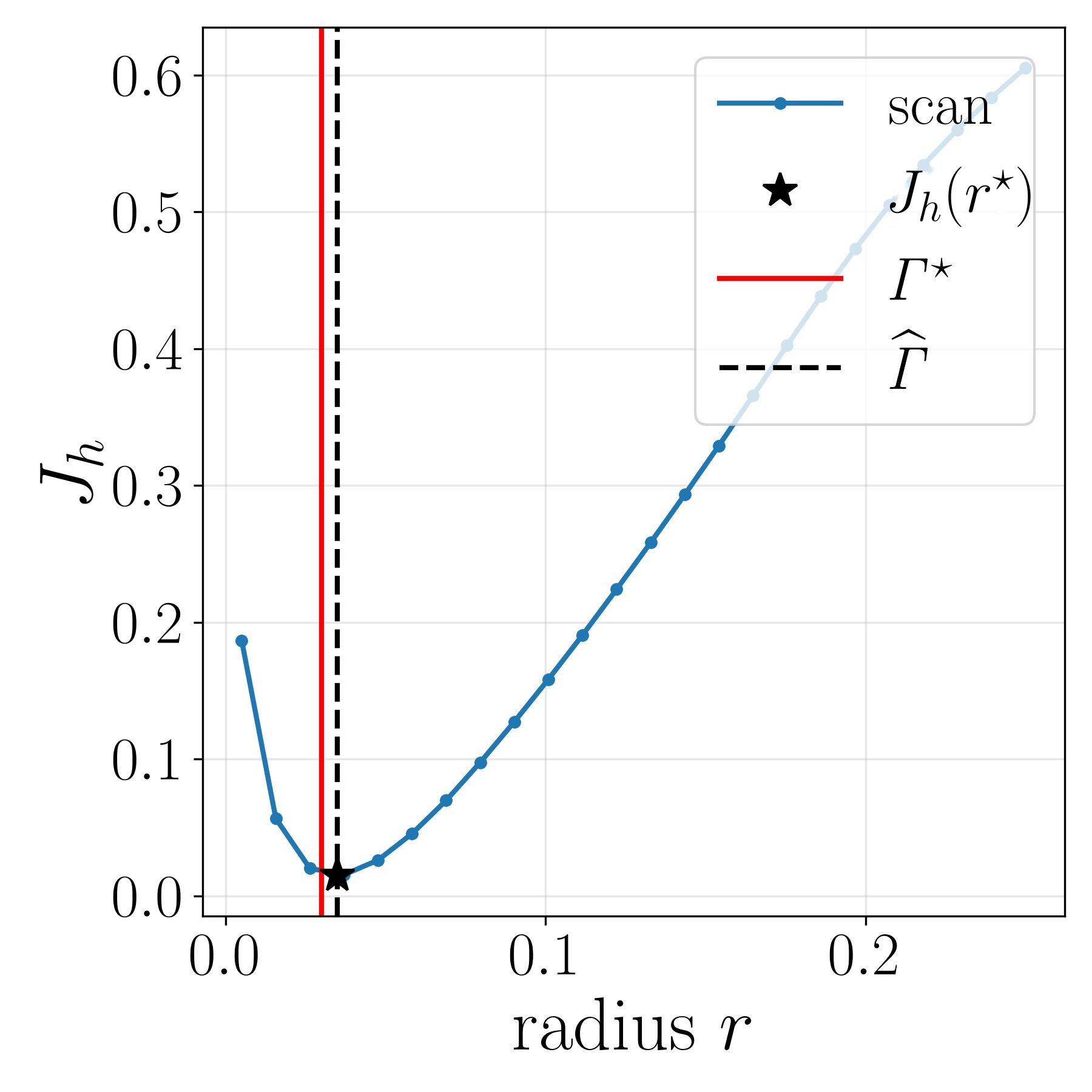}
    \qquad
    \includegraphics[width=0.175\linewidth]{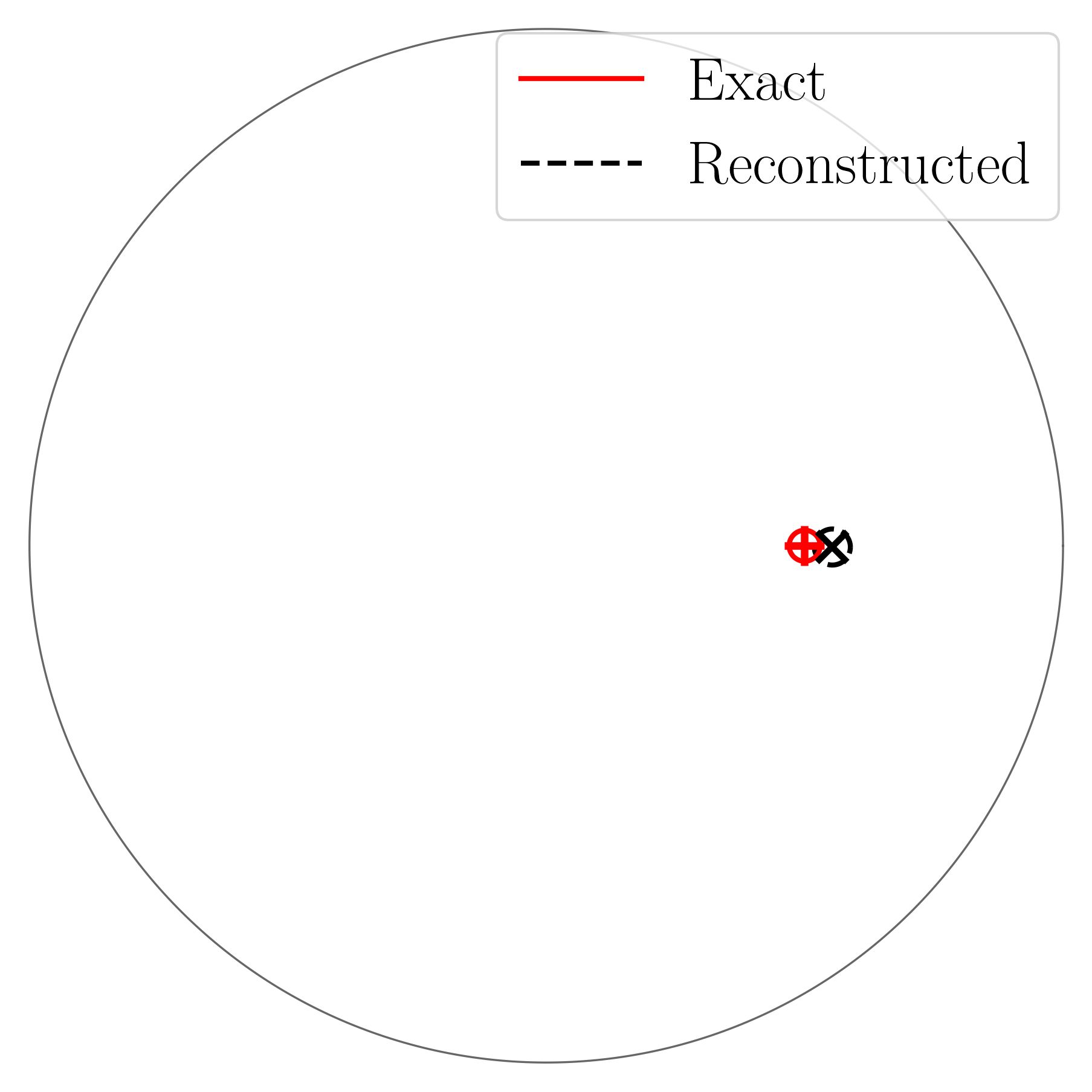}
    \caption{CCBM parameter $\beta = 1.5$}
    \label{fig:ex1_b}
\end{subfigure}
\caption{Example~\ref{example1} for (a) $\beta=1$ and (b) $\beta=1.5$. Left: $\topgrad_h$ on $\varOmega$. Middle: \fergy{$J_h(r) \coloneqq J_h(D(z^\dagger,r))$}  versus $r$ (dots); the solid and dashed vertical lines mark $r^{\star}$ and $r^\dagger$, and the star marks $J_h(D(z^\dagger,r^\dagger))$. Right: exact (solid) and reconstructed (dashed) obstacles, with centers $z^{\star}$ ($+$) and $z^\dagger$ ($\times$).}
\label{fig:ex1}
\end{figure}
\end{example}

\begin{example}\label{example2}
We repeat Example~\ref{example1} with $z^{\star}=(0,\,0)$ and compare $\beta=1.5$ and $\beta=2$ (Table~\ref{tab:ex2} and Figure~\ref{fig:ex2}).
The computed center is the same for both values of $\beta$, and the radius errors are below $4\%$.
In this setting, $\varOmega$, $\Bstar$ and the excitation ($a_1=a_2=0$) are invariant under rotations about $z^{\star}$; by uniqueness, the forward state for $\Bstar$, the CCBM state $u$ and the adjoint state $v$ are radially symmetric, and so is $\topgrad$.
Since, in addition, $\topgrad_h$ attains its minimum near $z^{\star}$ (Table~\ref{tab:ex2}), the deviation of $z^\dagger$ from $z^{\star}$ is due to the discretization, which is not rotationally invariant.
In Example~\ref{example1}, where $z^{\star}\neq(0,0)$, this symmetry is absent, and the center error for $\beta=1.5$ is larger.
For $\beta=2$, the variation of $\topgrad_h$ over $\varOmega$ relative to $|\topgrad_{\min}|$ is larger than for $\beta=1.5$, so its minimum is more pronounced.
For $\beta=1.5$, $\topgrad_h$ is nearly flat around its minimum (Figure~\ref{fig:ex2}, left).
Here, this difference does not change the computed center.

The curves $r\mapsto J_h(D(z^\dagger,r))$ and $r\mapsto\textsf{Err}(D(z^\dagger,r))$ attain their smallest values near $r^{\star}$ (Figure~\ref{fig:ex2}, middle and right);
thus the radius selected from the data is close to the radius that minimizes \eqref{eq:errorOmega} for the computed center.
Since $\textsf{Err}(D(z^\dagger,r))$ depends on $\beta$ only through $z^\dagger$, the two error curves coincide.
The cost $J_h(D(z^\dagger,r^\dagger))$ is smaller for $\beta=1.5$, whereas the radius error is smaller for $\beta=2$ (Table~\ref{tab:ex2}).
This is not a contradiction because $J_h$ depends on $\beta$ through the state $u_B$ in \eqref{eq:ccbm-state}, so its values for different $\beta$ are not comparable.

\begin{table}[htbp]
\centering
\caption{Reconstruction results for Example~\ref{example2} under noise-free data.}
\label{tab:ex2}
\resizebox{\textwidth}{!}{%
\begin{tabular}{ccccccc}
\hline
$\beta$
& $\topgrad_{\min}$
& Computed center $z^\dagger$
& Computed radius $r^\dagger$
& $|z^\dagger-z^{\star}|$
& $|r^\dagger-r^{\star}|/r^{\star}$ (\%)
&\fergy{$J_h$} \\ 
\hline
$1.5$
& $-21.6527$
& $(-0.0064,\,-0.0028)$
& $0.0310$
& $0.0070$
& $3.18$
& $0.0002$ \\

$2$
& $-18.0825$
& $(-0.0064,\,-0.0028)$
& $0.0307$
& $0.0070$
& $2.40$
& $0.0004$ \\
\hline
\end{tabular}%
}
\end{table}
\begin{figure}[h!]
\centering
\begin{subfigure}[b]{0.48\columnwidth}
    \centering
    \raisebox{0.25\height}{\includegraphics[width=0.3\linewidth]{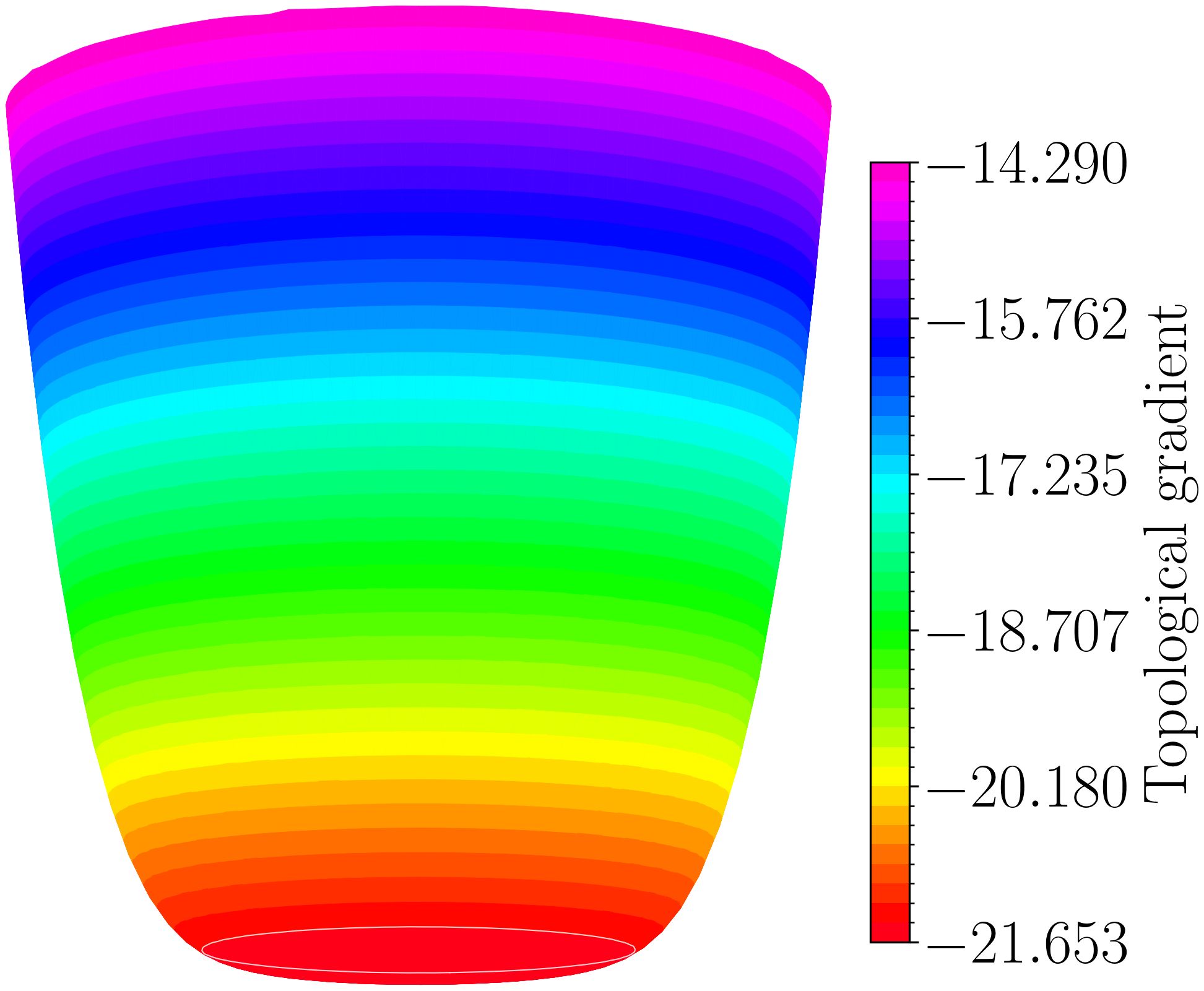}}
	\
    \includegraphics[width=0.3\linewidth]{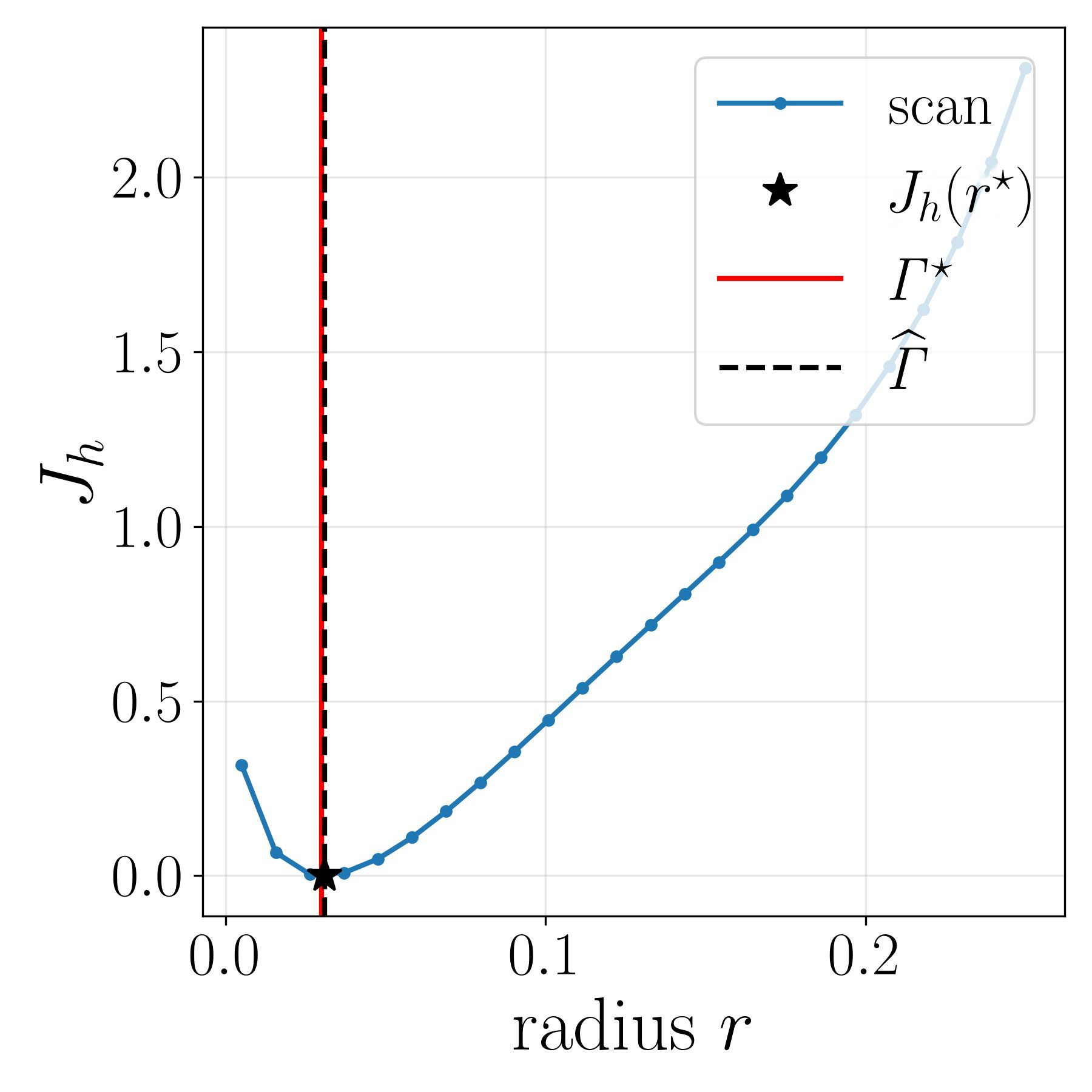}
	\
    \includegraphics[width=0.3\linewidth]{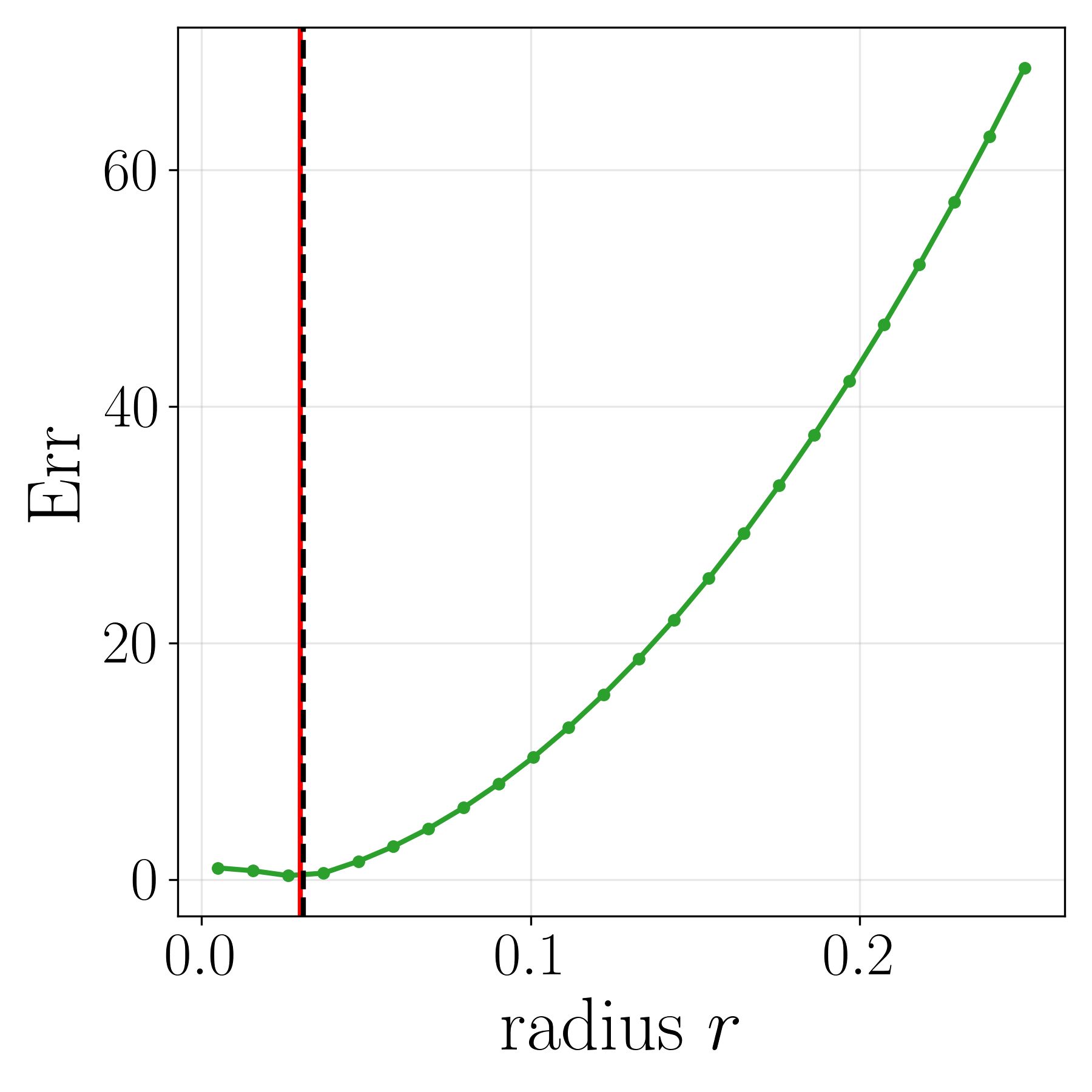}
    \caption{CCBM parameter $\beta = 1.5$}
    \label{fig:ex2_a}
\end{subfigure}
\begin{subfigure}[b]{0.48\columnwidth}
    \centering
    \raisebox{0.25\height}{\includegraphics[width=0.3\linewidth]{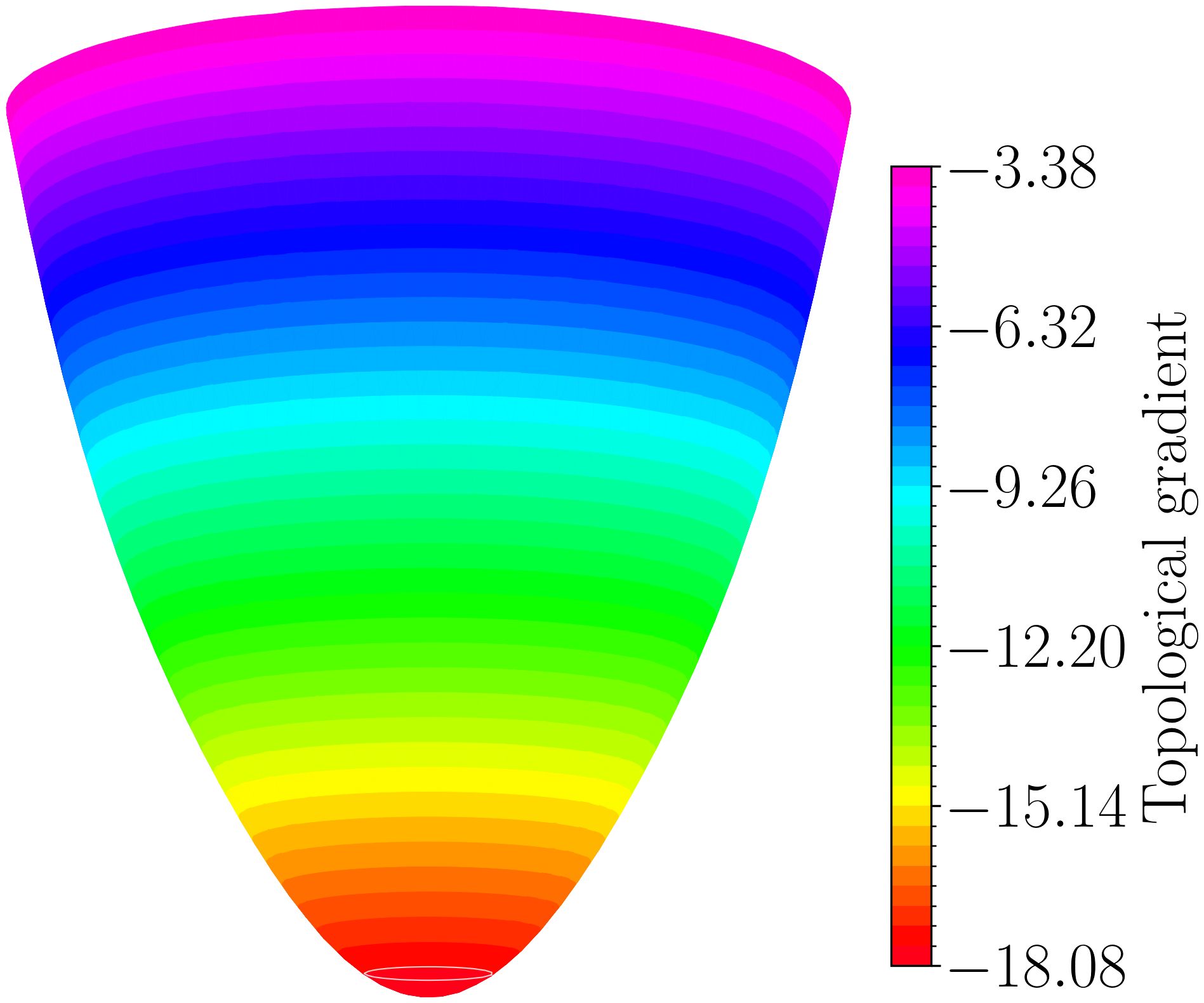}}
	\
    \includegraphics[width=0.3\linewidth]{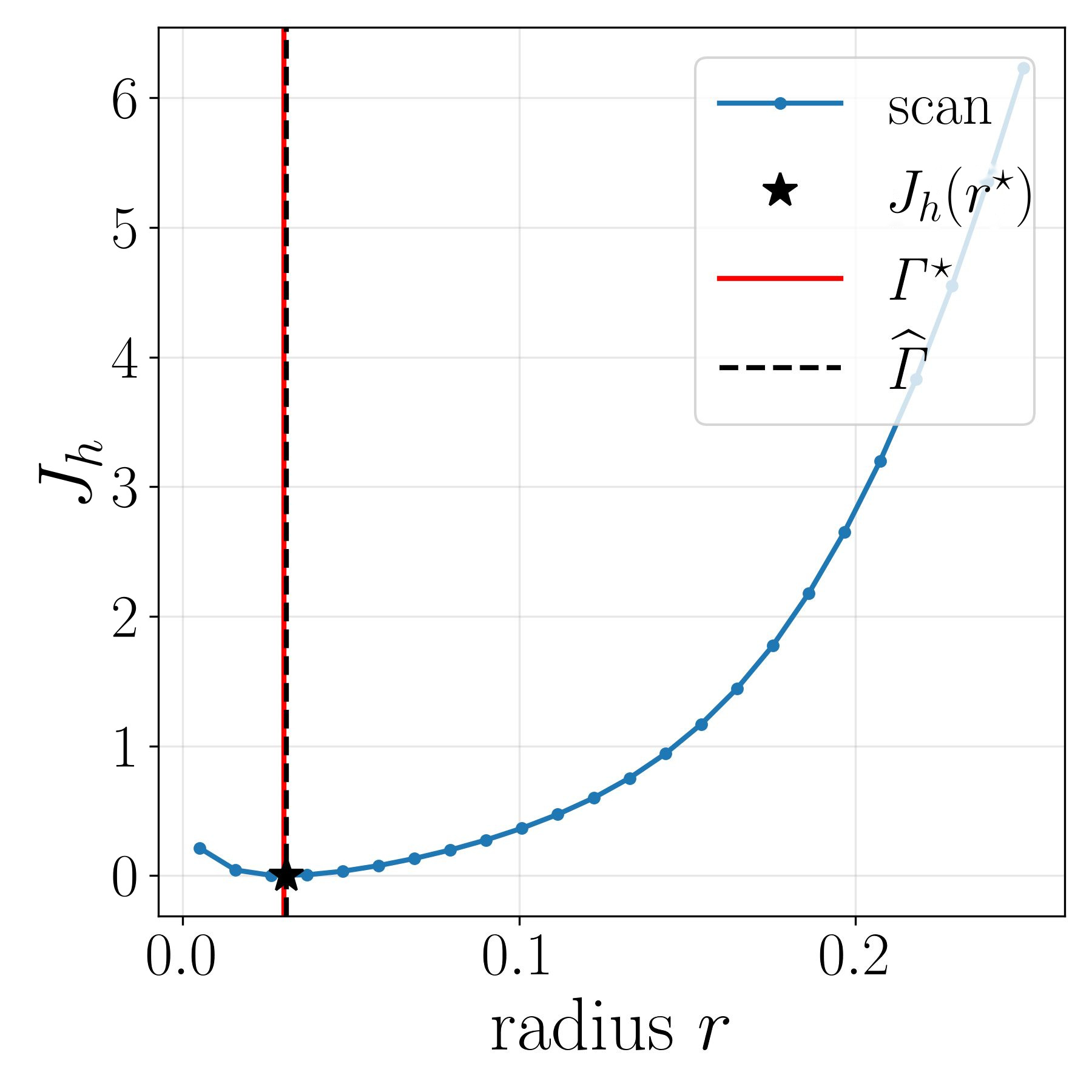}
	\
    \includegraphics[width=0.3\linewidth]{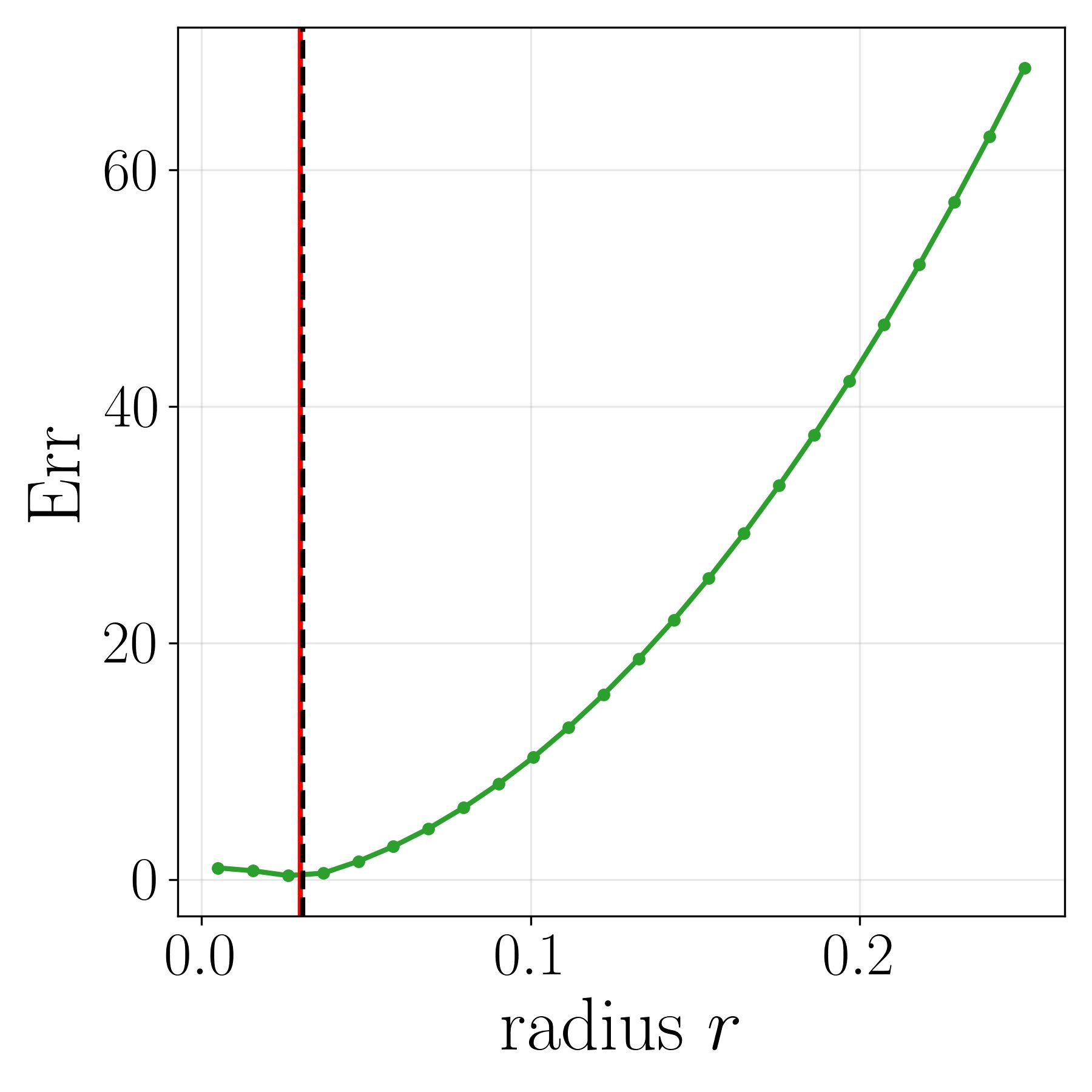}
    \caption{CCBM parameter $\beta = 2$}
    \label{fig:ex2_b}
\end{subfigure}
\caption{Example~\ref{example2} for (a) $\beta=1.5$ and (b) $\beta=2$. Left: $\topgrad_h$ on $\varOmega$. Middle: \fergy{$J_h(r) \coloneqq J_h(D(z^\dagger,r))$} versus $r$. Right: $\textsf{Err}(D(z^\dagger,r))$ versus $r$, see \eqref{eq:errorOmega}. Vertical lines and markers as in Figure~\ref{fig:ex1}.}
\label{fig:ex2}
\end{figure}

\end{example}

Examples~\ref{example3} and~\ref{example4} concern noisy data.
\begin{example}\label{example3}
We repeat Example~\ref{example1} with $\beta=1.5$ and noisy data, $\delta_{\mathrm{noise}}=0.05$, $0.1$, $0.2$, $0.3$, $0.4$ (Table~\ref{tab:ex3}); the noise-free result is given in Table~\ref{tab:ex1}.
Figure~\ref{fig:ex3} shows the cases $\delta_{\mathrm{noise}}=0.05$ and $\delta_{\mathrm{noise}}=0.4$.
For $\delta_{\mathrm{noise}}\le 0.1$, the computed center \fergy{coincides} with the noise-free one.
At larger noise levels, $z^\dagger$ shifts mainly in the $x_2$-direction, with the center error increasing markedly for $\delta_{\mathrm{noise}}\ge 0.3$, where the computed disc no longer intersects $\Bstar$.
This displacement is consistent with the structure of $\topgrad_h$.
While the configuration and \fergy{the} noise-free $\topgrad$ are symmetric about the $x_1$-axis, the noise breaks this symmetry.
Moreover, $\topgrad_h$ varies slowly in the $x_2$-direction near its minimum (Figure~\ref{fig:ex3}, middle), making its minimizer sensitive to perturbations in this direction.
The noise also induces oscillations \fergy{of $\topgrad_h$} near $\varGamma$ through the Robin data, while $\topgrad_h$ remains smooth near its minimum (Figure~\ref{fig:ex3}, left).
The radius error remains below $17\%$ but varies nonmonotonically with $\delta_{\mathrm{noise}}$, partly because the minimizing radius is computed at a noise-dependent center.
The cost $J_h(D(z^\dagger,r^\dagger))$ exceeds its noise-free value for every $\delta_{\mathrm{noise}}$ and is largest for $\delta_{\mathrm{noise}}=0.4$.
Since $f_h^{\delta}$ is not the trace of a forward state (Section~\ref{subsec:setting}), the zero-cost property of Proposition~\ref{prop:zero-cost} does not apply, and $J_h$ is not expected to vanish at any candidate.
\begin{table}[h!]
\centering
\caption{Reconstruction results for Example~\ref{example3} at different noise levels $\delta_{\mathrm{noise}}$.}
\label{tab:ex3}
\resizebox{\textwidth}{!}{%
\begin{tabular}{ccccccc}
\hline
$\delta_{\mathrm{noise}}$
& $\topgrad_{\min}$
& Computed center $z^\dagger$
& Computed radius $r^\dagger$
& $|z^\dagger-z^{\star}|$
& $|r^\dagger-r^{\star}|/r^{\star}$ (\%)
&$J_h$ \\ 

\hline
$0.05$
& $-18.9193$
& $(0.5536,\,-0.0025)$
& $0.0348$
& $0.0537$
& $16.06$
& $0.0187$ \\

$0.1$
& $-18.7089$
& $(0.5536,\,-0.0025)$
& $0.0348$
& $0.0537$
& $15.88$
& $0.0232$ \\

$0.2$
& $-18.3162$
& $(0.5290,\,0.0425)$
& $0.0323$
& $0.0515$
& $7.82$
& $0.0230$ \\

$0.3$
& $-17.9363$
& $(0.5016,\,0.0841)$
& $0.0305$
& $0.0841$
& $1.59$
& $0.0316$ \\

$0.4$
& $-17.5724$
& $(0.4772,\,0.1240)$
& $0.0289$
& $0.1261$
& $3.64$
& $0.0502$ \\
\hline
\end{tabular}%
}
\end{table}
\begin{figure}[htp!]
\centering
\begin{subfigure}[b]{0.48\columnwidth}
    \centering
    \raisebox{0.32\height}{\includegraphics[width=0.3\linewidth]{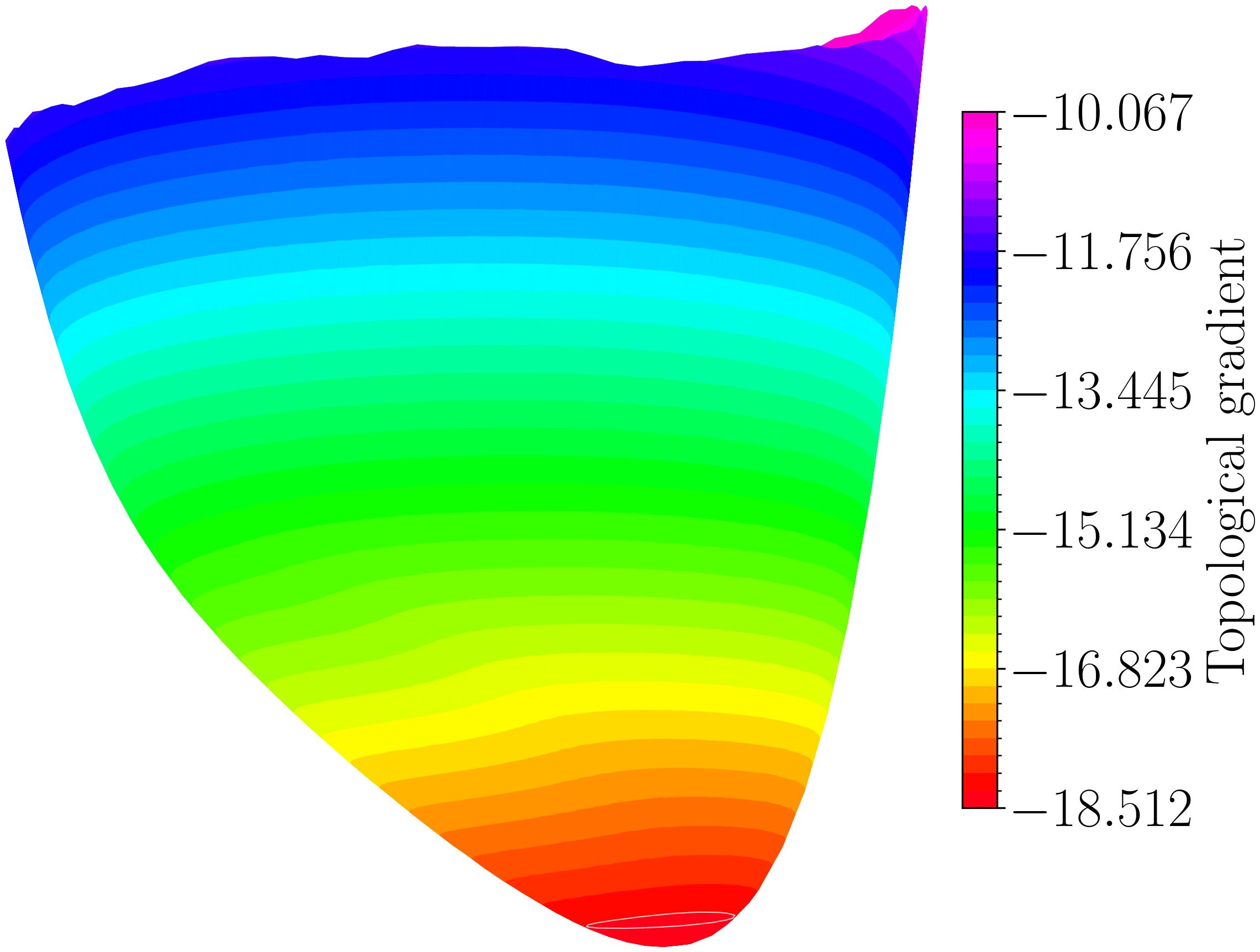}}
	\
    \includegraphics[width=0.32\linewidth]{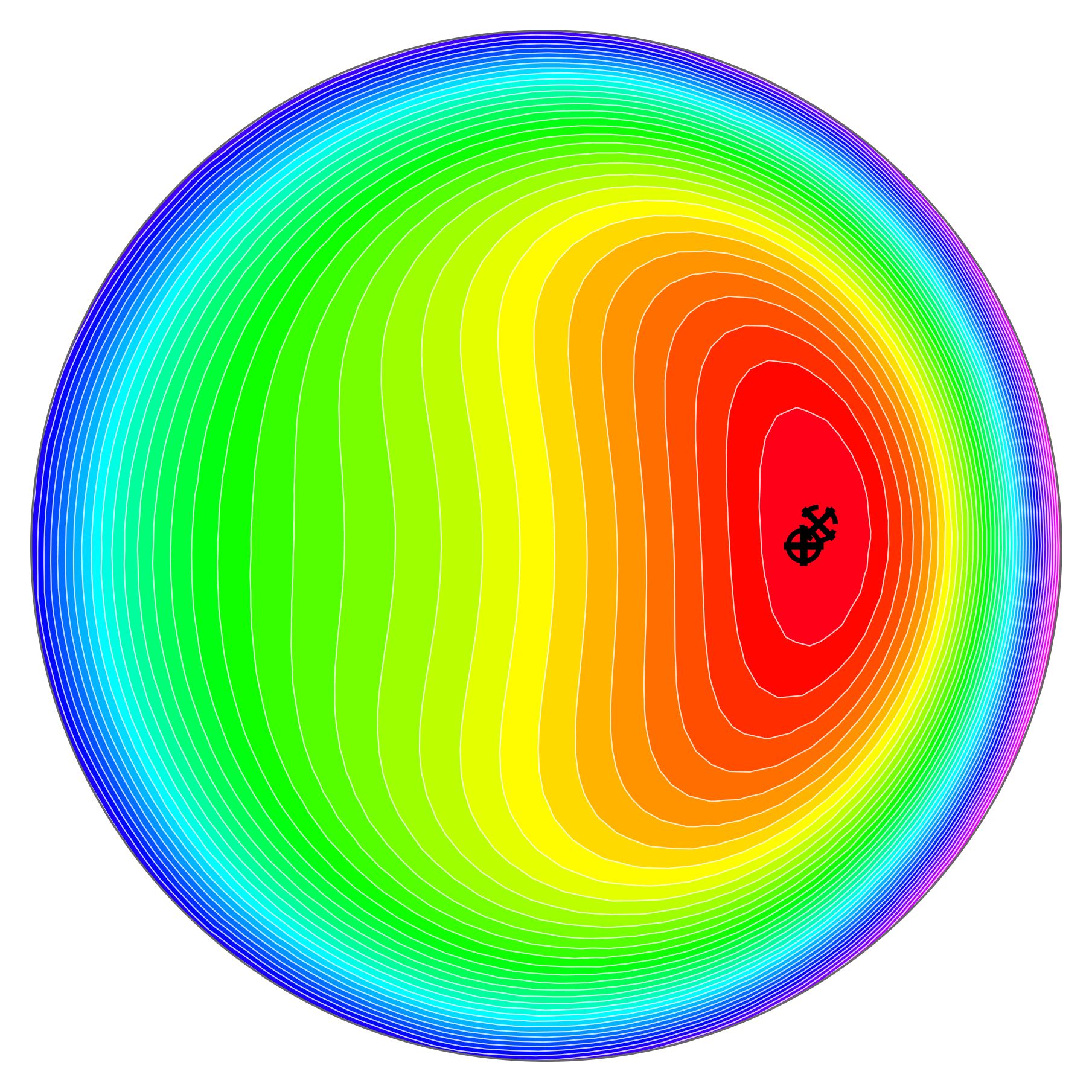}
	\
    \includegraphics[width=0.32\linewidth]{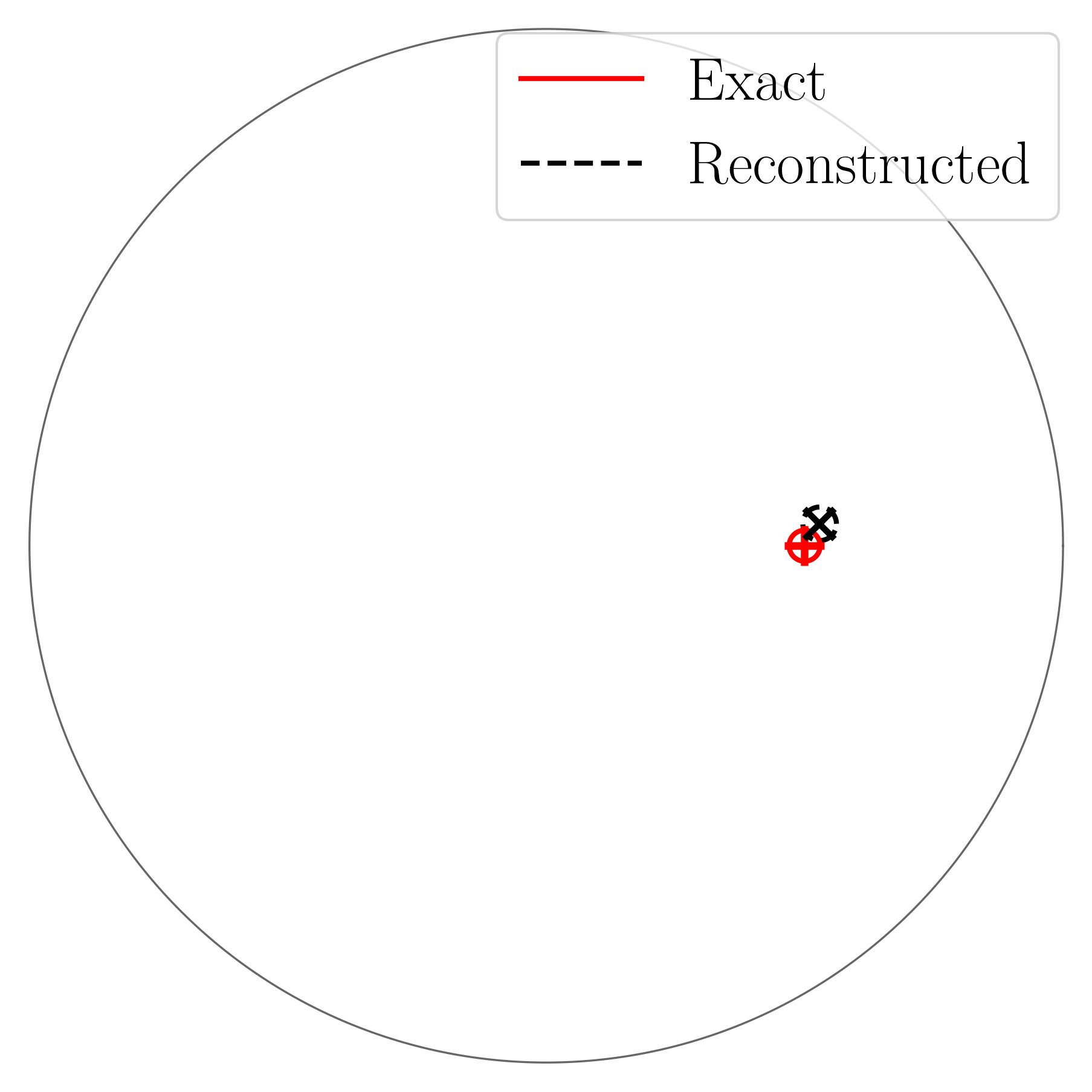}
    \caption{Noise level $\delta_{\mathrm{noise}} = 0.15$}
    \label{fig:ex3_a}
\end{subfigure}
\begin{subfigure}[b]{0.48\columnwidth}
    \centering
    \raisebox{0.32\height}{\includegraphics[width=0.3\linewidth]{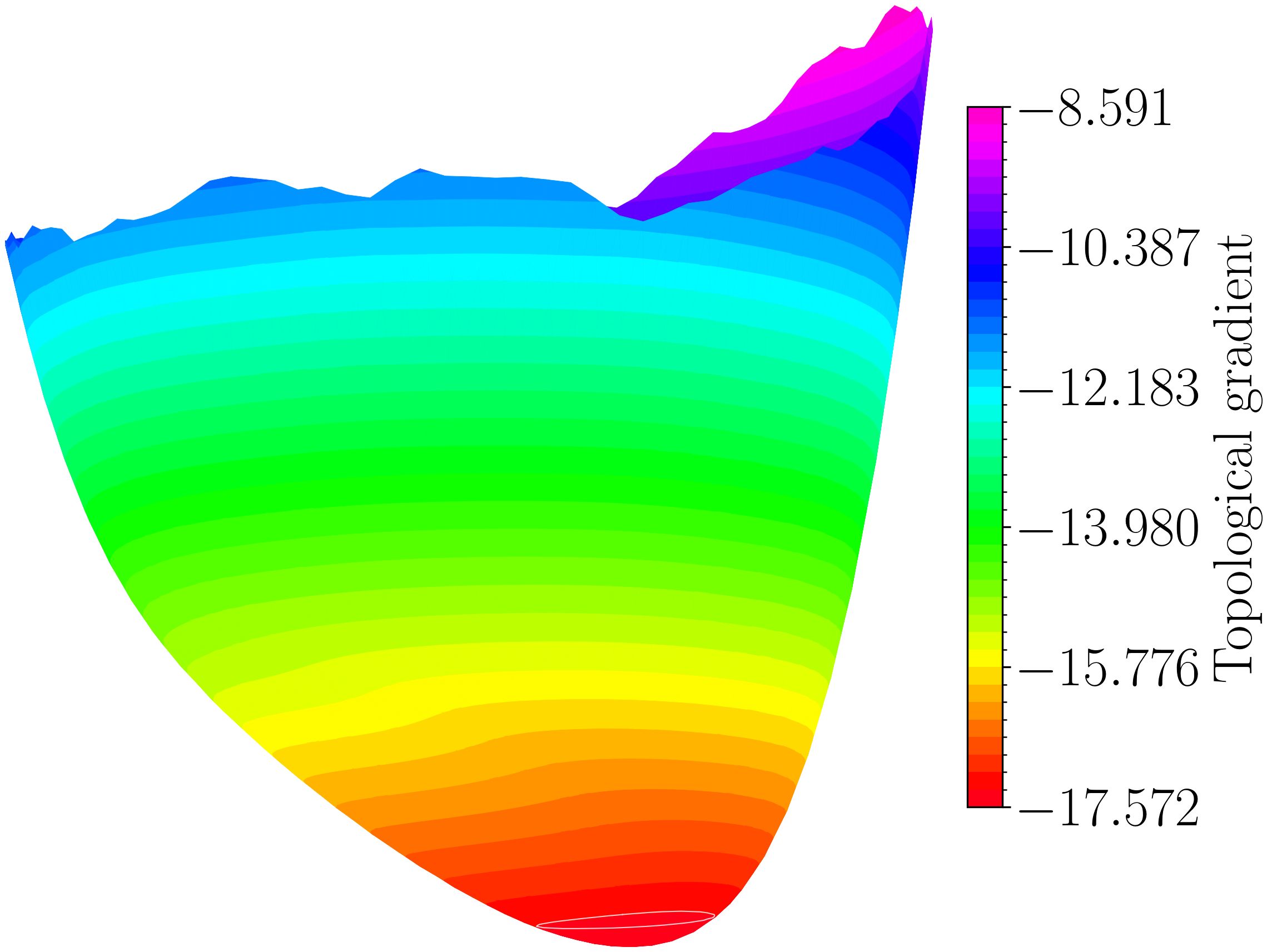}}
	\
    \includegraphics[width=0.32\linewidth]{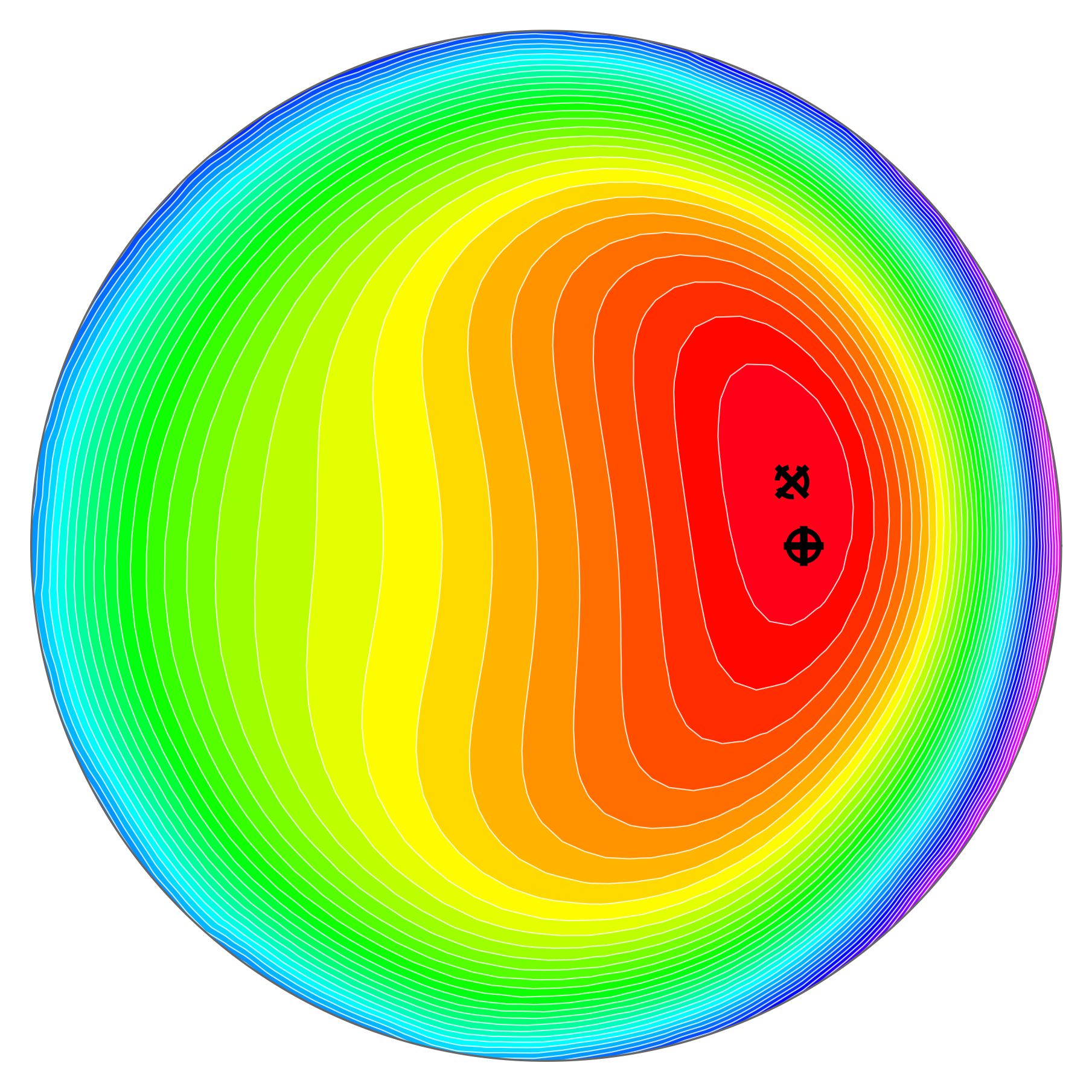}
    	\
    \includegraphics[width=0.32\linewidth]{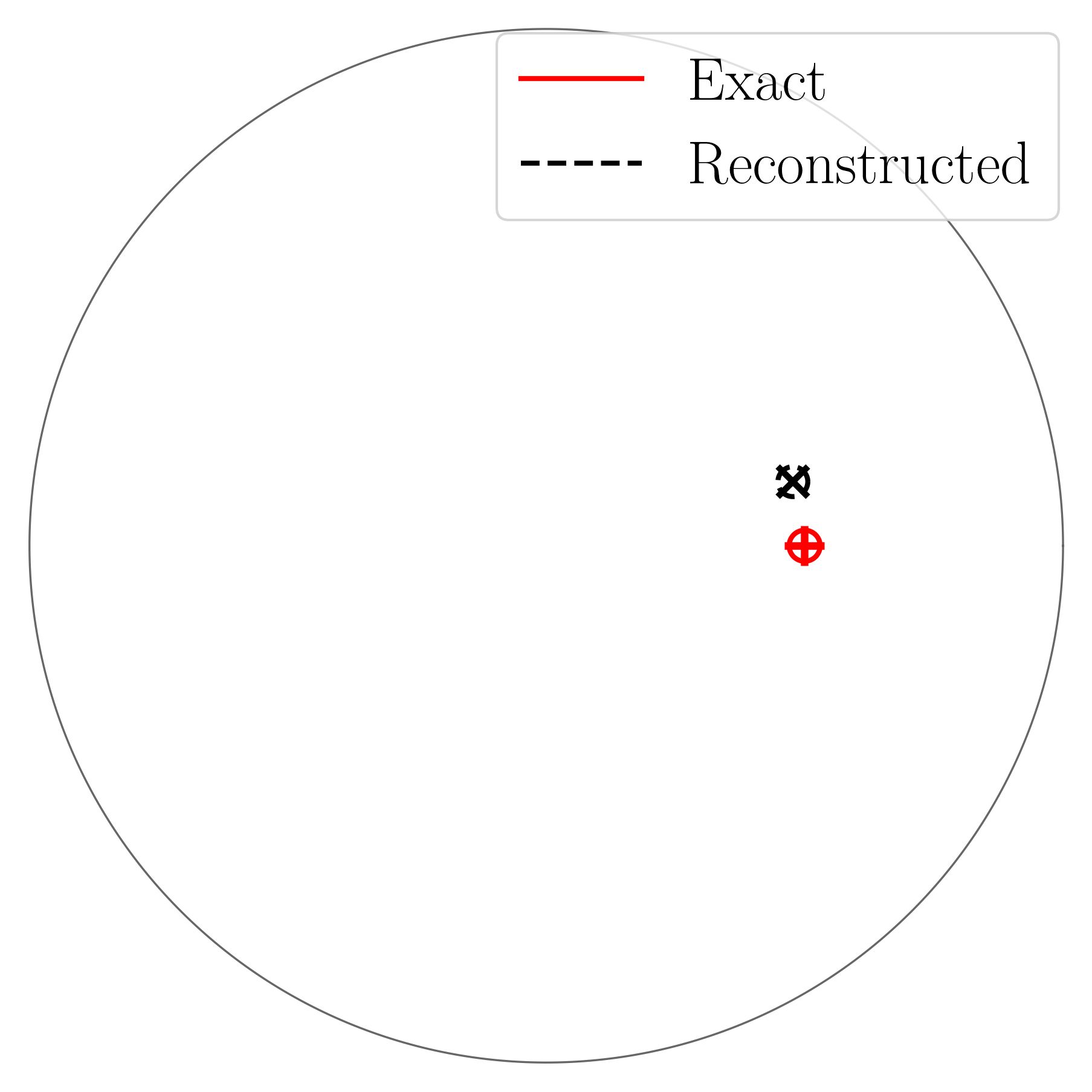}
    \caption{Noise level $\delta_{\mathrm{noise}} = 0.4$}
    \label{fig:ex3_b}
\end{subfigure}
%
%
\caption{Example~\ref{example3} for (a) $\delta_{\mathrm{noise}}=0.15$ and (b) $\delta_{\mathrm{noise}}=0.4$. Left: $\topgrad_h$ on $\varOmega$. Middle: level sets of $\topgrad_h$ with the exact (solid) and reconstructed (dashed) obstacles. Right: exact (solid) and reconstructed (dashed) obstacles.}
\label{fig:ex3}
\end{figure}
\end{example}

\begin{example}\label{example4}
We consider the larger obstacle $\Bstar=D(z^{\star},r^{\star})$ with $z^{\star}=(0.6,\,0)$ and $r^{\star}=0.1$, with $\beta=1.5$ \fergy{and noisy data, $\delta_{\mathrm{noise}}=0.05$}, $0.1$, $0.2$, $0.3$, $0.4$ (Table~\ref{tab:ex4}).
Figure~\ref{fig:ex4} shows the cases $\delta_{\mathrm{noise}}=0.05$ and $\delta_{\mathrm{noise}}=0.4$.
For \fergy{$\delta_{\mathrm{noise}}=0.05$}, the computed disc overlaps $\Bstar$, and the radius error is below $8\%$.
The noise affects the reconstruction as in Example~\ref{example3}: the configuration is symmetric with respect to the $x_1$-axis, $\topgrad_h$ varies slowly near its minimum in the direction parallel to the nearest part of $\varGamma$ (Figure~\ref{fig:ex4}, middle), and $z^\dagger$ is displaced mainly in the $x_2$-direction.
For $\delta_{\mathrm{noise}}\ge0.3$, both the center error and $J_h(D(z^\dagger,r^\dagger))$ increase markedly.
The computed disc overlaps $\Bstar$ for all noise levels in Table~\ref{tab:ex4}, and the radius error does not exceed $12\%$.
%
\begin{table}[h!]
\centering
\caption{Reconstruction results for Example~\ref{example4} at different noise levels $\delta_{\mathrm{noise}}$.}
\label{tab:ex4}
\resizebox{\textwidth}{!}{%
\begin{tabular}{ccccccc}
\hline
$\delta_{\mathrm{noise}}$
& $\topgrad_{\min}$
& Computed center $z^\dagger$
& Computed radius $r^\dagger$
& $|z^\dagger-z^{\star}|$
& $|r^\dagger-r^{\star}|/r^{\star}$ (\%)
&$J_h$ \\ 
\hline
$0.05$
& $-18.4335$
& $(0.6274,\,0.0188)$
& $0.0922$
& $0.0332$
& $7.76$
& $0.0120$ \\

$0.1$
& $-18.2150$
& $(0.6079,\,0.0544)$
& $0.0957$
& $0.0550$
& $4.35$
& $0.0094$ \\

$0.2$
& $-17.7945$
& $(0.6079,\,0.0544)$
& $0.0957$
& $0.0550$
& $4.28$
& $0.0130$ \\

$0.3$
& $-17.4006$
& $(0.5649,\,0.1291)$
& $0.1063$
& $0.1338$
& $6.26$
& $0.0449$ \\

$0.4$
& $-17.0338$
& $(0.5475,\,0.1659)$
& $0.1115$
& $0.1740$
& $11.52$
& $0.0763$ \\
\hline
\end{tabular}%
}
\end{table}
\begin{figure}[htp!]
\centering
\begin{subfigure}[b]{0.48\columnwidth}
    \centering
    \raisebox{0.32\height}{\includegraphics[width=0.3\linewidth]{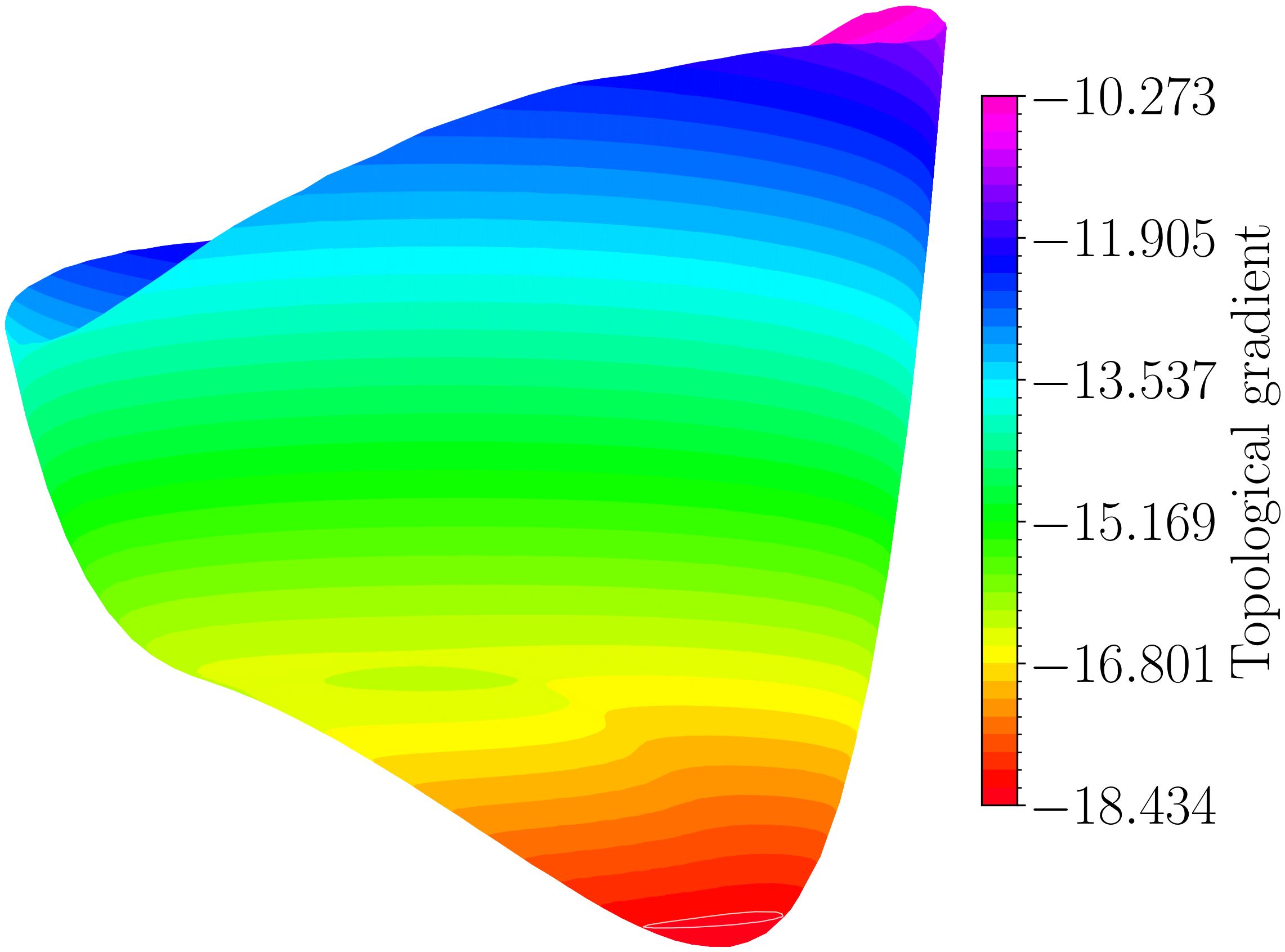}}
	\
    \includegraphics[width=0.32\linewidth]{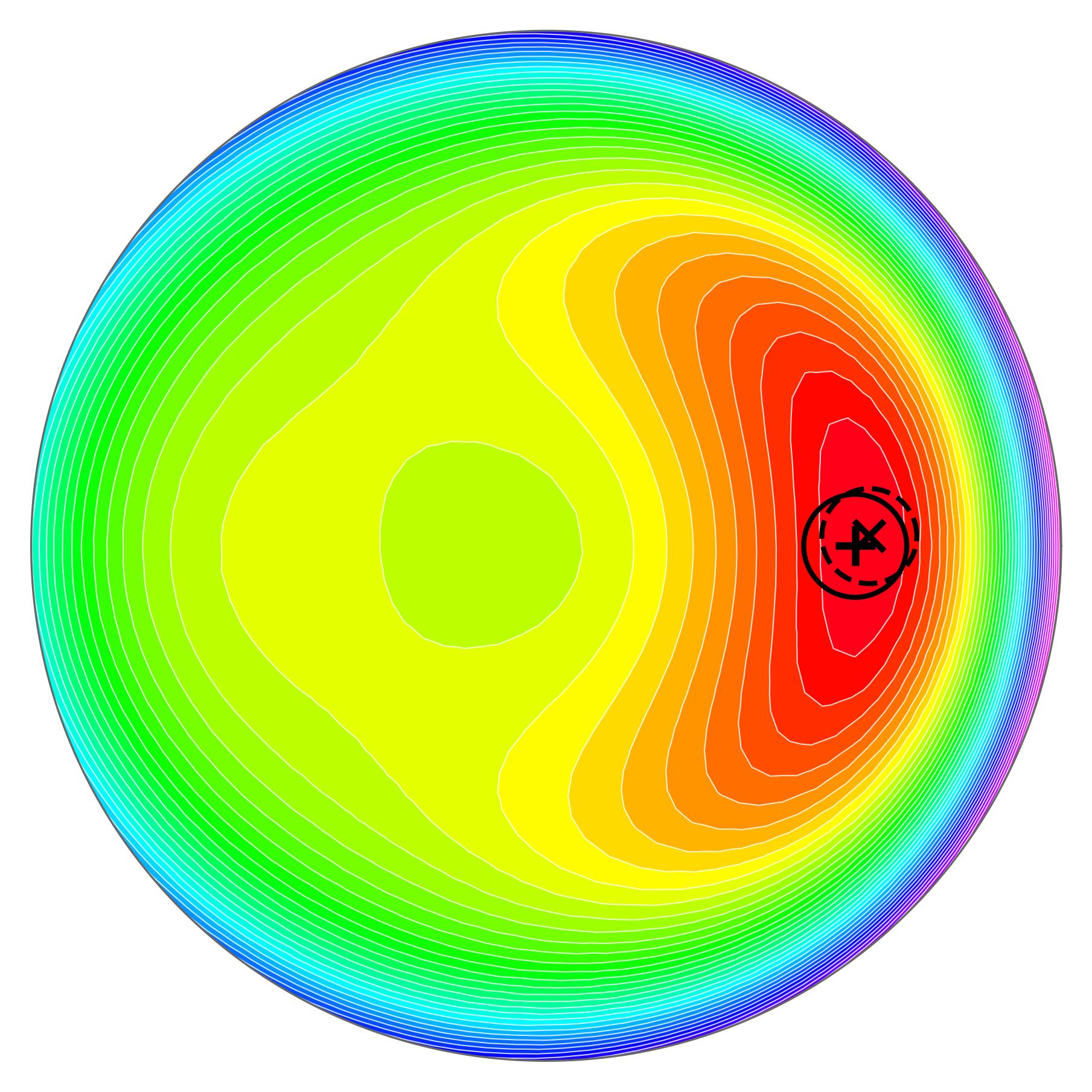}
	\
    \includegraphics[width=0.32\linewidth]{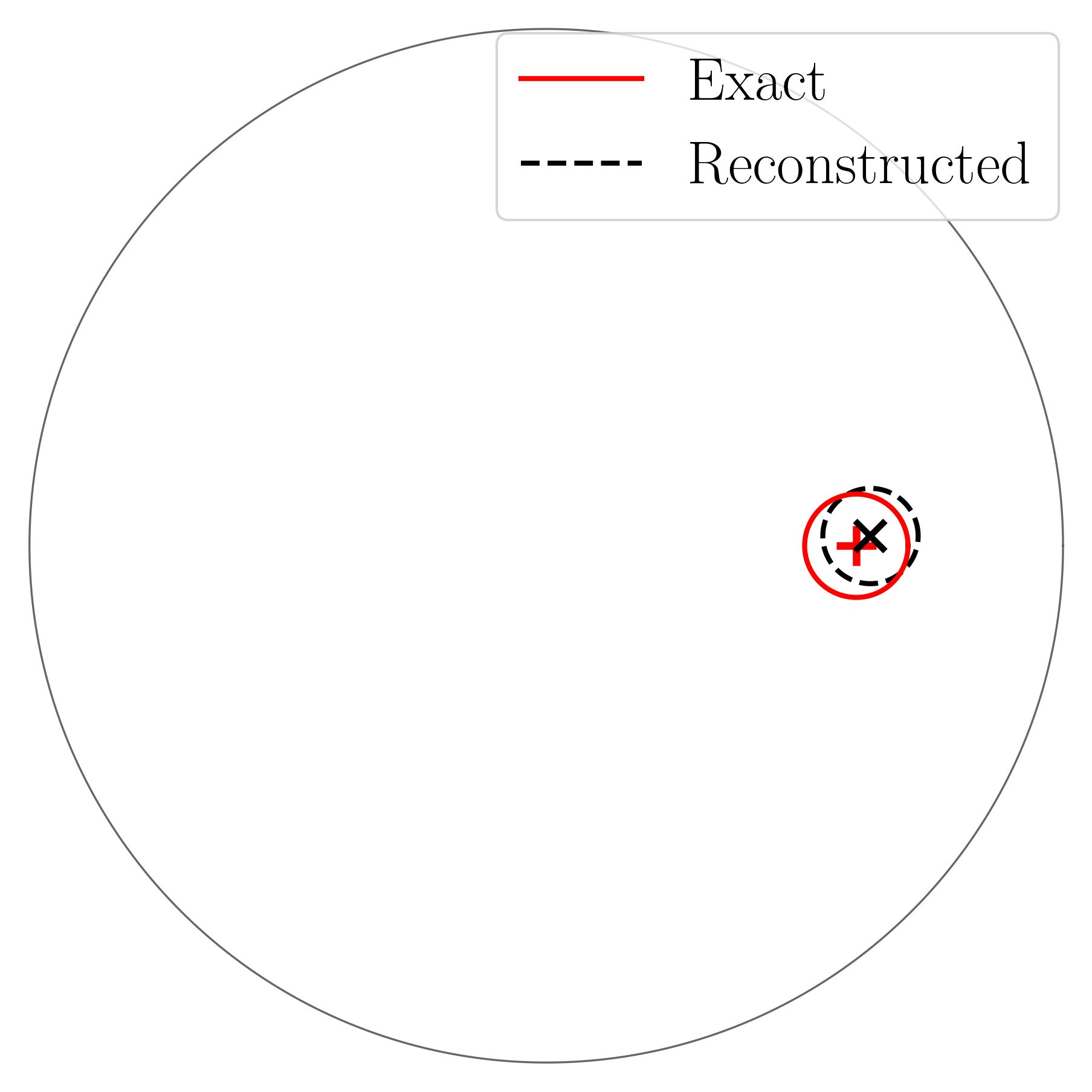}
    \caption{Noise level $\delta_{\mathrm{noise}} = 0.05$}
    \label{fig:ex4_a}
\end{subfigure}
\begin{subfigure}[b]{0.48\columnwidth}
    \centering
    \raisebox{0.32\height}{\includegraphics[width=0.3\linewidth]{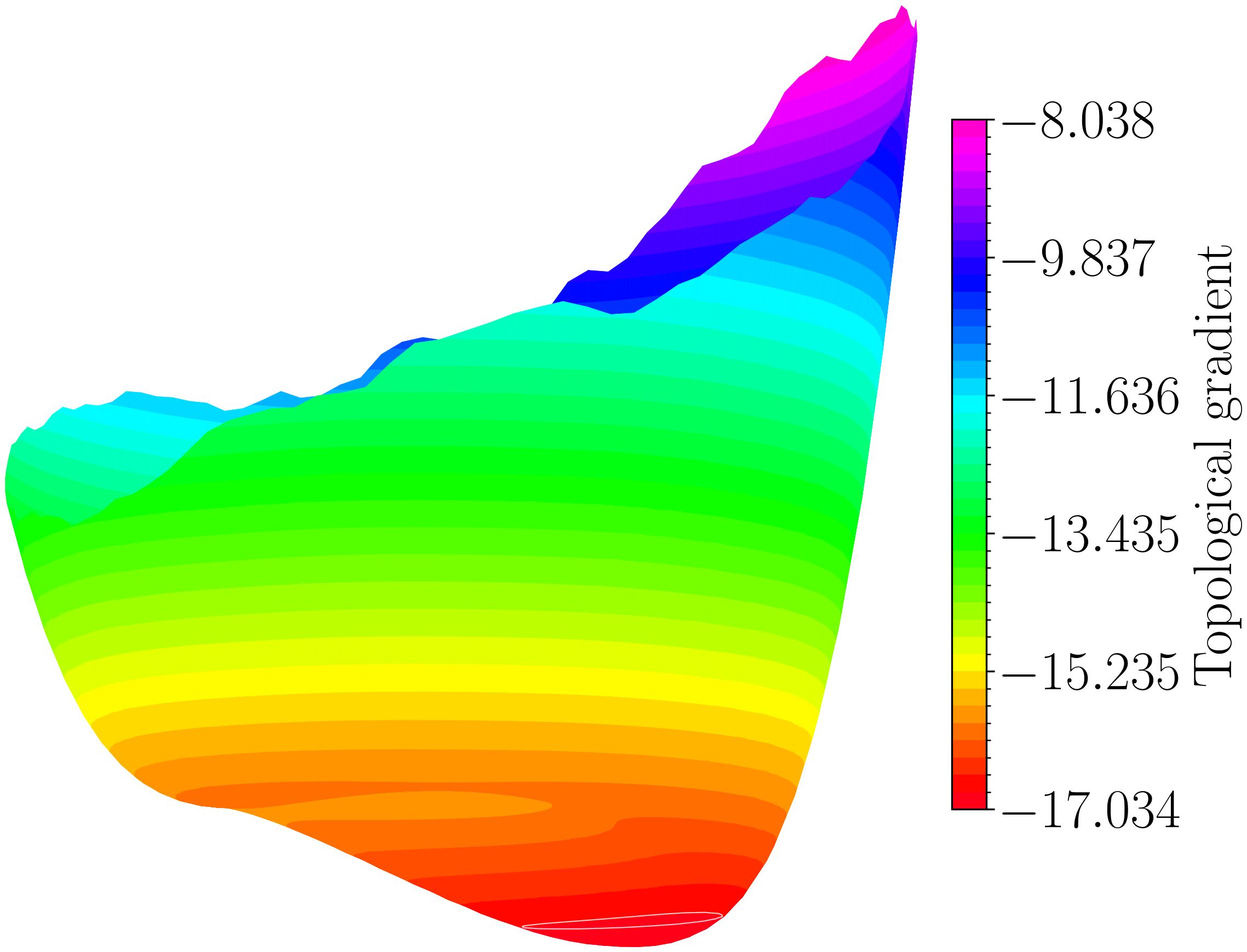}}
	\
    \includegraphics[width=0.32\linewidth]{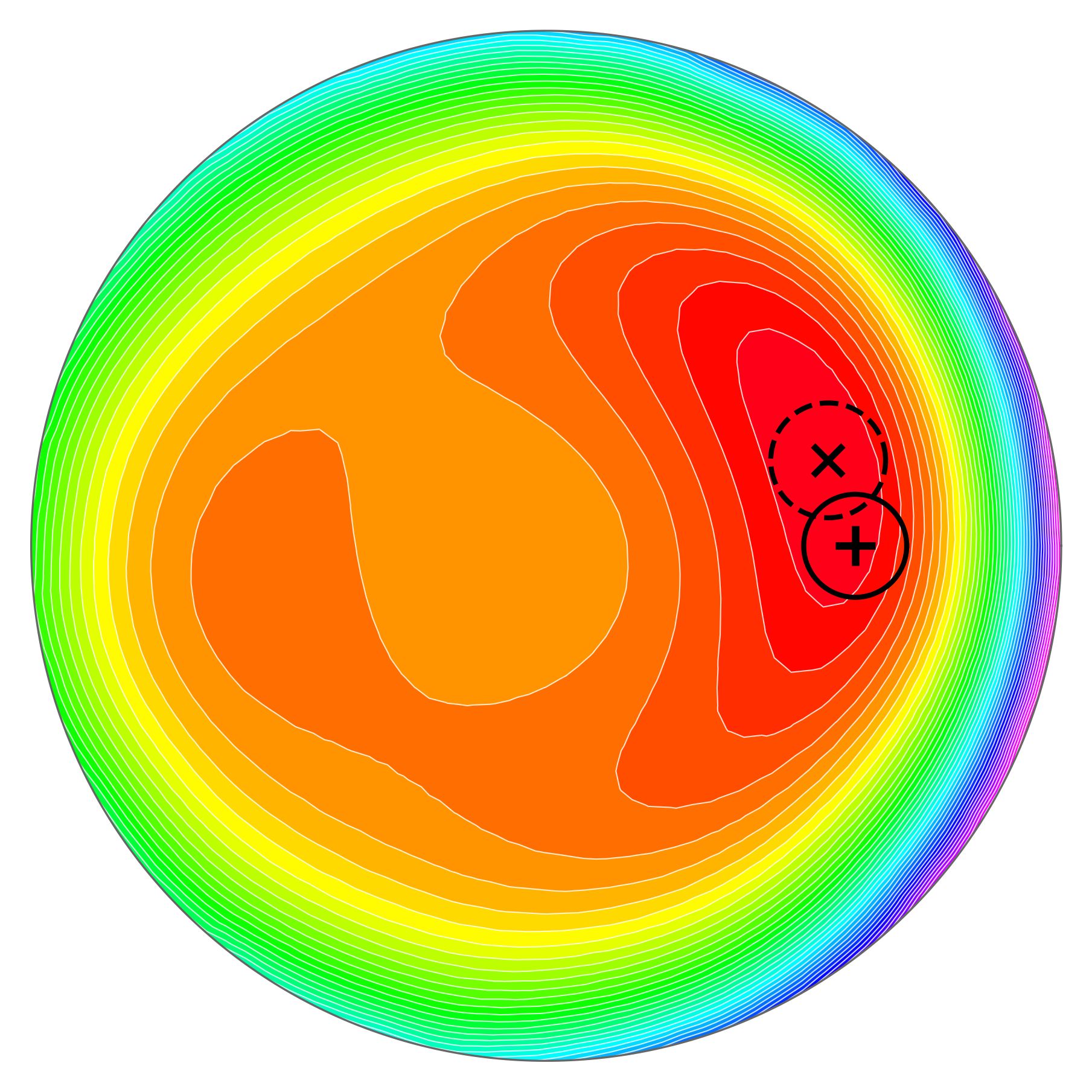}
    	\
    \includegraphics[width=0.32\linewidth]{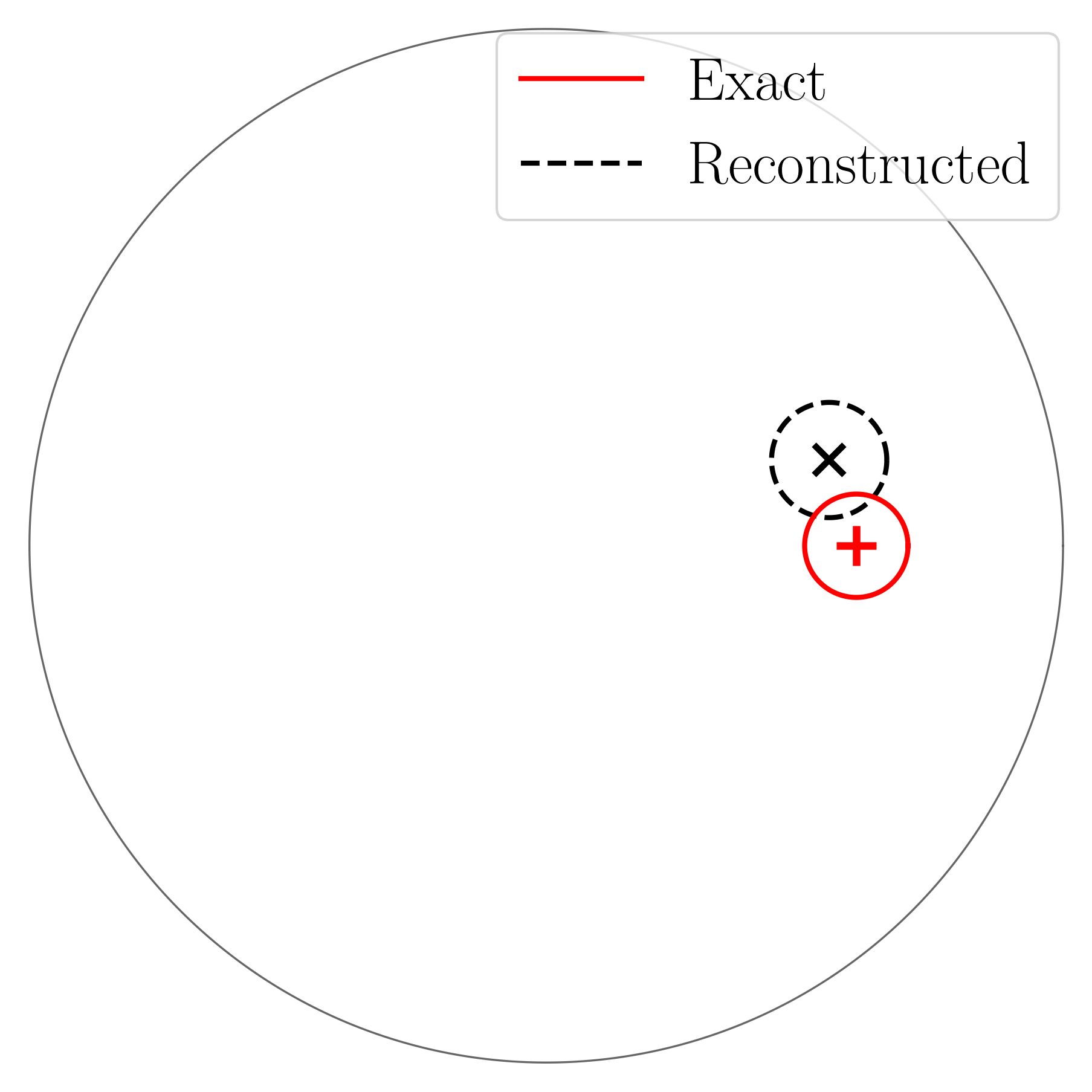}
    \caption{Noise level $\delta_{\mathrm{noise}} = 0.4$}
    \label{fig:ex4_b}
\end{subfigure}
\caption{Example~\ref{example4} for (a) $\delta_{\mathrm{noise}}=0.05$ and (b) $\delta_{\mathrm{noise}}=0.4$. Panels as in Figure~\ref{fig:ex3}.}
\label{fig:ex4}
\end{figure}
\end{example}

Example~\ref{example5} concerns two obstacles and the effect of their separation.
\begin{example}\label{example5}
Let $\Bstar=D(z_1^{\star},r^{\star})\cup D(z_2^{\star},r^{\star})$ with $r^{\star}=0.03$, $z_1^{\star}=(x_{\pm},\,0)$ and $z_2^{\star}=(-x_{\pm},\,0)$, where $x_{\pm}=0.15$, $0.2$ or $0.5$.
Each obstacle is reconstructed as a disc, with computed center $z_j^\dagger$ and radius $r_j^\dagger$, $j=1,2$; we use $T=3$ and $r_{\max}=0.1$ (Section~\ref{subsec:setting}).

The two discs are computed as follows, without using the exact obstacles.
The first center is obtained by the centroid rule of Section~\ref{subsec:alg} with $\theta_c=0.5$ and $R_c=0.05$.
The second center is obtained in the same way after the disc of radius $0.05$ around the first center has been removed from $\varOmega^\mu$; for this center, $z_{\min}$ and $\topgrad_{\min}$ in the centroid rule are the minimizer and the minimum of $\topgrad_h$ over the remaining set.
For given radii, the cost of the union of the two candidate discs is the discrete cost $J_h$ of Section~\ref{subsec:setting}; the state problem is solved on a mesh of the domain outside both discs, with each circle discretized as for Algorithm~\ref{alg:disc} and the homogeneous Dirichlet condition on both circles.
The radii are obtained from four one-dimensional scans of this cost, each over the radius of one disc:
(i)~the disc found first, without the second disc;
(ii)~the disc found second, with the first disc fixed at its radius from~(i);
(iii)~the disc found first, with the second disc fixed at its radius from~(ii);
(iv)~the disc found second, with the first disc fixed at its radius from~(iii).
Each scan consists of steps~3--5 of Algorithm~\ref{alg:disc} with $N_r=24$ radii in $[r_{\min},0.1]$; in addition, a radius is discarded if the two discs are less than $2h_{\mathrm{hole}}$ apart.
The computed radii are the results of scans~(iii) and~(iv), and $J_h$ in Tables~\ref{tab:ex5} and~\ref{tab:ex6} is the cost of the union of the two computed discs.
After the reconstruction, the index $j$ is assigned by matching the computed centers with $z_1^{\star}$ and $z_2^{\star}$ so that the sum of the distances between matched centers is minimal.
The disc found first is the one centered at $z_2^\dagger$ for $x_{\pm}=0.15$ and $0.2$, and the one centered at $z_1^\dagger$ for $x_{\pm}=0.5$.
We use $r_{\min}=0.005$ and $h_{\mathrm{hole}}=0.02$, except $h_{\mathrm{hole}}=0.003$ for $x_{\pm}=0.15$.

We use $\beta=5$, selected by trial and error. 
Table~\ref{tab:ex5} and Figure~\ref{fig:ex5} show the results for noise-free data.
In the middle panels of Figure~\ref{fig:ex5}, the curve for $j=1,2$ is the last scan of the radius of the disc centered at $z_j^\dagger$, that is, scan~(iii) or~(iv), shown as $J_h$ versus the trial radius $r$ of this disc (blue for $j=1$ and orange for $j=2$).
During these scans, the other disc keeps its current radius, which is its final radius only in scan~(iv); hence, $J_h$ in the tables is obtained in scan~(iv) at the computed radius, and the minimum values of the two curves differ in general.
The solid red line marks $r^{\star}$, which is the same for both obstacles, and the blue and orange dashed lines mark $r_1^\dagger$ and $r_2^\dagger$.
Each configuration is symmetric with respect to both coordinate axes, and so are the noise-free data and $\topgrad$; the differences between the results for $z_1^{\star}$ and $z_2^{\star}$ in Table~\ref{tab:ex5} therefore arise from the discretization and the reconstruction procedure.

For $x_{\pm}=0.2$, $\topgrad_h$ has two separate minima near $z_1^{\star}$ and $z_2^{\star}$ (Figure~\ref{fig:ex5_a}, left).
For $x_{\pm}=0.15$, the two minima merge into a single well (Figure~\ref{fig:ex5_b}, left), so the two obstacles are not distinguished visually in $\topgrad_h$; nevertheless, the computed centers have the smallest errors in Table~\ref{tab:ex5}.
The largest radius error occurs for $x_{\pm}=0.15$.
For $x_{\pm}=0.15$ and $x_{\pm}=0.2$, one radius is underestimated and the other overestimated, whereas the sum $r_1^\dagger+r_2^\dagger$ ($0.0630$ and $0.0596$, respectively) is close to $2r^{\star}=0.06$.
A possible explanation is that, for closely spaced obstacles, $J_h$ is more sensitive to the combined size of the two obstacles than to the individual radii.
For $x_{\pm}=0.15$, the cost as a function of the radius of the disc centered at $z_2^\dagger$ is flat and non-convex near its minimum: it has a local minimum near $r^{\star}$, and its smallest value on the grid, attained at a larger radius, is only slightly lower (Figure~\ref{fig:ex5_b}, middle).
The radius $r_2^\dagger$ is therefore poorly determined.
For $x_{\pm}=0.5$, one radius is recovered within $1\%$, whereas the other is underestimated.
In these configurations, the distance between the obstacles and their distance from $\varGamma$ change together, so the effects of the two distances are not separated.

We repeat the case $x_{\pm}=0.2$ with $\delta_{\mathrm{noise}}=0.06$ (Table~\ref{tab:ex6} and Figure~\ref{fig:ex6}).
The two minima of $\topgrad_h$ remain separated, and the computed centers coincide with those for noise-free data.
The radius errors are below $7\%$, and $J_h$ is larger than for noise-free data.
The radius scan in this test uses a different grid from that in Figure~\ref{fig:ex5} ($r_{\min}=10^{-4}$ instead of $0.005$), so the radius errors in Tables~\ref{tab:ex5} and~\ref{tab:ex6} are not directly comparable.
Here, the disc found first is the one centered at $z_1^\dagger$.
Since the minima of $\topgrad_h$ already merge for two obstacles whose centers are $0.3$ apart, additional difficulties are expected for higher noise levels and for three or more obstacles; these cases are outside the scope of the present study.
\begin{table}[h!]
\centering
\caption{Example~\ref{example5}: reconstruction results for two obstacles under noise-free data. The values of $\topgrad_{\min}$ and $J_h$ are common to the two rows of each configuration; $J_h$ is the cost of the union of the two computed discs.}
\label{tab:ex5}
\resizebox{\textwidth}{!}{%
\begin{tabular}{ccccccc}
\hline
$z_j^{\star}$
& $\topgrad_{\min}$
& Computed center $z_j^\dagger$
& Computed radius $r_j^\dagger$
& $|z_j^\dagger-z_j^{\star}|$
& $|r_j^\dagger-r^{\star}|/r^{\star}$ (\%)
& $J_h$ \\
\hline
$(0.15,\,0)$
& $-1.3162$
& $(0.1506,\,0.0056)$
& $0.0215$
& $0.0056$
& $28.26$
& $0.0025$ \\

$(-0.15,\,0)$
& $-1.3162$
& $(-0.1331,\,0.0001)$
& $0.0415$
& $0.0169$
& $38.38$
& $0.0025$ \\

\hline
$(0.2,\,0)$
& $-1.1930$
& $(0.2273,\,-0.0204)$
& $0.0257$
& $0.0341$
& $14.49$
& $0.0037$ \\

$(-0.2,\,0)$
& $-1.1930$
& $(-0.2071,\,0.0296)$
& $0.0339$
& $0.0304$
& $13.04$
& $0.0037$ \\

\hline
$(0.5,\,0)$
& $-0.5559$
& $(0.5342,\,0.0004)$
& $0.0298$
& $0.0342$
& $0.72$
& $0.0179$ \\

$(-0.5,\,0)$
& $-0.5559$
& $(-0.5249,\,-0.0087)$
& $0.0215$
& $0.0264$
& $28.26$
& $0.0179$ \\
\hline
\end{tabular}%
}
\end{table}
\begin{figure}[htp!]
\centering
\begin{subfigure}[b]{0.48\columnwidth}
    \centering
    \raisebox{0.32\height}{\includegraphics[width=0.3\linewidth]{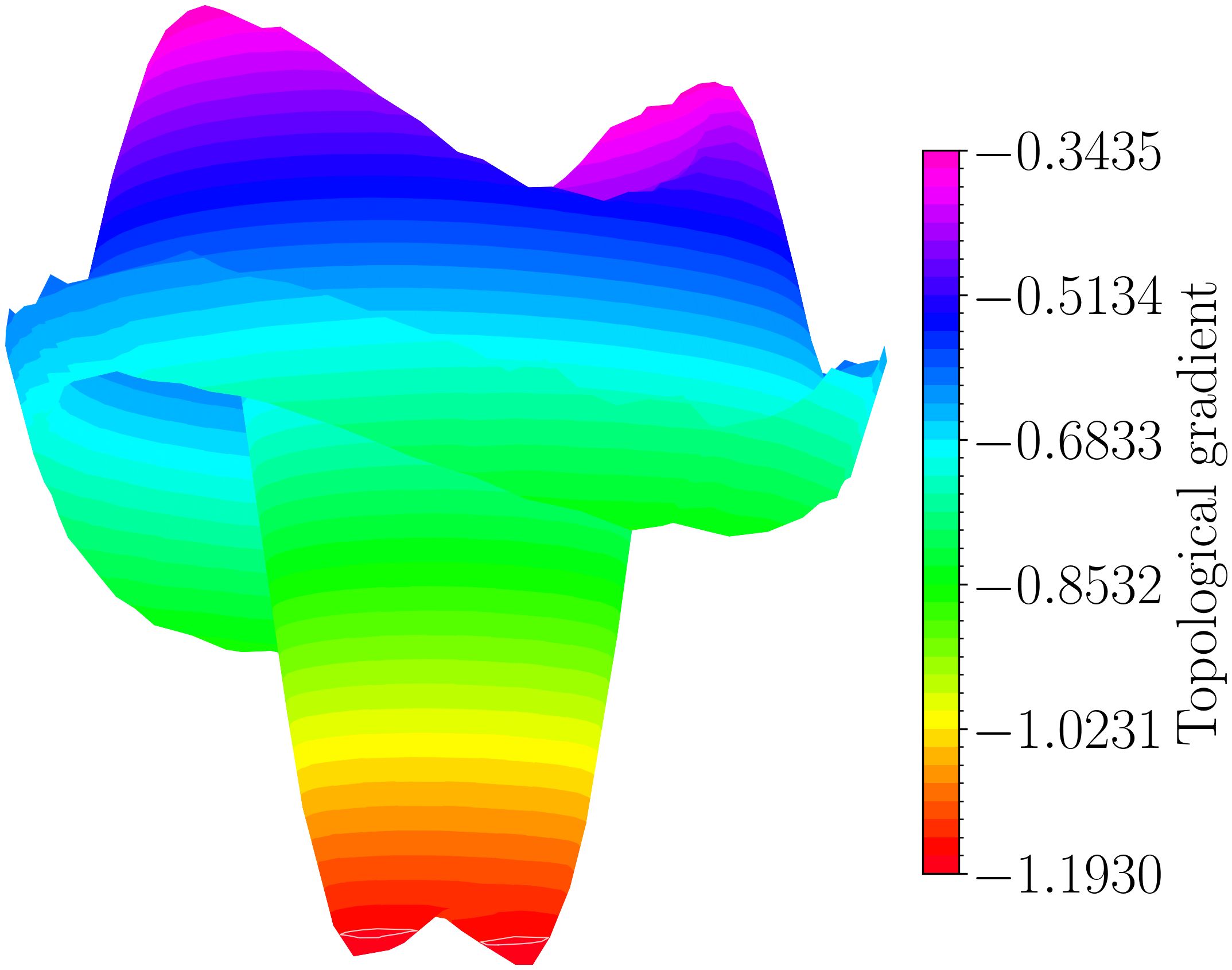}}
	\
    \includegraphics[width=0.32\linewidth]{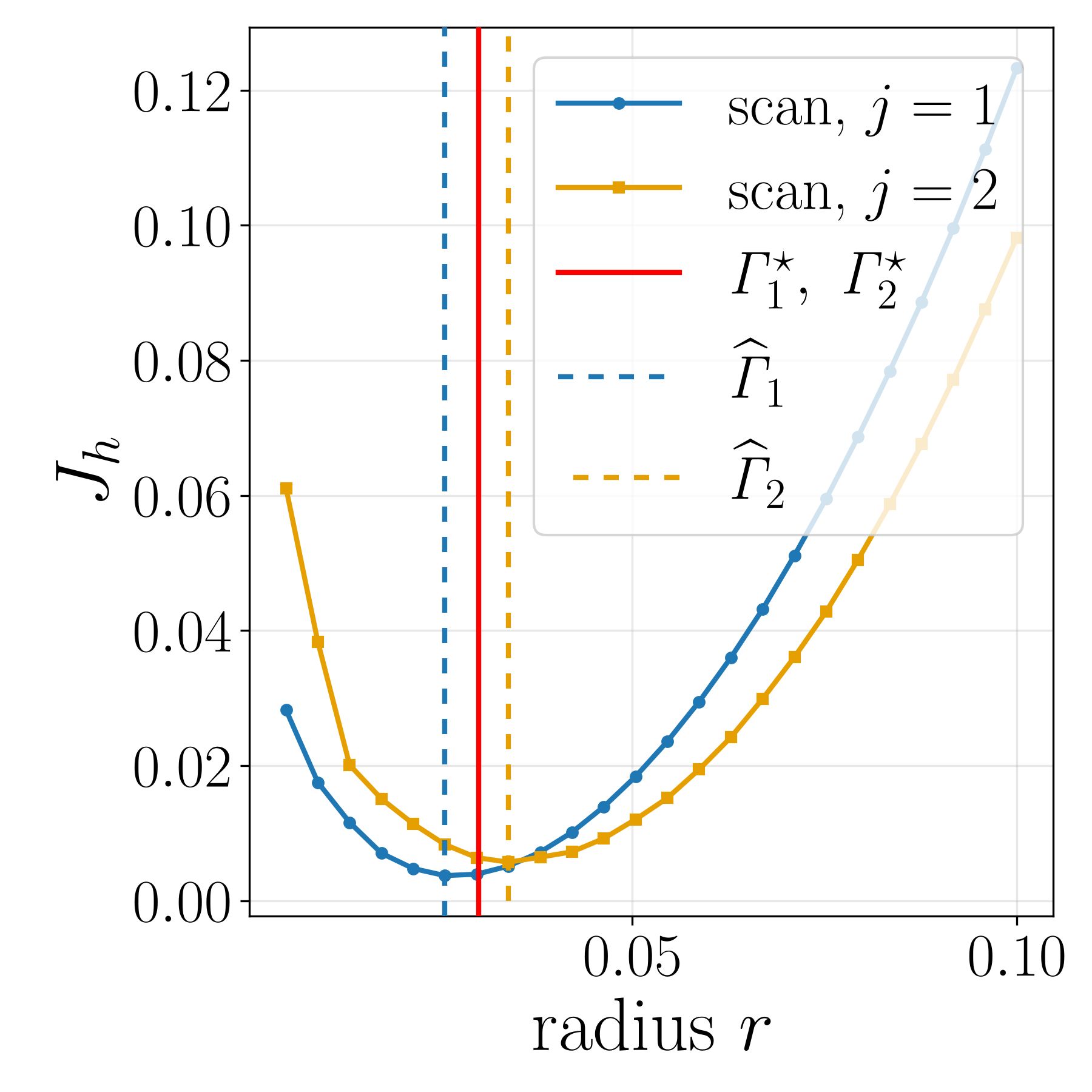}
	\
    \includegraphics[width=0.32\linewidth]{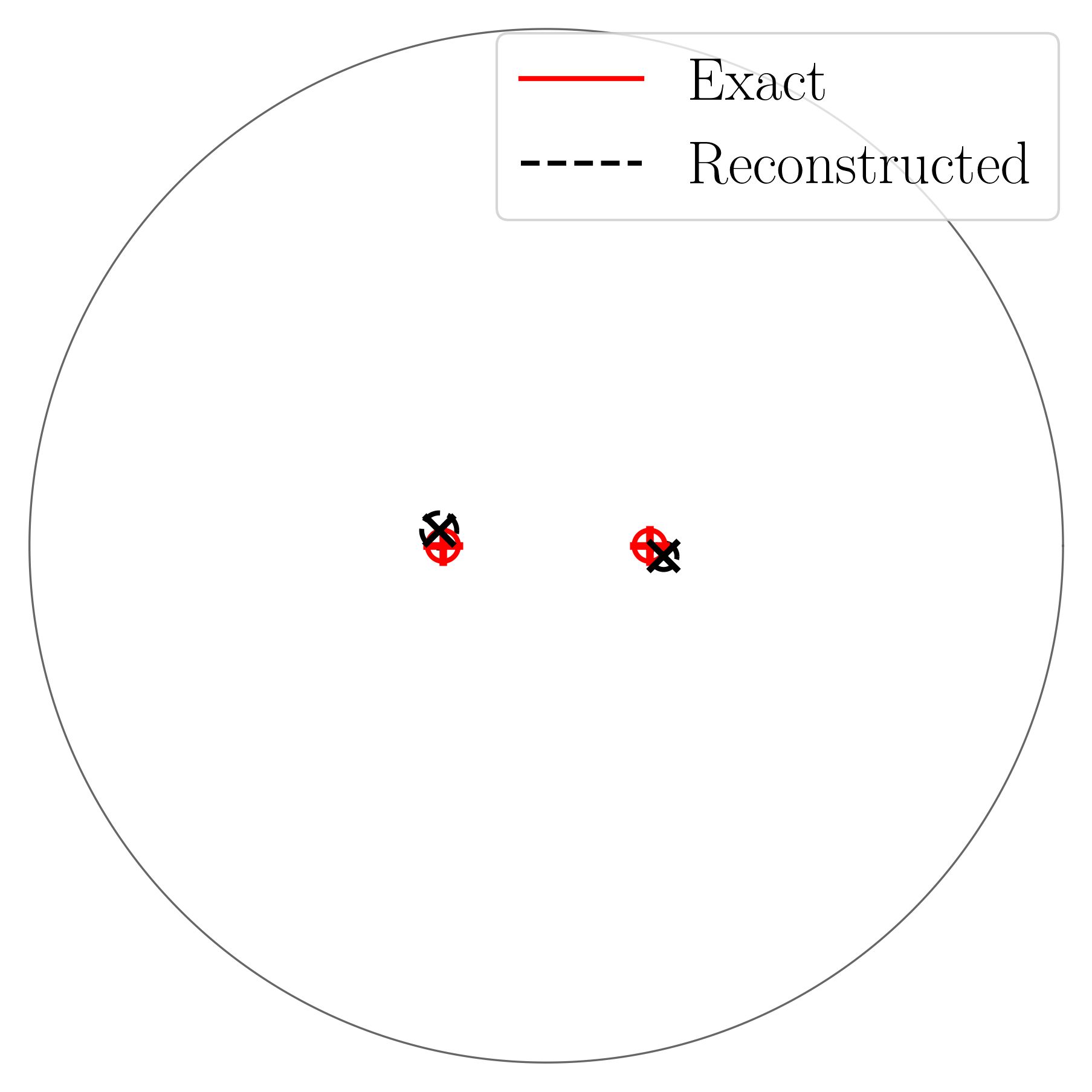}
    \caption{$x_{\pm}=0.2$}
    \label{fig:ex5_a}
\end{subfigure}
\begin{subfigure}[b]{0.48\columnwidth}
    \centering
    \raisebox{0.32\height}{\includegraphics[width=0.3\linewidth]{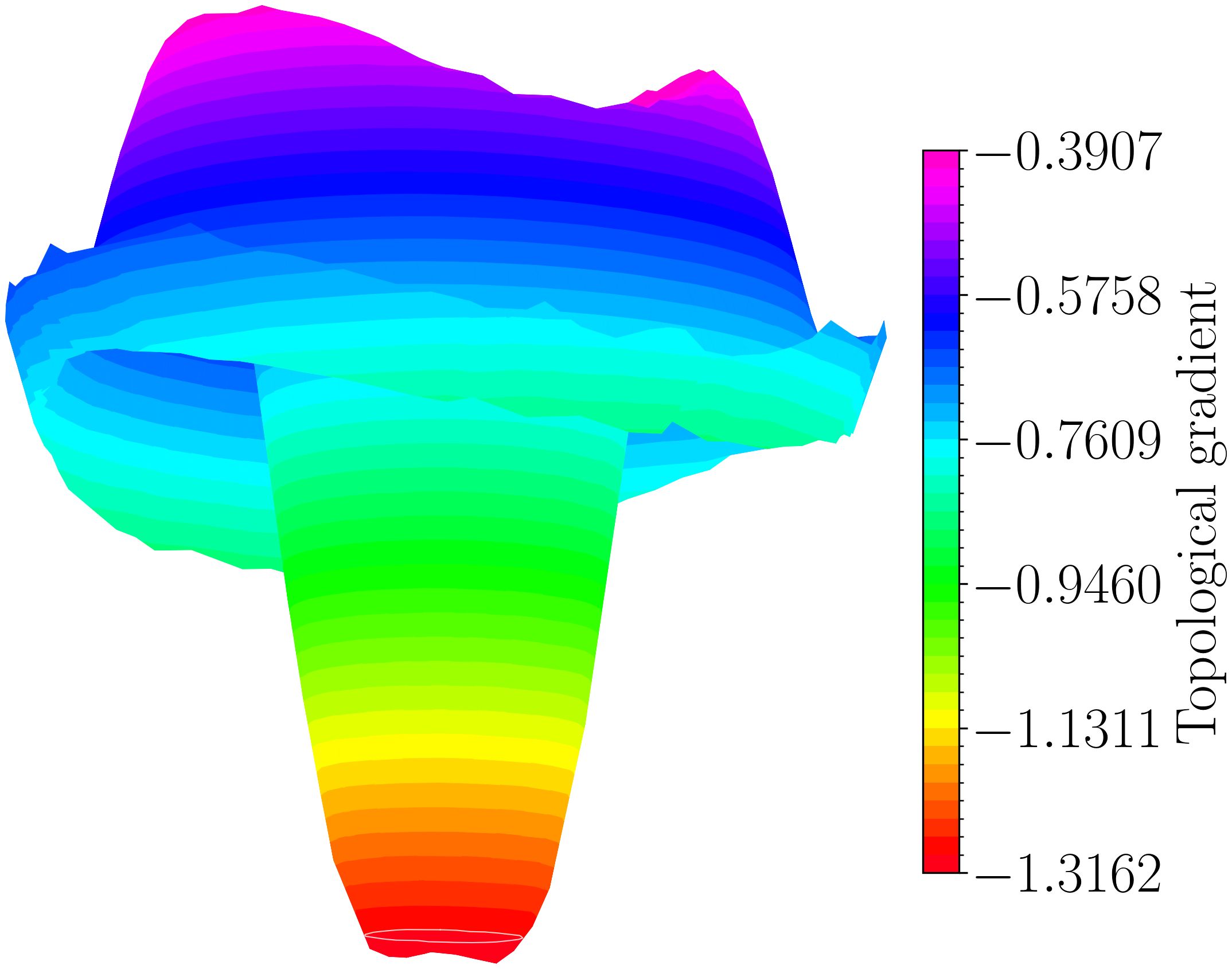}}
	\
    \includegraphics[width=0.32\linewidth]{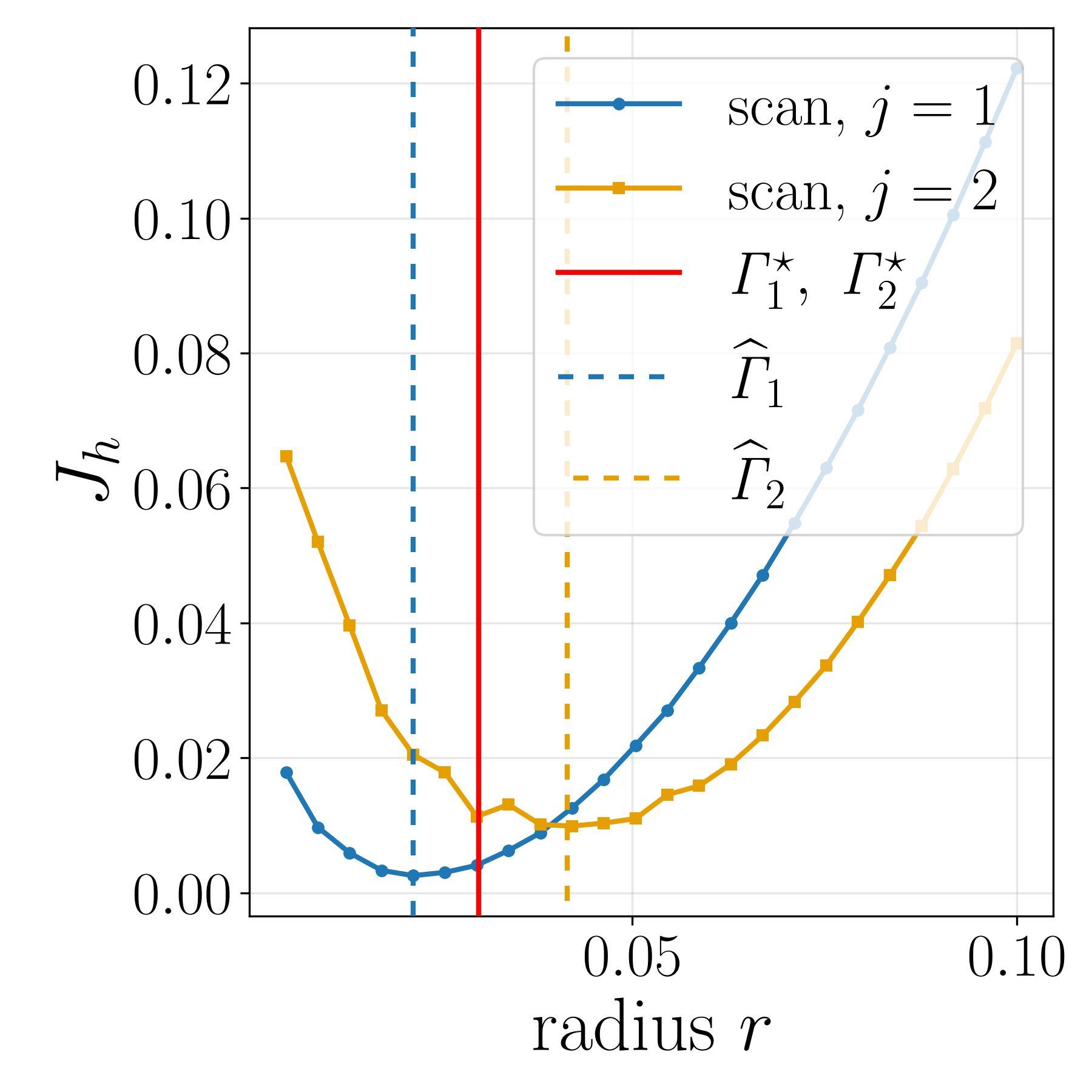}
	\
    \includegraphics[width=0.32\linewidth]{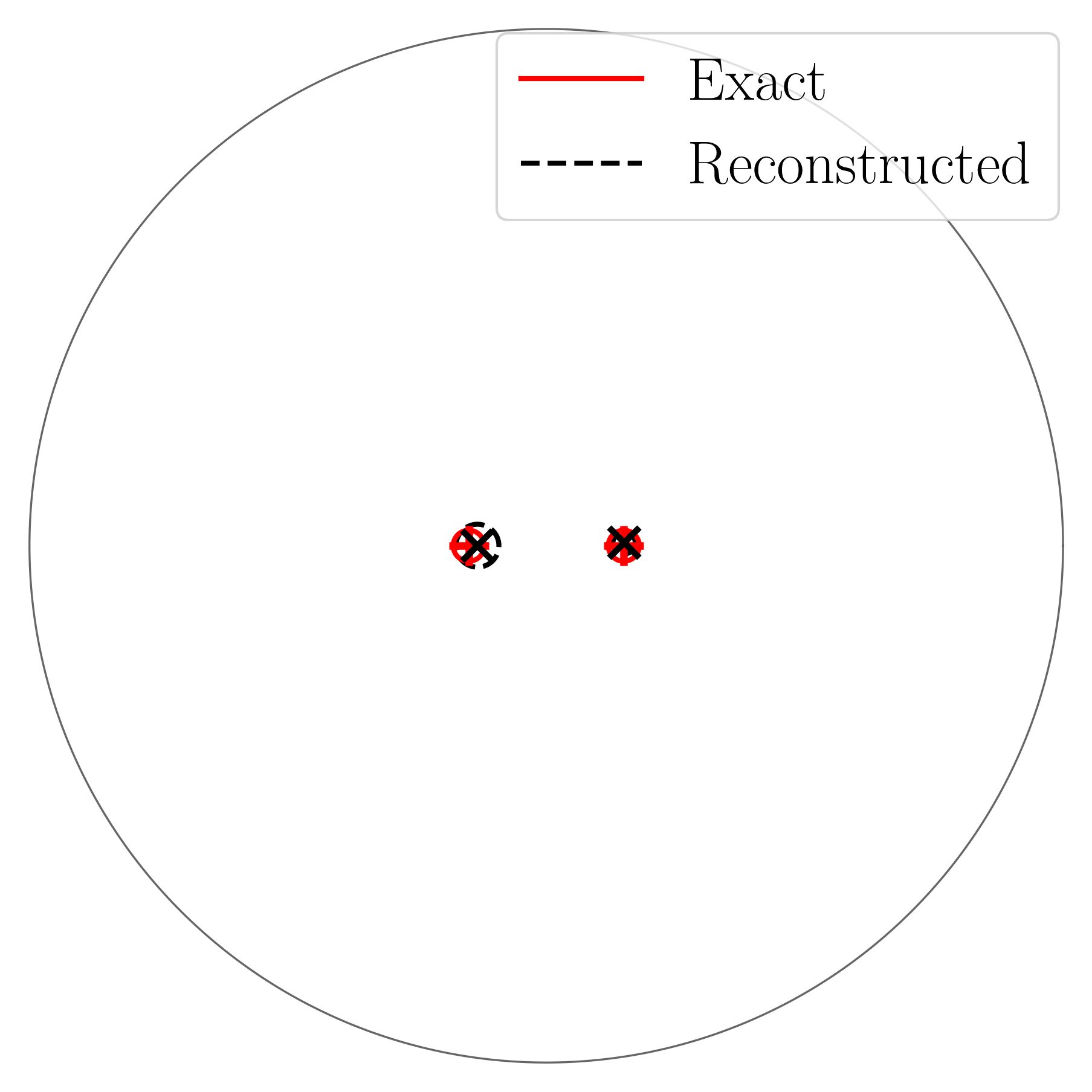}
    \caption{$x_{\pm}=0.15$}
    \label{fig:ex5_b}
\end{subfigure}
\caption{Example~\ref{example5} for (a) $x_{\pm}=0.2$ and (b) $x_{\pm}=0.15$. Left: $\topgrad_h$ on $\varOmega$. Middle: $J_h$ versus the radius $r$ of the disc centered at $z_1^\dagger$ (blue, circles) and at $z_2^\dagger$ (orange, squares) in the last scan of that radius; the solid red line marks $r^{\star}$, and the blue and orange dashed lines mark $r_1^\dagger$ and $r_2^\dagger$. Right: exact (solid) and reconstructed (dashed) obstacles.}
\label{fig:ex5}
\end{figure}

\begin{table}[h!]
\centering
\caption{Example~\ref{example5}: reconstruction results for two obstacles under noisy data \fergy{with} $\delta_{\mathrm{noise}}=0.06$\fergy{. The values of $\topgrad_{\min}$ and $J_h$ are common to both rows, as in Table~\ref{tab:ex5}.}}
\label{tab:ex6}
\resizebox{\textwidth}{!}{%
\begin{tabular}{ccccccc}
\hline
$z_j^{\star}$
& $\topgrad_{\min}$
& Computed center $z_j^\dagger$
& Computed radius $r_j^\dagger$
& $|z_j^\dagger-z_j^{\star}|$
& $|r_j^\dagger-r^{\star}|/r^{\star}$ (\%)
& $J_h$  \\
\hline
$(0.2,\,0)$
& $-1.1828$
& $(0.2273,\,-0.0204)$
& $0.0279$
& $0.0341$
& $6.90$
& $0.0082$ \\

$(-0.2,\,0)$
& $-1.1828$
& $(-0.2071,\,0.0296)$
& $0.0280$
& $0.0304$
& $6.51$
& $0.0082$ \\

\hline
\end{tabular}%
}
\end{table}
\begin{figure}[htp!]

\centering
    \raisebox{0.24\height}{\includegraphics[width=0.22\linewidth]{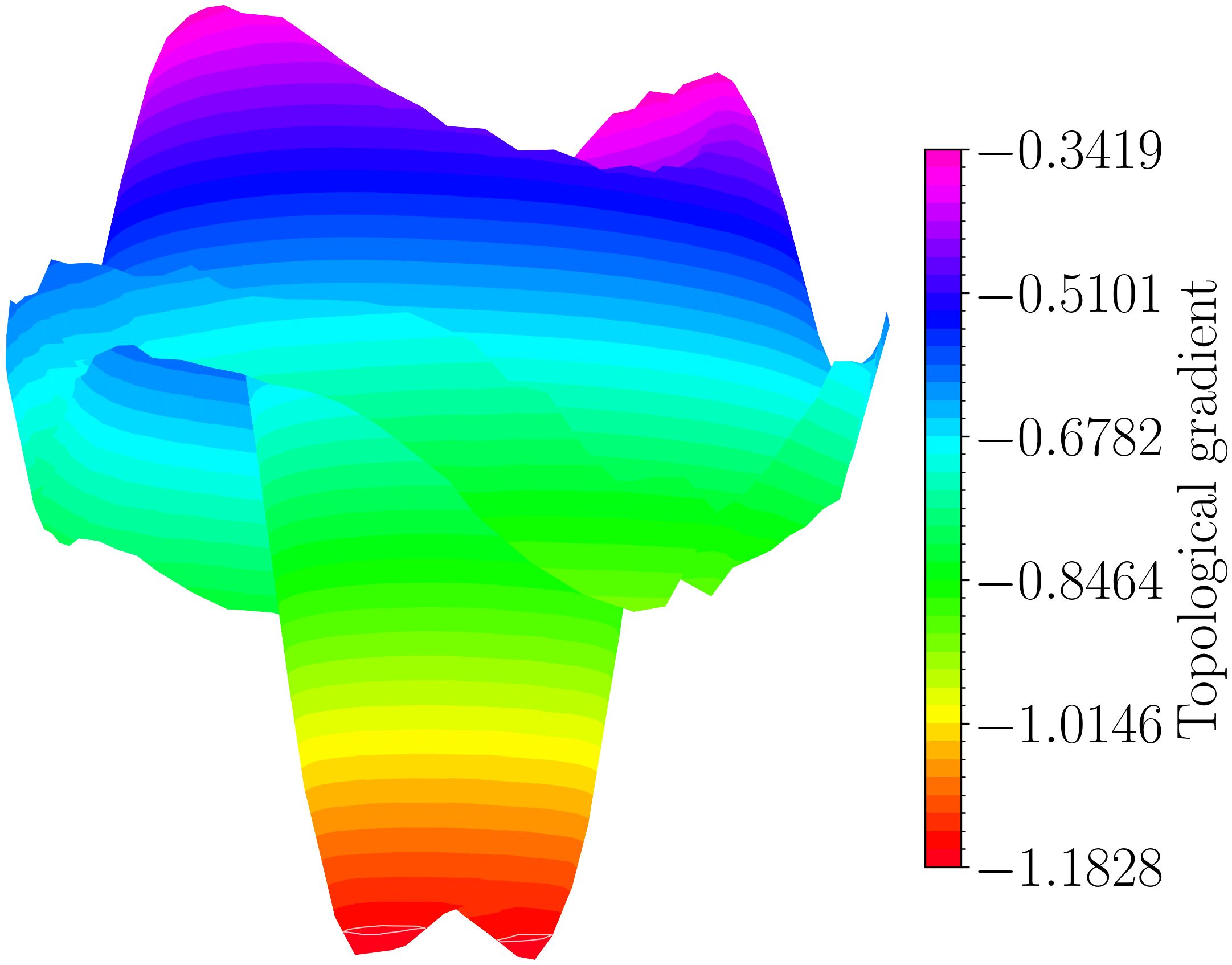}}
	\quad
    \includegraphics[width=0.22\linewidth]{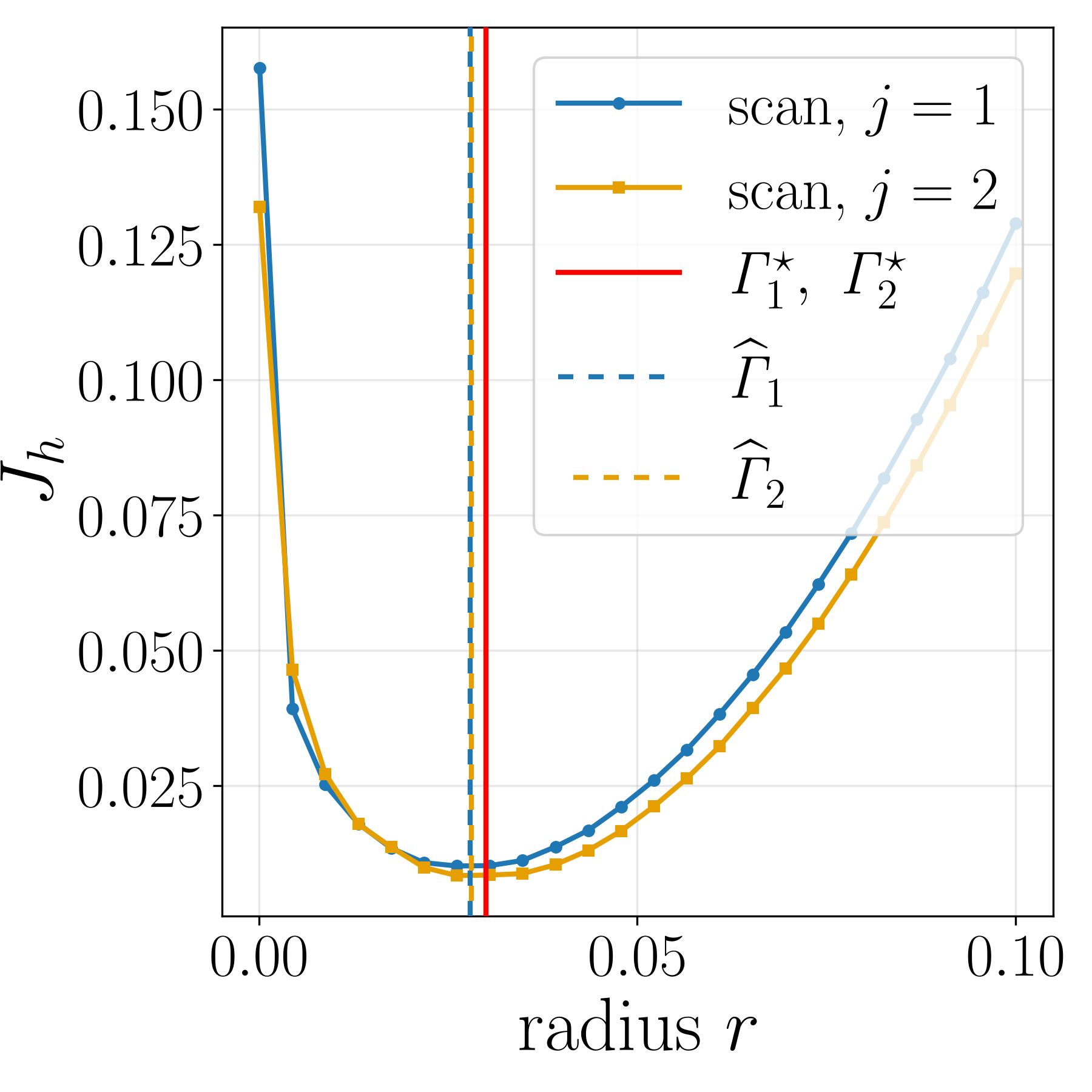}
	\
    \includegraphics[width=0.22\linewidth]{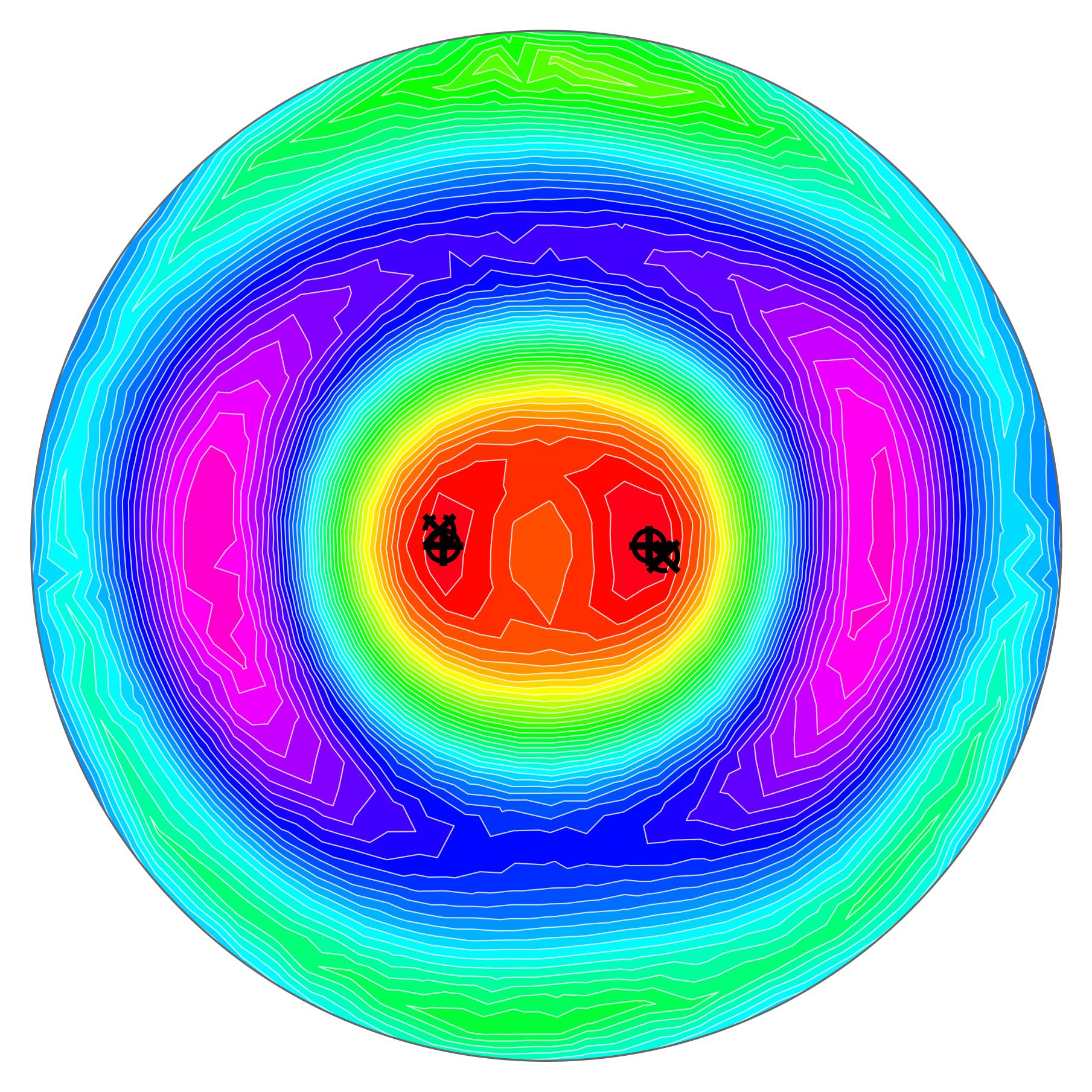}
	\
    \includegraphics[width=0.22\linewidth]{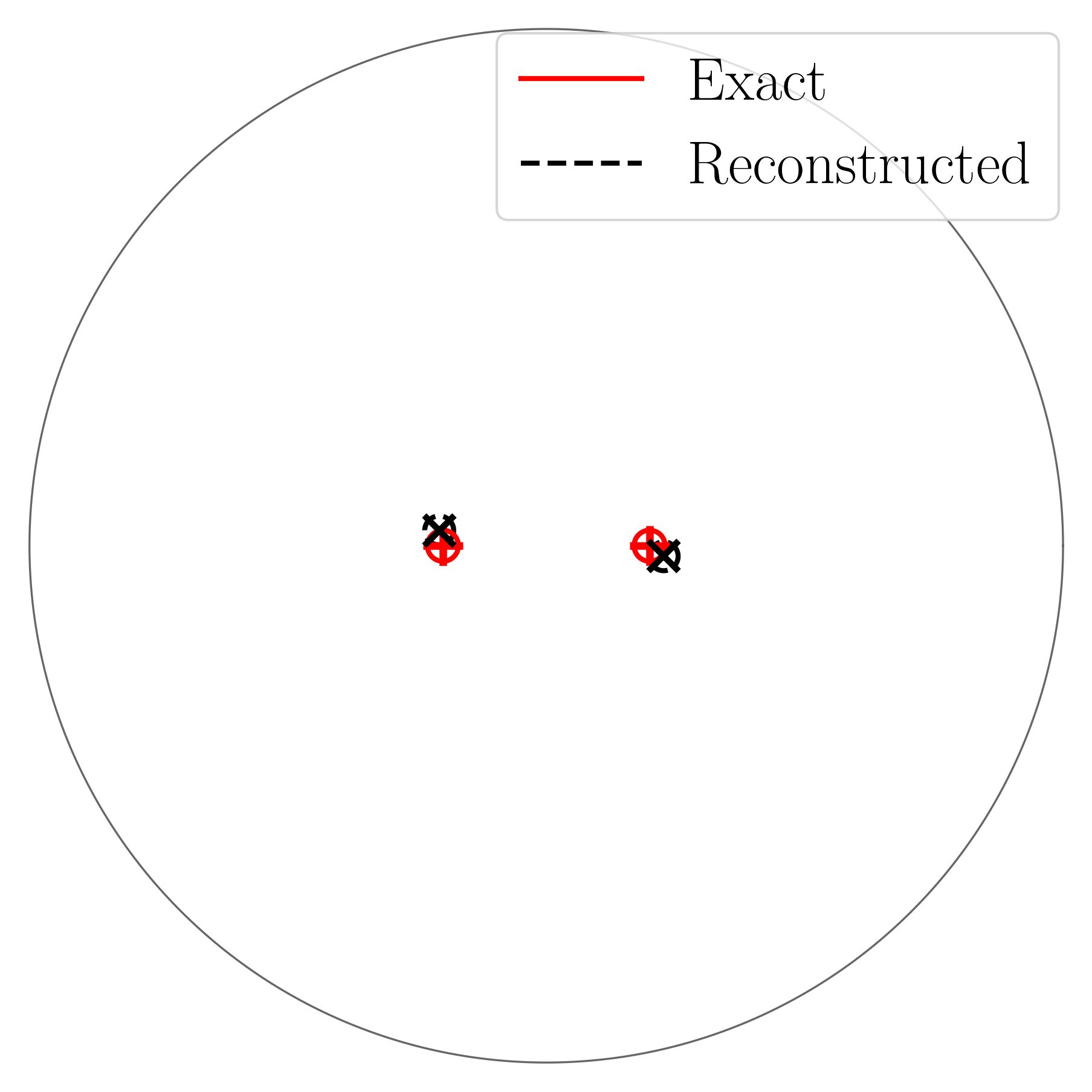}
        \caption{Example~\ref{example5} with $x_{\pm}=0.2$ and $\delta_{\mathrm{noise}}=0.06$. From left to right: $\topgrad_h$ on $\varOmega$; \fergy{$J_h$} versus the radius of each reconstructed disc, as in Figure~\ref{fig:ex5}; level sets of $\topgrad_h$ with the exact (solid) and reconstructed (dashed) obstacles; exact (solid) and reconstructed (dashed) obstacles.}
    \label{fig:ex6}
\end{figure}
\end{example}

\section{Conclusion}\label{sec:conclusion}
We formulated the recovery of an embedded Dirichlet obstacle in a 2D scalar wave equation as the minimization of a $\beta$-weighted CCBM volume cost, which vanishes at the true obstacle.
We established well-posedness and obstacle-independent stability for the associated complex Robin wave problem and derived, under an adjoint regularity assumption, a topological expansion with inverse-logarithmic scaling.
Motivated by this expansion, we proposed a one-iteration reconstruction method using the topological derivative.
In the numerical tests, $\beta=1$ (i.e., the conventional CCBM) failed to locate the obstacle \fergy{in Example~\ref{example1}}, whereas sufficiently large $\beta > 1$ gave reconstructions overlapping the exact obstacles for noise-free data, consistent with \cite{EssahraouiCherratAfraitesRabago2026,AfraitesHadriHriziRabago2026}.
The present study relies only on topological sensitivity; the reconstruction of non-circular obstacles and of obstacles larger than those tested here is beyond its scope.
These cases, involving a coupling of topology and shape optimization, will be addressed in a separate forthcoming study.

\section*{Acknowledgment}
\corr{LA is supported by the project Toubkal/25/205 -- Campus France: 51628SC.}
JFTR is supported by the JSPS Postdoctoral Fellowships for Research in Japan (Grant No. JP24KF0221) and partially supported by the JSPS Grant-in-Aid for Early-Career Scientists (Grant No. JP23K13012) and JST CREST (Grant No. JPMJCR2014).
JFTR also acknowledges the International Laboratory Project of Kanazawa University (J-PEAKS).

\section*{Declaration of AI-Assisted Tools}
All mathematical results, arguments, and the original writing of this work are the authors' own.
\fergy{An} AI tool (GPT-5.6 Luna) was used to assist with proofreading, editing the language for clarity and readability, preparing tables, and refining the proof of Theorem~\ref{thm:wp}.
The authors reviewed and revised the manuscript as necessary and take full responsibility for its content.


\appendix
\section{Proofs for the forward and CCBM state problems}\label{app:proofs}

This appendix proves the results of Sections~\ref{sec:inverse} and~\ref{sec:ccbm-state} on the Robin problem \eqref{eq:robin-wave}, the forward state and the CCBM state.
Appendix~\ref{app:proof_strategy} outlines the argument, which follows \cite{BaoGaoLi2018}; Appendix~\ref{app:laplace} recalls the facts on the Laplace transform that we use; Appendix~\ref{app:aux} treats the problem in the Laplace domain; Appendix~\ref{app:proof-wp} proves Theorem~\ref{thm:wp}; Appendix~\ref{app:time} proves the results on regularity in time; and Appendix~\ref{app:space} outlines the standard proofs of those on regularity in space.
Each auxiliary result is followed by its proof.

Throughout, $B\in\calB$, $\beta\ge0$ and $\kappa\in\{\pm1\}$, and the notation and constants of Sections~\ref{subsec:notation}--\ref{subsec:stability} are used.
Recall the form $a_\kappa$ in \eqref{eq:sesquilinear_a_kappa}, and for $s\in\mathbb C$ put
\begin{equation}
\label{eq:sesquilinear_b_s_and_N_s}
b_s(\zeta,\phi)\coloneqq s^2(\zeta,\phi)+a_\kappa(\zeta,\phi),
\qquad
N_s(\zeta)\coloneqq|s|^2\|\zeta\|^2+\|\nabla\zeta\|^2,\qquad\zeta,\phi\in V_B .
\end{equation}
These are the Laplace-domain counterparts of \eqref{eq:robin-wave} and of the energy.
Formally, if $\zeta$ solves \eqref{eq:robin-wave}, then $\widehat{\partial_t^2\zeta}=s^2\hat\zeta$ because the initial data vanish, so the Laplace transform $\hat\zeta(s)$ satisfies $b_s(\hat\zeta,\phi)=(\hat F,\phi)+\int_\varGamma\hat q\,\overline\phi\,ds$ for all $\phi\in V_B$; and $N_s(\hat\zeta)=\|\widehat{\partial_t\zeta}\|^2+\|\nabla\hat\zeta\|^2$ corresponds to the energy $\|\partial_t\zeta\|^2+\|\nabla\zeta\|^2$.

\subsection{Strategy of the proofs}\label{app:proof_strategy}

Following the Laplace-transform framework for time-domain wave problems \cite{GaoLiLi2018,BaoGaoLi2018}, we establish well-posedness through solvability in the Laplace domain and inversion of the transform.
The argument has three main steps.
\begin{enumerate}[label=(\arabic*),leftmargin=*]
\item \emph{Laplace domain} (Appendix~\ref{app:aux}). For $s=\sigma+\ii\tau$, testing the transformed problem with $s\hat\zeta$ gives
\[
\operatorname{Re}b_s(\hat\zeta,s\hat\zeta)=\sigma N_s(\hat\zeta)+\kappa\beta\tau\|\hat\zeta\|_\varGamma^2
\]
(see \eqref{eq:laplace-identity}). The first term is coercive. The second term has no sign, because the Robin coefficient $\ii\kappa\beta$ is purely imaginary, and it grows with $|\tau|$. The multiplicative trace inequality \eqref{ineq:trace} allows us to absorb it for $\sigma\ge\sigma_0$ (Lemma~\ref{lem:coercive}).
The Lax--Milgram lemma, with coercivity in the sense of \cite[Thm.~1, Eq.~(1.2), p.~376]{DautrayLionsv21998},  
then gives unique solvability, a resolvent estimate that is uniform on vertical lines, and holomorphy in $s$ (Lemma~\ref{lem:laplace}).
\item \emph{Time domain} (Appendix~\ref{app:proof-wp}). Integrating the resolvent estimate along vertical lines and applying Plancherel's identity and the Paley--Wiener theorem for Hilbert-space-valued functions yields a causal function on $(0,\infty)$, whose restriction to $\interval$ is an energy solution, together with a weighted stability estimate. Uniqueness of energy solutions is proved separately by a cut-off in time. This proves Theorem~\ref{thm:wp}.
\item \emph{Regularity} (Appendices~\ref{app:time} and~\ref{app:space}). Differentiating the data in time (Lemma~\ref{lem:diff}) gives Theorem~\ref{thm:time}, which is applied to the forward state (Proposition~\ref{prop:forward}) and to the CCBM state (Theorem~\ref{thm:ccbm}). Spatial regularity follows from standard elliptic regularity for the Robin problem at each fixed time (Lemma~\ref{lem:elliptic}, Theorem~\ref{thm:space} and Corollary~\ref{cor:ccbm-reg}).
\end{enumerate}
The constants in steps~(1) and~(2) involve only $C_{\ast}$, $\beta$ and $T$. They are independent of the obstacle because \eqref{ineq:trace} holds on $V_B$ with the constant of the fixed domain $\varOmega$, by the zero-extension argument of Section~\ref{subsec:notation}.

\subsection{The Laplace transform}\label{app:laplace}

Let $X$ be a Hilbert space and $\sigma\in\RR$. We write $L^2_\sigma(X)$ for the space of measurable functions $h:(0,\infty)\to X$ with $e^{-\sigma t}h\in L^2(0,\infty;X)$, normed by
\[
\|h\|_{L^2_\sigma(X)}\coloneqq\Bigl(\int_0^\infty e^{-2\sigma t}\|h(t)\|_X^2\,dt\Bigr)^{1/2};
\]
when $X$ is clear from the context we write $L^2_\sigma$.
Functions in $L^2_\sigma(X)$ for some $\sigma\in\RR$ are said to be \emph{of exponential $L^2$-type}.
We use three elementary properties of these norms, which follow directly from the definition:
\begin{enumerate}[label=(W\arabic*),leftmargin=*]
\item\label{it:W1} $\|h\|_{L^2_\sigma(X)}$ is nonincreasing in $\sigma$; in particular, $L^2_{\sigma_1}(X)\subset L^2_\sigma(X)$ for $\sigma\ge\sigma_1$;
\item\label{it:W2} if $h=0$ on $(T,\infty)$, then $\|h\|_{L^2_\sigma(X)}\le\|h\|_{L^2(0,T;X)}$ for $\sigma\ge0$;
\item\label{it:W3} if $h=0$ on ${{I}}_{1} \coloneqq (0,t_1)$, then $\|h\|_{L^2_\sigma(X)}\le e^{-\sigma t_1}\|h\|_{L^2_0(X)}$ for $\sigma\ge0$.
\end{enumerate}
For $h\in L^2_{\sigma_1}(X)$, the Laplace transform
\begin{equation}\label{eq:definition_Laplace_transform}
 \hat h(s)=\int_0^\infty e^{-st}h(t)\,dt
\end{equation}
converges absolutely and is holomorphic for $\operatorname{Re}s>\sigma_1$ \cite[Thm.~1.5.1, p.~32]{ABHN11} (see also \cite[Sec.~6]{HalpernRauch2014}).
We use the following standard facts (see \cite[Prop.~1.4.1, Cor.~1.6.5--1.6.6, Thms.~1.8.2--1.8.3]{ABHN11}).
\begin{enumerate}[label=(L\arabic*),leftmargin=*]
\item\label{it:L1} \emph{Plancherel's identity and uniqueness.} If $h\in L^2_{\sigma_1}(X)$, then for every $\sigma>\sigma_1$
\[
\int_{\RR}\|\hat h(\sigma+\ii\tau)\|_X^2\,d\tau=2\pi\,\|h\|^2_{L^2_\sigma(X)} .
\]
In particular, if $h_1,h_2\in L^2_{\sigma_1}(X)$ and $\hat h_1=\hat h_2$ on some right half-plane, then $h_1=h_2$ a.e. (see \cite[Thm.~1.8.2, p.~45 and the identity in the proof of Thm.~1.8.3, p.~47]{ABHN11}).
\item\label{it:L2} \emph{Paley--Wiener theorem.} If $\Phi$ is holomorphic on $\{\operatorname{Re}s>\sigma_1\}$ with values in $X$ and $\sup_{\sigma>\sigma_1}\int_{\RR}\|\Phi(\sigma+\ii\tau)\|^2_X\,d\tau<\infty$, then $\Phi=\hat h$ on $\{\operatorname{Re}s>\sigma_1\}$ for a unique $h\in L^2_{\sigma_1}(X)$ \cite[Thm.~1.8.3, p.~47, applied to $\Phi(\sigma_1+\cdot)$ with the shift rule of Prop.~1.6.1\,a), p.~36]{ABHN11}.
\item\label{it:L3} \emph{Derivatives and primitives.} (a)~If $h\in H^1_{\mathrm{loc}}([0,\infty);X)$, $h(0)=0$, and $h,h'\in L^2_{\sigma_1}(X)$, then $\widehat{h'}(s)=s\hat h(s)$ for $\operatorname{Re}s>\sigma_1$. (b)~If $w\in L^2_{\sigma_1}(X)$ with $\sigma_1>0$, then $h(t)\coloneqq\int_0^tw(r)\,dr$ belongs to $L^2_\sigma(X)$ for every $\sigma>\sigma_1$, and $\hat h(s)=\hat w(s)/s$ for $\operatorname{Re}s>\sigma_1$ \cite[Cor.~1.6.5--1.6.6, p.~38]{ABHN11}.
\item\label{it:L4} \emph{Bounded operators.} If $L:X\to Y$ is a bounded linear operator into a Hilbert space $Y$ and $h\in L^2_{\sigma_1}(X)$, then $Lh\in L^2_{\sigma_1}(Y)$ and $\widehat{Lh}=L\hat h$ for $\operatorname{Re}s>\sigma_1$, because bounded linear operators commute with the Bochner integral \cite[Prop.~1.1.6, p.~11]{ABHN11}.
\end{enumerate}
We use \ref{it:L4} for the embedding $V_B\hookrightarrow L^2(\varOmega_B)$, for $\nabla:V_B\to L^2(\varOmega_B)^2$, and for the functionals $\zeta\mapsto(\zeta,\phi)$ and $\zeta\mapsto a_\kappa(\zeta,\phi)$ with fixed $\phi\in V_B$.

\subsection{The problem in the Laplace domain}\label{app:aux}

We first justify the two inequalities \eqref{ineq:trace} and \eqref{ineq:friedrichs}, and then prove two key estimates.
\begin{lemma}
\label{lem:trace-friedrichs}
Let $\varOmega\subset\RR^2$ be a bounded connected Lipschitz domain.
There are constants $C_{\ast},C_F>0$, depending only on $\varOmega$, such that \eqref{ineq:trace} and \eqref{ineq:friedrichs} hold for all $\zeta\in H^1(\varOmega)$. Moreover $\|\psi\|_\varGamma\le C_{\ast}^{1/2}\|\psi\|_{H^{1/2}(\varGamma)}$ for $\psi\in H^{1/2}(\varGamma)$.
\end{lemma}

\begin{proof}
Inequality \eqref{ineq:trace} on Lipschitz domains follows from \cite[Thm.~1.5.1.10, p.~41]{Grisvard1985} with $p=2$, after optimizing the free parameter.
Inequality \eqref{ineq:friedrichs} follows by an argument analogous to that for the Poincar\'e inequality in \cite[proof of Thm.~1, p.~290]{Evans2010}; hence omitted.
Now, let $\psi\in H^{1/2}(\varGamma)$ and $w\in H^1(\varOmega)$ with $w|_\varGamma=\psi$.
Then \eqref{ineq:trace} gives $\|\psi\|^2_\varGamma\le C_{\ast}\|w\|\,\|w\|_{H^1(\varOmega)}\le C_{\ast}\|w\|^2_{H^1(\varOmega)}$, and taking the infimum over $w$ gives $\|\psi\|_\varGamma\le C_{\ast}^{1/2}\|\psi\|_{H^{1/2}(\varGamma)}$.
\end{proof}


\begin{lemma}
\label{lem:coercive}
Let $\zeta\in V_B$.
\begin{enumerate}[label=(\roman*)]
\item For $\lambda\in(0,1]$, we have $\ \|\zeta\|_\varGamma^2\le\lambda\|\nabla\zeta\|^2+C_1\lambda^{-1}\|\zeta\|^2$.
\item Let $s=\sigma+\ii\tau$ with $\sigma\ge\sigma_0$. Then $\sigma_0\ge2$, $|s|\ge2$, and
\[
\operatorname{Re}\,b_s(\zeta,s\zeta)\ge\frac\sigma2\,N_s(\zeta)\ge\frac\sigma2\,\|\zeta\|^2_{H^1}.
\]
\end{enumerate}
\end{lemma}

\begin{proof}
Part~(i) follows from \eqref{ineq:trace}, $\|\zeta\|_{H^1}\le\|\zeta\|+\|\nabla\zeta\|$ and Young's inequality $C_{\ast}\|\zeta\|\,\|\nabla\zeta\|\le\lambda\|\nabla\zeta\|^2+\frac{C_{\ast}^2}{4\lambda}\|\zeta\|^2$, because $C_{\ast}+\frac{C_{\ast}^2}{4\lambda}\le C_1\lambda^{-1}$ for $\lambda\in(0,1]$.
%
%
%
We prove part~(ii) as follows.
Since $C_1\ge1$, \eqref{eq:C1_and_sigma0} gives $\sigma_0\ge2$, and hence $|s|\ge\sigma\ge\sigma_0\ge2$.
We first compute $\operatorname{Re}b_s(\zeta,s\zeta)$.
Since $b_s$ is linear in its first and antilinear in its second argument, we have
\[
b_s(\zeta,s\zeta)=\overline s\,b_s(\zeta,\zeta)=s|s|^2\|\zeta\|^2+\overline s\,\|\nabla\zeta\|^2+\ii\kappa\beta\,\overline s\,\|\zeta\|_\varGamma^2,
\]
where $\kappa\in\{\pm1\}$.
For $s=\sigma+\ii\tau$ we have $\operatorname{Re}s=\operatorname{Re}\overline s=\sigma$ and $\operatorname{Re}(\ii\overline s)=\tau$.
Therefore
\begin{equation}\label{eq:laplace-identity}
\operatorname{Re}\,b_s(\zeta,s\zeta)=\sigma N_s(\zeta)+\kappa\beta\tau\|\zeta\|_\varGamma^2\ge\sigma N_s(\zeta)-\beta|\tau|\,\|\zeta\|_\varGamma^2 .
\end{equation}
The first term is coercive; the boundary term has no sign and grows with $|\tau|$.
We now show that it is absorbed by one half of the first term:
\begin{equation}\label{eq:absorb}
\beta|\tau|\,\|\zeta\|_\varGamma^2\le\frac\sigma2\,N_s(\zeta).
\end{equation}
This is trivial for $\beta=0$, so let $\beta>0$. By \eqref{eq:C1_and_sigma0}, $\sigma^2\ge\sigma_0^2=4\max\{1,\beta^2\}C_1$, that is,
\begin{equation}\label{eq:sigma-large}
4C_1\le\sigma^2\qquad\text{and}\qquad4C_1\beta^2\le\sigma^2 .
\end{equation}
We apply (i) with a parameter $\lambda$ adapted to the size of $\beta|\tau|$ relative to $\sigma$; in both cases $\beta|\tau|\lambda\le\sigma/2$ and $\beta|\tau|C_1\lambda^{-1}\le\sigma|s|^2/2$.
\begin{itemize}[leftmargin=*]
\item If $\beta|\tau|\ge\sigma/2$, take $\lambda=\sigma/(2\beta|\tau|)\in(0,1]$.
Then $\beta|\tau|\lambda=\sigma/2$ and, by the second inequality in \eqref{eq:sigma-large} and $\tau^2\le|s|^2$,
\[
\beta|\tau|\,C_1\lambda^{-1}=\frac{2C_1\beta^2\tau^2}{\sigma}\le\frac{\sigma\tau^2}{2}\le\frac{\sigma|s|^2}{2}.
\]
\item If $\beta|\tau|<\sigma/2$, take $\lambda=1$.
Then $\beta|\tau|\lambda<\sigma/2$ and, by the first inequality in \eqref{eq:sigma-large}, $C_1\le\sigma^2/4\le|s|^2$, so that $\beta|\tau|\,C_1<\sigma C_1/2\le\sigma|s|^2/2$.
\end{itemize}
In both cases, (i) yields
\[
\beta|\tau|\,\|\zeta\|_\varGamma^2\le\beta|\tau|\lambda\,\|\nabla\zeta\|^2+\beta|\tau|\,C_1\lambda^{-1}\|\zeta\|^2\le\frac\sigma2\bigl(\|\nabla\zeta\|^2+|s|^2\|\zeta\|^2\bigr)=\frac\sigma2N_s(\zeta),
\]
which is \eqref{eq:absorb}.
Inserting \eqref{eq:absorb} into \eqref{eq:laplace-identity} gives $\operatorname{Re}b_s(\zeta,s\zeta)\ge\frac\sigma2N_s(\zeta)$.
Finally, $|s|\ge2$ gives $N_s(\zeta)\ge4\|\zeta\|^2+\|\nabla\zeta\|^2\ge\|\zeta\|^2_{H^1}$.
\end{proof}

We now solve the transformed problem and estimate its solution.
\begin{lemma}
\label{lem:laplace}
Let $\operatorname{Re}s=\sigma\ge\sigma_0$, $\hat F\in L^2(\varOmega_B)$ and $\hat q\in L^2(\varGamma)$.
There is a unique $\hat\zeta\in V_B$ with
\begin{equation}\label{eq:laplace-weak}
b_s(\hat\zeta,\phi)=\ell(\phi) \qquad\forall\phi\in V_B,
\qquad \ell(\phi)\coloneqq(\hat F,\phi)+\int_\varGamma\hat q\,\overline\phi\,ds,
\end{equation}
and
\begin{equation}\label{eq:laplace-bound}
N_s(\hat\zeta)^{1/2}\le\frac2\sigma\Bigl(\|\hat F\|+C_{\ast}^{1/2}|s|^{1/2}\|\hat q\|_\varGamma\Bigr).
\end{equation}
Moreover, if $s\mapsto\hat F(s)\in L^2(\varOmega_B)$ and $s\mapsto\hat q(s)\in L^2(\varGamma)$ are holomorphic on $\{\operatorname{Re}s>\sigma_0\}$, so is $s\mapsto\hat\zeta(s)\in V_B$.
\end{lemma}

\begin{proof}
We follow the proof of \cite[Thm.~3.1]{BaoGaoLi2018}.
Fix $s$ with $\operatorname{Re}s=\sigma\ge\sigma_0$.
By \eqref{ineq:trace},
\[
|\ell(\phi)|
\le(\|\hat F\|+C_{\ast}^{1/2}\|\hat q\|_\varGamma)
\|\phi\|_{H^1},
\]
so $\ell\in V_B^{\prime}$ (antilinear).
To establish coercivity, we use the rescaling argument in
\cite[Eq.~(3.2)]{BaoGaoLi2018}.
Since $s\ne0$, \eqref{eq:laplace-weak} is equivalent to
\[
\mathfrak b(\zeta,\phi)\coloneqq b_s(\zeta,s\phi)
=\overline s\,\ell(\phi)
\qquad \forall\phi\in V_B,
\]
where the right-hand side is again bounded and antilinear.
By Lemma~\ref{lem:coercive}(ii) and \eqref{eq:a-bound}, we see that
\[
\operatorname{Re}\mathfrak b(\zeta,\zeta)
\ge\frac\sigma2\|\zeta\|_{H^1}^2,
\qquad\qquad
\qquad\qquad
|\mathfrak b(\zeta,\phi)|
\le |s|(|s|^2+1+\beta C_{\ast})
\|\zeta\|_{H^1}\|\phi\|_{H^1}.
\]
Thus, the complex Lax--Milgram lemma
\cite[p.~376]{DautrayLionsv21998} yields a unique
solution $\hat\zeta\in V_B$.

Now, let us prove \eqref{eq:laplace-bound}.
Taking $\phi=s\hat\zeta$ in \eqref{eq:laplace-weak} gives
$b_s(\hat\zeta,s\hat\zeta)=\overline s\,\ell(\hat\zeta)$.
By Lemma~\ref{lem:coercive}(ii) and the Cauchy--Schwarz inequality,
\begin{equation}\label{eq:laplace-bound-prelim}
\frac\sigma2N_s(\hat\zeta)
\le\operatorname{Re}\bigl(\overline s\,\ell(\hat\zeta)\bigr)
\le|s|\,\|\hat F\|\,\|\hat\zeta\|
+|s|\,\|\hat q\|_\varGamma\|\hat\zeta\|_\varGamma.
\end{equation}
Since $|s|\ge2$, \eqref{eq:sesquilinear_b_s_and_N_s} and \eqref{ineq:trace}
give
\[
\|\hat\zeta\|_{H^1}, \  |s|\,\|\hat\zeta\| \stackrel{\eqref{eq:sesquilinear_b_s_and_N_s}}{\leq} N_s(\hat\zeta)^{1/2},
\qquad
|s|^2\|\hat\zeta\|_\varGamma^2
\stackrel{\eqref{ineq:trace}}{\leq} C_{\ast}|s|\, (|s| \|\hat\zeta\| )\, \|\hat\zeta\|_{H^1}
\le C_{\ast}|s|N_s(\hat\zeta).
\]
Consequently, \eqref{eq:laplace-bound-prelim} yields
\[
\frac\sigma2N_s(\hat\zeta)
\le
\bigl(\|\hat F\|+C_{\ast}^{1/2}|s|^{1/2}
\|\hat q\|_\varGamma\bigr)N_s(\hat\zeta)^{1/2}.
\]
Dividing by $\frac\sigma2N_s(\hat\zeta)^{1/2}$ when
$N_s(\hat\zeta)>0$ gives \eqref{eq:laplace-bound};
the estimate is immediate otherwise.

Finally, to establish holomorphy, we use the fact that the set
of invertible operators is open and the inversion map is
holomorphic on this set; see, e.g.,
\cite[bottom of p.~365]{Kato1995}.
Let $V_B'$ be the antidual of $V_B$, and define $\mathfrak B(s)\in\mathcal L(V_B,V_B')$ by $\langle\mathfrak B(s)\zeta,\phi\rangle\coloneqq b_s(\zeta,\phi)$.
Since $b_s$ is a polynomial in $s$ with coefficients in $\mathcal L(V_B,V_B')$, the map $s\mapsto\mathfrak B(s)$ is entire.
By the first part, $\mathfrak B(s)$ is invertible for $\operatorname{Re}s\ge\sigma_0$.
The set of invertible operators is open and inversion is holomorphic on it.
Hence $s\mapsto\mathfrak B(s)^{-1}$ is holomorphic on $\{\operatorname{Re}s>\sigma_0\}$.
If $\hat F$ and $\hat q$ are holomorphic, so is $s\mapsto\ell(s)\in V_B'$, and therefore $\hat\zeta(s)=\mathfrak B(s)^{-1}\ell(s)$ is holomorphic on $\{\operatorname{Re}s>\sigma_0\}$.
\end{proof}

\subsection{Proof of Theorem~\ref{thm:wp}}\label{app:proof-wp}

\begin{proof}[Proof of Theorem~\ref{thm:wp}]
We adapt the argument of \cite[Thm.~3.2]{BaoGaoLi2018}, 
using \ref{it:L2} in place of \cite[Lem.~2.1]{BaoGaoLi2018}.
Our strategy is as follows.
We extend the data to $(0,\infty)$, solve the transformed problem for $\operatorname{Re}s>\sigma_0$,
and invert the Laplace transform; this produces a function $\zeta^{\ast}$ on $(0,\infty)$, 
and \ref{it:L1} gives a weighted estimate for it.
We then show that $\zeta^\ast|_I$ is an energy solution, establish causality via the weighted estimate, and prove uniqueness by a time cut-off argument.
Finally, the weighted estimate yields the stability bound~(b).
Throughout the proof, $L^2_\sigma$ denotes the weighted space of Appendix~\ref{app:laplace}, with $X=L^2(\varOmega_B)$, $L^2(\varOmega_B)^2$, $V_B$, $L^2(\varGamma)$ or $\mathbb C$, as appropriate.

Let $F\in L^2(0,T;L^2(\varOmega_B))$ and $q\in\mathcal Q$ (see~\eqref{eq:Q-space}) be given.
Since the Laplace transform involves all $t>0$, we first extend the data beyond $T$.
We extend $F$ by zero, and $q$ by
\begin{equation}\label{eq:q-extension}
q(t)\coloneqq e^{-(t-T)}q(T),\qquad t>T,
\end{equation}
where $q(T)\in L^2(\varGamma)$ is defined because $H^1(0,T;L^2(\varGamma))\subset C([0,T];L^2(\varGamma))$; a zero extension of $q$ would create a jump at $t=T$ and destroy \eqref{eq:dtq-hat} below.
The extended $q$ is continuous at $t=T$; hence $q\in H^1_{\mathrm{loc}}([0,\infty);L^2(\varGamma))$, and $q(0)=0$ because $q \in \mathcal{Q}$.
%
Since $F\in L^2_0$ and $q,\partial_tq$ decay exponentially for $t>T$,
it follows from \ref{it:W1} that
\begin{equation}\label{eq:L2sigma_regularity_for_all_sigma}
F,\ q,\ \partial_tq\in L^2_\sigma
\qquad\text{for every }\sigma\ge0.
\end{equation}
Consequently, $\hat F$ and $\hat q$ are holomorphic on $\{\operatorname{Re}s>0\}$, and \ref{it:L3}(a) gives
\begin{equation}\label{eq:dtq-hat}
\widehat{\partial_tq}(s)=s\,\hat q(s),\qquad\operatorname{Re}s>0 .
\end{equation}

We next solve the transformed problem. For $\operatorname{Re}s>\sigma_0$, Lemma~\ref{lem:laplace} with data $(\hat F(s),\hat q(s))$ gives a unique $\hat\zeta(s)\in V_B$ with
\begin{equation}\label{eq:zeta-hat-problem}
b_s(\hat\zeta(s),\phi)=(\hat F(s),\phi)+\int_\varGamma\hat q(s)\,\overline\phi\,ds\qquad\forall\phi\in V_B,
\end{equation}
and $s\mapsto\hat\zeta(s)\in V_B$ is holomorphic on $\{\operatorname{Re}s>\sigma_0\}$.

We now integrate the resolvent estimate \eqref{eq:laplace-bound} along a vertical line.
Fix $\sigma>\sigma_0$ and write $s=\sigma+\ii\tau$.
Taking the norm of $L^2(\RR;d\tau)$ on both sides of \eqref{eq:laplace-bound} and applying Minkowski's inequality, we obtain
\[
\Bigl(\int_{\RR}N_s(\hat\zeta(s))\,d\tau\Bigr)^{1/2}
\le
\frac2\sigma\Bigl[\Bigl( \underbrace{\int_{\RR}\|\hat F(s)\|^2d\tau}_{J_1} \Bigr)^{1/2}
+C_{\ast}^{1/2}\Bigl( \underbrace{\int_{\RR}|s|\,\|\hat q(s)\|^2_\varGamma\,d\tau}_{J_2}\Bigr)^{1/2}\Bigr].
\]
By \ref{it:L1}, we have $J_1 = 2\pi\|F\|^2_{L^2_\sigma}$.
Meanwhile, in $J_2$, we write $|s|\,\|\hat q\|^2_\varGamma=\|\hat q\|_\varGamma\,\|s\hat q\|_\varGamma=\|\hat q\|_\varGamma\,\|\widehat{\partial_tq}\|_\varGamma$ by \eqref{eq:dtq-hat}.
Hence, the Cauchy--Schwarz inequality in $\tau$ and \ref{it:L1}, applied to $q$ and to $\partial_tq$, give
\[
J_2
\le\Bigl(\int_{\RR}\|\hat q(s)\|^2_\varGamma\,d\tau\Bigr)^{1/2}
\Bigl(\int_{\RR}\|\widehat{\partial_tq}(s)\|^2_\varGamma\,d\tau\Bigr)^{1/2}=2\pi\,\|q\|_{L^2_\sigma}\|\partial_tq\|_{L^2_\sigma}.
\]
Hence, for every $\sigma>\sigma_0$,
\begin{equation}\label{eq:planch-bound}
\Bigl(\int_{\RR}N_s(\hat\zeta(s))\,d\tau\Bigr)^{1/2}
\le\frac{2\sqrt{2\pi}}{\sigma}\Bigl[ \underbrace{\|F\|_{L^2_\sigma}+C_{\ast}^{1/2}\bigl(\|q\|_{L^2_\sigma}\|\partial_tq\|_{L^2_\sigma}\bigr)^{1/2}}_{\Xi_{\sigma}} \Bigr]\le M,
\end{equation}
where $M<\infty$ denotes the value of the middle expression at $\sigma=\sigma_0$ (i.e., $M=2\sqrt{2\pi}\,\sigma_0^{-1}\,\Xi_{\sigma_0}$); the second inequality holds because $1/\sigma$ and, by \ref{it:W1}, the weighted norms are nonincreasing in $\sigma$.

To invert the Laplace transform, we show that $\hat\zeta$ is the transform of a function on $(0,\infty)$.
For $\operatorname{Re}s>\sigma_0$ we have $|s|\ge2$ by Lemma~\ref{lem:coercive}(ii); hence $\|\hat\zeta(s)\|_{H^1}^2\le N_s(\hat\zeta(s))$ and $\|s\hat\zeta(s)\|^2\le N_s(\hat\zeta(s))$.
Thus the $V_B$-valued function $\hat\zeta$ and the $L^2(\varOmega_B)$-valued function $s\hat\zeta$ are holomorphic on $\{\operatorname{Re}s>\sigma_0\}$, and, by \eqref{eq:planch-bound}, the integrals of their squared norms along every vertical line $\{\operatorname{Re}s=\sigma\}$, $\sigma>\sigma_0$, are bounded by $M^2$. By \ref{it:L2}, there are
\begin{equation}\label{eq:zeta_star_and_w_in_L2}
\zeta^{\ast}\in L^2_{\sigma_0}(V_B)\quad\text{and}\quad w\in L^2_{\sigma_0}(L^2(\varOmega_B))\qquad\text{with}\qquad\widehat{\zeta^{\ast}}=\hat\zeta\quad\text{and}\quad\hat w=s\hat\zeta\quad\text{on }\{\operatorname{Re}s>\sigma_0\}.
\end{equation}

We next identify $w$ as the time derivative of $\zeta^{\ast}$. Since $\sigma_0>0$, \ref{it:L3}(b) shows that $W(t)\coloneqq\int_0^tw(r)\,dr$ satisfies $\hat W=\hat w/s=\hat\zeta$ on $\{\operatorname{Re}s>\sigma_0\}$.
By \ref{it:L4}, applied to the embedding $V_B\hookrightarrow L^2(\varOmega_B)$, the transform of $\zeta^{\ast}$ is the same whether $\zeta^{\ast}$ is regarded as a $V_B$-valued or as an $L^2(\varOmega_B)$-valued function.
Hence \ref{it:L1} gives $\zeta^{\ast}=W$ a.e., 
and we use the continuous representative $W$.
Therefore
\begin{equation}\label{eq:zeta-star}
\zeta^{\ast}\in H^1_{\mathrm{loc}}([0,\infty);L^2(\varOmega_B)),
\qquad\qquad\zeta^{\ast}(0)=0,
\qquad\qquad\partial_t\zeta^{\ast}=w .
\end{equation}

Plancherel's identity now turns \eqref{eq:planch-bound} into a weighted estimate for $\zeta^{\ast}$ in the time domain.
By \eqref{eq:zeta-star}, we have $\widehat{\partial_t\zeta^{\ast}}=\hat w=s\hat\zeta$.
Moreover, using \ref{it:L4}, applied to $\nabla:V_B\to L^2(\varOmega_B)^2$, we also have $\widehat{\nabla\zeta^{\ast}}=\nabla\hat\zeta$.
Therefore, using the definition of $N_s$ in
\eqref{eq:sesquilinear_b_s_and_N_s}, together with \ref{it:L1}
and \eqref{eq:planch-bound}, we obtain
\begin{equation}\label{eq:weighted}
\bigl(\|\partial_t\zeta^{\ast}\|^2_{L^2_\sigma}
+\|\nabla\zeta^{\ast}\|^2_{L^2_\sigma}\bigr)^{1/2}
\leqslant\frac2\sigma \ \Xi_{\sigma},
\qquad
\text{for every $\sigma>\sigma_0$.}
\end{equation}
%
As $\sigma\downarrow\sigma_0$, $e^{-2\sigma t}\uparrow e^{-2\sigma_0t}$;
hence, by monotone convergence, the weighted norms in
\eqref{eq:weighted} converge to finite limits at $\sigma_0$,
with finiteness following from
\eqref{eq:L2sigma_regularity_for_all_sigma} and
\eqref{eq:zeta_star_and_w_in_L2}.
Thus, \eqref{eq:weighted} in fact holds for every $\sigma\geq\sigma_0$.

We now show that the restriction of $\zeta^{\ast}$ to $\interval$ is an energy solution, which proves existence.
By \eqref{eq:zeta-star} and $\zeta^{\ast}\in L^2_{\sigma_0}(V_B)$, this restriction belongs to $H^1(0,T;L^2(\varOmega_B))\cap L^2(0,T;V_B)$ and vanishes at $t=0$.
It remains to verify \eqref{eq:weak}.
Fix $\phi\in V_B$ and define the scalar functions
\[
y(t)\coloneqq(\zeta^{\ast}(t),\phi),\qquad\alpha(t)\coloneqq a_\kappa(\zeta^{\ast}(t),\phi),\qquad\ell(t)\coloneqq(F(t),\phi)+\int_\varGamma q(t)\,\overline\phi\,ds,\qquad t>0 .
\]
By \eqref{eq:a-bound} and \eqref{ineq:trace}, we see that $y,\alpha\in L^2_{\sigma_0}$ and $\ell\in L^2_0$.
In addition, by \eqref{eq:zeta-star}, $y\in H^1_{\mathrm{loc}}([0,\infty))$, $y(0)=0$ and $y'=(w,\phi)\in L^2_{\sigma_0}$.
By \ref{it:L4}, applied to the bounded linear functionals $\zeta\mapsto(\zeta,\phi)$ and $\zeta\mapsto a_\kappa(\zeta,\phi)$ on $V_B$ and $(F,q)\mapsto(F,\phi)+\int_\varGamma q\,\overline\phi\,ds$ on $L^2(\varOmega_B)\times L^2(\varGamma)$,
\[
\hat y=(\hat\zeta,\phi),\qquad\hat\alpha=a_\kappa(\hat\zeta,\phi),\qquad\hat\ell=(\hat F,\phi)+\int_\varGamma\hat q\,\overline\phi\,ds\qquad\text{on }\{\operatorname{Re}s>\sigma_0\}.
\]
In view of \eqref{eq:sesquilinear_b_s_and_N_s}, the left-hand side of \eqref{eq:zeta-hat-problem} is $b_s(\hat\zeta,\phi)=s^2\hat y+\hat\alpha$, and $s\hat y=\widehat{y'}$ by \ref{it:L3}(a). Hence \eqref{eq:zeta-hat-problem} reads
\[
s\,\widehat{y'}=\hat\ell-\hat\alpha\qquad\text{on }\{\operatorname{Re}s>\sigma_0\}.
\]
By \ref{it:L3}(b), applied to $\ell-\alpha\in L^2_{\sigma_0}$ with $\sigma_1=\sigma_0>0$, the function $(\hat\ell-\hat\alpha)/s$ is the transform of $\int_0^t(\ell-\alpha)\,dr$; so \ref{it:L1} yields
\begin{equation}\label{eq:y-prime}
y'(t)=\int_0^t\bigl(\ell(r)-\alpha(r)\bigr)\,dr\qquad\text{for a.e. }t>0 .
\end{equation}
Thus, after modification on a null set, 
\begin{equation}\label{eq:y_prime_y_double_primes}
y'\in H^1_{\mathrm{loc}}([0,\infty)),
\qquad\qquad y'(0)=0,
\qquad\qquad
\text{and}
\qquad\qquad
y''=\ell-\alpha \quad \text{a.e.}
\end{equation}
%
%
This is \eqref{eq:robin-wave} tested with $\phi$, together with the initial condition for $\partial_t\zeta^{\ast}$.
To obtain \eqref{eq:weak}, let $\theta\in W^{1,\infty}(\interval)$ with $\theta(T)=0$.
Integration by parts, with the boundary terms vanishing since $y'(0)=0$ and $\theta(T)=0$, gives
\[
\int_0^T\bigl[-y'\theta'+\alpha\theta\bigr]dt=-\bigl[y'\theta\bigr]_0^T+\int_0^T(y''+\alpha)\theta\,dt=\int_0^T\ell\,\theta\,dt .
\]
From \eqref{eq:y_prime_y_double_primes}, and since $F$ and $q$ coincide on $\interval$ with the given data, this is \eqref{eq:weak}.
Hence $\zeta^{\ast}|_{\interval}$ is an energy solution.

We next prove that $\zeta^{\ast}$ is causal, by letting $\sigma\to\infty$ in \eqref{eq:weighted}.
Suppose that $F=0$ and $q=0$ on ${{I}}_{1}$ for some $t_1\in(0,T]$; we show that $\zeta^{\ast}=0$ on ${{I}}_{1}$.
The extended functions $F$, $q$ and $\partial_tq$ vanish a.e. on ${{I}}_{1}$, so \ref{it:W3} gives 
\[
\|F\|_{L^2_\sigma}\le e^{-\sigma t_1}\|F\|_{L^2_0},
\quad\qquad\|q\|_{L^2_\sigma}\le e^{-\sigma t_1}\|q\|_{L^2_0},
\quad\qquad\|\partial_tq\|_{L^2_\sigma}\le e^{-\sigma t_1}\|\partial_tq\|_{L^2_0},
\qquad \text{for } \sigma\ge0.
\]
Let $0<t'<t_1$. Since $e^{-2\sigma t}\ge e^{-2\sigma t'}$ on $(0,t')$, \eqref{eq:weighted} gives, for every $\sigma\ge\sigma_0$ (using the notation in \eqref{eq:planch-bound}),
\[
\int_0^{t'}\|\partial_t\zeta^{\ast}(t)\|^2\,dt\le e^{2\sigma t'}\|\partial_t\zeta^{\ast}\|^2_{L^2_\sigma}\le \mathcal{M}(\sigma),
\qquad\quad \mathcal{M}(\sigma) \coloneqq \frac{4\, \Xi_{0}^2}{\sigma^2}\,e^{-2\sigma(t_1-t')}.
\]
As $\sigma\to\infty$, $\mathcal{M}(\sigma)\to0$, and hence
$\partial_t\zeta^{\ast}=0$ a.e. on $(0,t')$.
Since $\zeta^{\ast}(0)=0$ and $t'<t_1$ is arbitrary,
$\zeta^{\ast}=0$ on ${{I}}_{1}$.

We now turn to uniqueness.
By Remark~\ref{rem:energy}(iii), it suffices to prove that every energy solution $\zeta$ with $F=0$ and $q=0$ is identically zero.
We do so by adapting the cut-off and Laplace-transform argument of \cite[Sec.~8]{HalpernRauch2014} to the present setting.
We fix $\eta\in(0,T/2)$ and $\chi\in C^\infty(\RR)$ with $0\le\chi\le1$, $\chi=1$ on $(-\infty,T-2\eta]$ and $\chi=0$ on $[T-\eta,\infty)$; thus $\chi'$ and $\chi''$ vanish outside $[T-2\eta,T-\eta]$.
Put
\begin{equation}\label{eq:zeta_chi_F_chi}
\zeta_\chi\coloneqq\chi\zeta,\qquad F_\chi\coloneqq2\chi'\partial_t\zeta+\chi''\zeta\qquad\text{on }\interval,
\end{equation}
both extended by zero for $t>T$.
Then
\begin{itemize}
\item $F_\chi\in L^2(0,T;L^2(\varOmega_B))$ vanishes outside $[T-2\eta,T-\eta]$, and
\item $\zeta_\chi\in H^1(0,\infty;L^2(\varOmega_B))\cap L^2(0,\infty;V_B)$ vanishes for $t\ge T-\eta$, with $\zeta_\chi(0)=0$ and $\partial_t\zeta_\chi=\chi'\zeta+\chi\partial_t\zeta$.
\end{itemize}
Since $\partial_t^2(\chi\zeta)=\chi\partial_t^2\zeta+2\chi'\partial_t\zeta+\chi''\zeta$, we expect $\zeta_\chi$ to solve \eqref{eq:robin-wave} with source $F_\chi$ on $(0,\infty)$.
We verify this in the weak sense:
\begin{equation}\label{eq:cutoff-weak}
\operatorname{LHS}
\coloneqq
\int_0^\infty\Bigl[-(\partial_t\zeta_\chi,\phi)\theta'+a_\kappa(\zeta_\chi,\phi)\theta\Bigr]dt
=\int_0^\infty(F_\chi,\phi)\,\theta\,dt
\qquad\forall\phi\in V_B,\ \theta\in W^{1,\infty}(0,\infty).
\end{equation}
Both integrands vanish for $t>T-\eta$.
Meanwhile, $(\chi\theta)|_{\interval}\in
\{\tilde{v}\in W^{1,\infty}(\interval):\tilde{v}(T)=0\}$,
so it is admissible in \eqref{eq:weak}.
Using $(\chi\theta)'=\chi'\theta+\chi\theta'$, the vanishing data,
and the fact that $\zeta_\chi = \chi\zeta$ and $\partial_t\zeta_\chi=\chi'\zeta+\chi\partial_t\zeta$,
we obtain
\[
\begin{aligned}
\operatorname{LHS}
&=\int_0^T\Bigl[-(\chi'\zeta+\chi\partial_t\zeta,\phi)\theta'
+a_\kappa(\chi\zeta,\phi)\theta\Bigr]dt
= - \int_0^T (\chi'\zeta,\phi)\theta' dt
+ \int_0^T (\chi'\partial_t\zeta,\phi)\theta dt
\eqqcolon \operatorname{RHS}_1 + \operatorname{RHS}_2.
\end{aligned}
\]

The function $t\mapsto(\chi'\zeta,\phi)$ belongs to $H^1(\interval)$ and vanishes near $t=0$ and near $t=T$, because $\chi'$ does.
Integrating $\operatorname{RHS}_1$ by parts therefore produces no boundary terms and gives $\int_0^T(\chi''\zeta+\chi'\partial_t\zeta,\phi)\theta\,dt$.
Adding $\operatorname{RHS}_2$ yields $\int_0^T(\chi''\zeta+2\chi'\partial_t\zeta,\phi)\theta\,dt$, which, by \eqref{eq:zeta_chi_F_chi}, coincides with the right-hand side of \eqref{eq:cutoff-weak}.
Since \eqref{eq:weak} holds for complex-valued test functions (Remark~\ref{rem:energy}(ii)), so does \eqref{eq:cutoff-weak}.

To complete the proof of uniqueness, we take the Laplace transform of \eqref{eq:cutoff-weak} (see~\eqref{eq:definition_Laplace_transform}).
For $\operatorname{Re}s>0$, the function $\theta(t)\coloneqq e^{-st}$ belongs to $W^{1,\infty}(0,\infty)$ and satisfies $\theta'=-s\theta$.
With this choice, \ref{it:L4} and $\widehat{\partial_t\zeta_\chi}=s\hat\zeta_\chi$ (by \ref{it:L3}(a), since $\zeta_\chi(0)=0$) turn \eqref{eq:cutoff-weak} into
\[
s^2(\hat\zeta_\chi(s),\phi)+a_\kappa(\hat\zeta_\chi(s),\phi)=(\hat F_\chi(s),\phi),
\qquad\text{that is,}\qquad
b_s(\hat\zeta_\chi(s),\phi)=(\hat F_\chi(s),\phi)\qquad\forall\phi\in V_B .
\]
On the other hand, the data $F_\chi|_{\interval}\in L^2(0,T;L^2(\varOmega_B))$, whose extension by zero is $F_\chi$, and $0\in\mathcal Q$ are admissible in the construction above; let $\zeta_\chi^{\ast}$ be the function obtained from these data in the same way as $\zeta^{\ast}$ was obtained from $(F,q)$.
By construction, $\widehat{\zeta_\chi^{\ast}}(s)$ solves the same problem for $\operatorname{Re}s>\sigma_0$.
By the uniqueness in Lemma~\ref{lem:laplace}, $\hat\zeta_\chi=\widehat{\zeta_\chi^{\ast}}$ on $\{\operatorname{Re}s>\sigma_0\}$, and \ref{it:L1} gives $\zeta_\chi=\zeta_\chi^{\ast}$.
Since $F_\chi=0$ on $(0,T-2\eta)$, the causality property proved above, applied with $t_1=T-2\eta$, gives $\zeta_\chi^{\ast}=0$ on $(0,T-2\eta)$. As $\chi=1$ there, $\zeta=\zeta_\chi=0$ on $(0,T-2\eta)$.
Because $\eta\in(0,T/2)$ is arbitrary, we conclude that $\zeta=0$ on $\interval$.

We can now prove (a) and (c).
By the existence and uniqueness results above, \eqref{eq:robin-wave} has exactly one energy solution, namely $\zeta=\zeta^{\ast}|_{\interval}$; this proves~(a). If $F=0$ and $q=0$ on ${{I}}_{1}$, the causality of $\zeta^{\ast}$ gives $\zeta=\zeta^{\ast}=0$ on ${{I}}_{1}$; this proves~(c).

It remains to prove~(b); we remove the weight from \eqref{eq:weighted}, bound the contribution of the extension \eqref{eq:q-extension}, and pass to the norm $\|\cdot\|_{\mathcal Y}$.
In the rest of the proof, unweighted norms without subscript are those of $L^2(0,T;L^2(\varOmega_B))$.

Since $e^{-2\sigma_0t}\ge e^{-2\sigma_0T}$ on $(0,T)$ and
$\|F\|_{L^2_{\sigma_0}}\le\|F\|$ by \ref{it:W2},
\eqref{eq:weighted} with $\sigma=\sigma_0$ yields
\begin{equation}\label{eq:unweighted}
e^{-\sigma_0T}
\bigl(\|\partial_t\zeta\|^2+\|\nabla\zeta\|^2\bigr)^{1/2}
\le
\frac{2}{\sigma_0}
\Bigl[\|F\|+C_{\ast}^{1/2}Q\Bigr],
\qquad
Q\coloneqq
\bigl(\|q\|_{L^2_{\sigma_0}}
\|\partial_tq\|_{L^2_{\sigma_0}}\bigr)^{1/2}.
\end{equation}

We next estimate $Q$ in terms of $\|q\|_{\mathcal Q}$ (see~\eqref{eq:Q-norm}).
By \eqref{eq:q-extension}, for $t>T$,
$\partial_tq(t) =- e^{-(t-T)}q(T) = - q(t)$,
and hence
$\|q(t)\|_\varGamma^2
=\|\partial_tq(t)\|_\varGamma^2
=e^{-2(t-T)}\|q(T)\|_\varGamma^2$.
Moreover, the fundamental theorem of calculus and $q(\cdot,0)=0$
give
$q(T)=\int_0^T\partial_tq(t)\,dt$.
Thus, by the Cauchy--Schwarz inequality and since $\sigma_0\ge2$,
we obtain the following estimates:
\[
\begin{aligned}
\int_T^\infty e^{-2\sigma_0t}\|q(t)\|_\varGamma^2\,dt
&=
\|q(T)\|_\varGamma^2
\int_T^\infty e^{-2\sigma_0t-2(t-T)}\,dt\\
&=
e^{-2\sigma_0T}\|q(T)\|_\varGamma^2
\int_0^\infty e^{-2(\sigma_0+1)s}\,ds
\qquad (s=t-T)\\
&=
e^{-2\sigma_0T}\|q(T)\|_\varGamma^2
\left[-\frac{e^{-2(\sigma_0+1)s}}{2\sigma_0+2}\right]_{s=0}^{s=\infty}\\
&=
\frac{e^{-2\sigma_0T}}{2\sigma_0+2}
\left\|\int_0^T\partial_tq(t)\,dt\right\|_\varGamma^2\\
&\le
\frac{Te^{-2\sigma_0T}}{2\sigma_0+2}
\|\partial_tq\|_{L^2(0,T;L^2(\varGamma))}^2\\
&\le
\frac{T}{6}
\|\partial_tq\|_{L^2(0,T;L^2(\varGamma))}^2.
\end{aligned}
\]
Combining this with the contributions from $(0,T)$, we obtain
\[
\begin{aligned}
\|q\|_{L^2_{\sigma_0}}^2
&\le
\|q\|_{L^2(0,T;L^2(\varGamma))}^2
+\frac{T}{6}
\|\partial_tq\|_{L^2(0,T;L^2(\varGamma))}^2,\\
\|\partial_tq\|_{L^2_{\sigma_0}}^2
&\le
\left(1+\frac{T}{6}\right)
\|\partial_tq\|_{L^2(0,T;L^2(\varGamma))}^2.
\end{aligned}
\]
Consequently, $\|q\|_{L^2_{\sigma_0}},\ \|\partial_tq\|_{L^2_{\sigma_0}} \le(1+T)^{1/2}\|q\|_{\mathcal Q}$, and we get
\[
Q\le(1+T)^{1/2}\|q\|_{\mathcal Q}.
\]

Finally, since $\zeta(\cdot,0)=0$, the Cauchy--Schwarz inequality
yields
\[
\|\zeta\|^2
=
\int_0^T\|\zeta(t)\|_{L^2(\varOmega_B)}^2\,dt
\le
\int_0^T t
\|\partial_t\zeta\|_{L^2(0,t;L^2(\varOmega_B))}^2\,dt
\le
\frac{T^2}{2}\|\partial_t\zeta\|^2.
\]
It follows that
\[
\begin{aligned}
\|\zeta\|_{\mathcal Y}
&\le
\|\partial_t\zeta\|+\|\zeta\|+\|\nabla\zeta\|\\
&\le
(1+T)\bigl(\|\partial_t\zeta\|+\|\nabla\zeta\|\bigr)\\
&\le
\sqrt{2}(1+T)
\bigl(\|\partial_t\zeta\|^2+\|\nabla\zeta\|^2\bigr)^{1/2}\\
&\le
2\sqrt{2}(1+T)\sigma_0^{-1}e^{\sigma_0T}
\Bigl[\|F\|+C_{\ast}^{1/2}(1+T)^{1/2}
\|q\|_{\mathcal Q}\Bigr]\\
&=
C_\beta(T)
\Bigl[\|F\|+C_{\ast}^{1/2}(1+T)^{1/2}
\|q\|_{\mathcal Q}\Bigr],
\end{aligned}
\]
which gives the first inequality in (b).
The second follows from
\[
\|q\|_{\mathcal Q}
\le
\|q\|_{L^2(0,T;L^2(\varGamma))}
+
\|\partial_tq\|_{L^2(0,T;L^2(\varGamma))}
\]
and the definition of $C_\beta^\ast(T)$ in
\eqref{eq:constants_sub_beta}.

Finally, the constants do not depend on $B$ or $\kappa$. The proof uses only Lemmas~\ref{lem:coercive} and~\ref{lem:laplace}, whose constants involve only $C_{\ast}$ and $\sigma_0$; and $C_{\ast}$ is the constant of \eqref{ineq:trace} on the fixed domain $\varOmega$, which applies on $V_B$ by the zero-extension argument of Section~\ref{subsec:notation}.
\end{proof}

\subsection{Regularity in time}\label{app:time}

Regularity in time is obtained by differentiating the data: if the data are differentiated in time, so is the solution.
The following lemma makes this precise for one derivative; Theorem~\ref{thm:time} follows by induction.

\begin{lemma}
\label{lem:diff}
Let $F\in H^1(0,T;L^2(\varOmega_B))$ with $F(\cdot,0)=0$, and $q\in H^2(0,T;L^2(\varGamma))$ with $q(\cdot,0)=\partial_tq(\cdot,0)=0$. Let $\zeta$ and $\zeta_1$ be the energy solutions of \eqref{eq:robin-wave} with data $(F,q)$ and $(\partial_tF,\partial_tq)$, respectively (Theorem~\ref{thm:wp}). Then $\partial_t\zeta=\zeta_1$, $\zeta\in H^1(0,T;V_B)\subset C([0,T];V_B)$, $\partial_t\zeta\in H^1(0,T;L^2(\varOmega_B))\subset C([0,T];L^2(\varOmega_B))$, and
\[
\|\zeta\|_{L^\infty(0,T;V_B)}+\|\partial_t\zeta\|_{L^\infty(0,T;L^2(\varOmega_B))}\le\sqrt T\,\|\zeta_1\|_{\mathcal Y}.
\]
\end{lemma}

\begin{proof}
The argument is similar to that of \cite[Lem.~4.1 and the proof of Thm.~2.3]{GerkenGrutzner2019}: the time integral of the solution with differentiated data solves the problem with the original data, and uniqueness identifies it with $\zeta$.
Since here the coefficients do not depend on time, we verify the weak formulation directly, by moving the time integration onto the test function, and we use the uniqueness of Theorem~\ref{thm:wp}(a).

The data $(\partial_tF,\partial_tq)$ belong to $L^2(0,T;L^2(\varOmega_B))\times\mathcal Q$, because $\partial_tq\in H^1(0,T;L^2(\varGamma))$ and $\partial_tq(\cdot,0)=0$; so $\zeta_1$ exists by Theorem~\ref{thm:wp}. Put $Z(t)\coloneqq\int_0^t\zeta_1\,dr$.
Since $\zeta_1\in L^2(0,T;V_B)\cap H^1(0,T;L^2(\varOmega_B))$ and $\zeta_1(\cdot,0)=0$,
\[
Z\in H^1(0,T;V_B),\qquad\partial_tZ=\zeta_1\in H^1(0,T;L^2(\varOmega_B)),\qquad Z(0)=0;
\]
in particular $Z$ belongs to the class of Definition~\ref{def:energy}.

We show that $Z$ satisfies \eqref{eq:weak} with data $(F,q)$. Let $\phi\in V_B$ and $\theta\in W^{1,\infty}(\interval)$ with $\theta(T)=0$, and put $\Theta(t)\coloneqq\int_t^T\theta\,dr$.
Then $\Theta\in W^{1,\infty}(\interval)$, $\Theta(T)=0$ and $\Theta'=-\theta$, so $\Theta$ is admissible in \eqref{eq:weak} for $\zeta_1$:
\begin{equation}\label{eq:Theta-test}
\int_0^T\Bigl[-(\partial_t\zeta_1,\phi)\Theta'+a_\kappa(\zeta_1,\phi)\Theta\Bigr]dt=\int_0^T\Bigl[(\partial_tF,\phi)+\int_\varGamma\partial_tq\,\overline\phi\,ds\Bigr]\Theta\,dt .
\end{equation}
We integrate each term by parts in $t$.
The boundary terms vanish at $t=T$ because $\Theta(T)=0$ or $\theta(T)=0$, and at $t=0$ because $\zeta_1(\cdot,0)=0$, $Z(0)=0$, $F(\cdot,0)=0$ and $q(\cdot,0)=0$:
\begin{align*}
-\int_0^T(\partial_t\zeta_1,\phi)\Theta'\,dt&=\int_0^T(\partial_t\zeta_1,\phi)\theta\,dt=\bigl[(\zeta_1,\phi)\theta\bigr]_0^T-\int_0^T(\zeta_1,\phi)\theta'\,dt=-\int_0^T(\zeta_1,\phi)\theta'\,dt,\\
\int_0^Ta_\kappa(\zeta_1,\phi)\Theta\,dt&=\bigl[a_\kappa(Z,\phi)\Theta\bigr]_0^T-\int_0^Ta_\kappa(Z,\phi)\Theta'\,dt=\int_0^Ta_\kappa(Z,\phi)\theta\,dt,\\
\int_0^T(\partial_tF,\phi)\Theta\,dt&=\bigl[(F,\phi)\Theta\bigr]_0^T-\int_0^T(F,\phi)\Theta'\,dt=\int_0^T(F,\phi)\theta\,dt,
\end{align*}
and likewise $\int_0^T\int_\varGamma\partial_tq\,\overline\phi\,ds\,\Theta\,dt=\int_0^T\int_\varGamma q\,\overline\phi\,ds\,\theta\,dt$.
Here we used that $t\mapsto a_\kappa(Z(t),\phi)$ is absolutely continuous with derivative $a_\kappa(\zeta_1,\phi)$, because $Z\in H^1(0,T;V_B)$.
Substituting into \eqref{eq:Theta-test} and using $\zeta_1=\partial_tZ$ gives
\[
\int_0^T\Bigl[-(\partial_tZ,\phi)\theta'+a_\kappa(Z,\phi)\theta\Bigr]dt=\int_0^T\Bigl[(F,\phi)+\int_\varGamma q\,\overline\phi\,ds\Bigr]\theta\,dt,
\]
which is \eqref{eq:weak} for $Z$ with data $(F,q)$.
By uniqueness (Theorem~\ref{thm:wp}(a)), $Z=\zeta$.
Hence $\partial_t\zeta=\zeta_1$, and the regularity of $Z$ and $\zeta_1$ gives $\zeta\in H^1(0,T;V_B)\subset C([0,T];V_B)$ and $\partial_t\zeta\in H^1(0,T;L^2(\varOmega_B))\subset C([0,T];L^2(\varOmega_B))$.

Finally, since $\zeta(t)=\int_0^t\zeta_1\,dr$ and $\partial_t\zeta(t)=\zeta_1(t)=\int_0^t\partial_t\zeta_1\,dr$ (recall $\zeta_1(\cdot,0)=0$), the Cauchy--Schwarz inequality gives, for every $t\in[0,T]$,
\[
\|\zeta(t)\|_{H^1}\le\sqrt T\,\|\zeta_1\|_{L^2(0,T;H^1(\varOmega_B))},
\qquad\qquad
\|\partial_t\zeta(t)\|\le\sqrt T\,\|\partial_t\zeta_1\|_{L^2(0,T;L^2(\varOmega_B))},
\]
and the two right-hand norms add up to $\sqrt T\,\|\zeta_1\|_{\mathcal Y}$.
\end{proof}

\begin{proof}[Proof of Theorem~\ref{thm:time}]
We first check that each $\zeta_j$ exists and bound it, and then apply Lemma~\ref{lem:diff} to consecutive pairs $(\zeta_j,\zeta_{j+1})$.

Fix $0\le j\le m$.
The hypotheses give
\[
\partial_t^jF\in L^2(0,T;L^2(\varOmega_B)),
\qquad\qquad
\partial_t^jq\in H^{m+1-j}(0,T;L^2(\varGamma))\subset H^1(0,T;L^2(\varGamma)),
\]
and $\partial_t^jq(\cdot,0)=0$. Hence $\partial_t^jq\in\mathcal Q$, and $\zeta_j$ exists uniquely by Theorem~\ref{thm:wp}.
Moreover, by Theorem~\ref{thm:wp}(b) and $\|\partial_t^jq\|_{\mathcal Q}\le\|\partial_t^jq\|+\|\partial_t^{j+1}q\|$, we obtain
\begin{equation}\label{eq:zeta-j-bound}
\|\zeta_j\|_{\mathcal Y}\le C_\beta(T)\Bigl(\|\partial_t^jF\|+C_{\ast}^{1/2}(1+T)^{1/2}\bigl(\|\partial_t^jq\|+\|\partial_t^{j+1}q\|\bigr)\Bigr)\le C^{\ast}_{\beta}(T)\,\mathcal D_m(F,q),
\end{equation}
where all norms are those of $L^2(0,T;\cdot)$, and the second inequality uses $j\le m$ and the definition of $C^{\ast}_\beta(T)$.

Now, for $0\le j\le m-1$, the data $(\partial_t^jF,\partial_t^jq)$ satisfy the hypotheses of Lemma~\ref{lem:diff}.
Since $\zeta_{j+1}$ is the energy solution with the differentiated data $(\partial_t^{j+1}F,\partial_t^{j+1}q)$, Lemma~\ref{lem:diff} gives $\partial_t\zeta_j=\zeta_{j+1}$; by induction, $\partial_t^j\zeta_0=\zeta_j$, which proves (a).
Lemma~\ref{lem:diff} also gives $\zeta_j\in H^1(0,T;V_B)$ and $\partial_t\zeta_j\in H^1(0,T;L^2(\varOmega_B))\subset C([0,T];L^2(\varOmega_B))$, i.e.\ $\zeta_j\in C^1([0,T];L^2(\varOmega_B))$, together with
\[
\|\zeta_j\|_{L^\infty(0,T;V_B)}+\|\partial_t\zeta_j\|_{L^\infty(0,T;L^2(\varOmega_B))}\le\sqrt T\,\|\zeta_{j+1}\|_{\mathcal Y}\le\sqrt T\,C^{\ast}_{\beta}(T)\,\mathcal D_m(F,q).
\]
For $j=m$, Theorem~\ref{thm:wp} gives $\zeta_m\in H^1(0,T;L^2(\varOmega_B))\cap L^2(0,T;V_B)$, which completes (b).
Summing the last display over $0\le j\le m-1$ and adding \eqref{eq:zeta-j-bound} for $j=m$ gives (c).
\end{proof}

\begin{proof}[Proof of Proposition~\ref{prop:forward}]
Problem \eqref{eq:forward} is \eqref{eq:robin-wave} with $\beta=0$, $F=0$ and $q=g$, so the three parts follow from Theorem~\ref{thm:wp}, Lemma~\ref{lem:diff} and the trace theorem.
Let Assumption~\ref{ass:datam} hold.
For $0\le j\le m+1$, $\partial_t^jg\in H^{m+2-j}(0,T;L^2(\varGamma))\subset H^1(0,T;L^2(\varGamma))$ and $\partial_t^jg(\cdot,0)=0$; hence $\partial_t^jg\in\mathcal Q$.

\begin{itemize}
\item[(a)] Theorem~\ref{thm:wp} with $\beta=0$, $F=0$ and $q=g$ gives the unique energy solution $\phi_B$ of \eqref{eq:forward} and, by part~(c), its causality.
Since $a_\kappa$ has real coefficients, $g$ is real-valued, and the test-function classes are closed under conjugation, $\overline{\phi_B}$ is also an energy solution with the same data.
By uniqueness, $\overline{\phi_B}=\phi_B$.

\item[(b)] For $0\le j\le m+1$, let $\phi_j$ be the energy solution of \eqref{eq:forward} with $\partial_t^jg$ in place of $g$ (Theorem~\ref{thm:wp}).
By Assumption~\ref{ass:datam}, each $\partial_t^jg$, $0\le j\le m$, satisfies the hypotheses of Lemma~\ref{lem:diff} with $\beta=0$.
Hence, $\partial_t\phi_j=\phi_{j+1}$ and $\phi_j\in H^1(0,T;V_B)\subset C([0,T];V_B)$ for $0\le j\le m$.
Iterating this identity gives $\partial_t^j\phi_B=\phi_j$ for $0\le j\le m+1$.
Moreover, $\phi_j(\cdot,0)=0$ for $0\le j\le m$ by Definition~\ref{def:energy}.
Consequently,
\[
\begin{aligned}
&\partial_t^j\phi_B\in L^2(0,T;V_B),
&&\qquad0\le j\le m+1,\\
&\partial_t^j\phi_B\in C([0,T];V_B),
\qquad \partial_t^j\phi_B(\cdot,0)=0,
&&\qquad0\le j\le m.
\end{aligned}
\]

\item[(c)] The trace operator $\operatorname{tr}:V_B\to H^{1/2}(\varGamma)$ is linear, commutes with $\partial_t$, and satisfies $\|\operatorname{tr}\,\zeta\|_{H^{1/2}(\varGamma)}\le\|\zeta\|_{H^1}$ (Section~\ref{subsec:notation}).
Apply (b) with $B=\Bstar$. Then $\partial_t^jf=\operatorname{tr}\,\phi_j\in L^2(0,T;H^{1/2}(\varGamma))$ for $j\le m+1$, i.e.\ $f\in H^{m+1}(0,T;H^{1/2}(\varGamma))$, and $\partial_t^jf(\cdot,0)=\operatorname{tr}\,\phi_j(\cdot,0)=0$ for $j\le m$.
Moreover, $f$ is real valued since $\phi_{\Bstar}$ is.
Finally, Theorem~\ref{thm:wp}(b) for $\phi_j$ ($\beta=0$, $F=0$, $q=\partial_t^jg$) gives
\[
\|\partial_t^jf\|_{L^2(0,T;H^{1/2}(\varGamma))}\le\|\phi_j\|_{L^2(0,T;H^1)}\le\|\phi_j\|_{\mathcal Y}\le C_0(T)\,C_{\ast}^{1/2}(1+T)^{1/2}\|\partial_t^jg\|_{\mathcal Q},
\]
and $\|\partial_t^jg\|_{\mathcal Q}\le\|\partial_t^jg\|+\|\partial_t^{j+1}g\|$, with norms in $L^2(0,T;L^2(\varGamma))$.
The right-hand side involves only $g$, and $C_0(T)$ depends only on $\varOmega$ and $T$; hence the bound is independent of $\Bstar$.
\end{itemize}
\end{proof}

\begin{proof}[Proof of Theorem~\ref{thm:ccbm}]
The CCBM state solves \eqref{eq:robin-wave} with $\kappa=+1$, $F=0$ and $q=g+\ii\beta f$. We first check that $q$ satisfies the hypotheses of Theorems~\ref{thm:wp} and~\ref{thm:time}, and then bound $q$ in terms of $g$ alone.

By Assumption~\ref{ass:datam} and Proposition~\ref{prop:forward}(c), the regularity and initial compatibility conditions for $g$ and $f$ imply that $q\in H^{m+1}(0,T;L^2(\varGamma))$ with $\partial_t^jq(\cdot,0)=0$ for $0\le j\le m$.
Thus, $q\in\mathcal Q$.

Consequently, the hypotheses of Theorem~\ref{thm:wp} (for $m=0$) and of Theorem~\ref{thm:time} (for $m\ge1$), with $\kappa=+1$ and $F=0$, hold for every admissible $B$.
This gives (a) and (b), with $\partial_t^ju_B=\zeta_j$.

Theorems~\ref{thm:wp}(b) and~\ref{thm:time}(c) give the bound with the constant $(1+m\sqrt T)C^{\ast}_{\beta}(T)$ and with $\mathcal D_m(0,q)=\sum_{j=0}^{m+1}\|\partial_t^jq\|$ in place of $\mathcal D_m^{\rm in}$, where $\|\cdot\|$ is the norm of $L^2(0,T;L^2(\varGamma))$.
It remains to eliminate $f$ from $\mathcal D_m(0,q)$.
For $0\le j\le m+1$, Lemma~\ref{lem:trace-friedrichs} and Proposition~\ref{prop:forward}(c) give
\begin{align*}
\|\partial_t^jq\|&\le\|\partial_t^jg\|+\beta\|\partial_t^jf\|\le\|\partial_t^jg\|+\beta C_{\ast}^{1/2}\|\partial_t^jf\|_{L^2(0,T;H^{1/2}(\varGamma))}\\
&\le\|\partial_t^jg\|+\beta C_{\ast}C_0(T)(1+T)^{1/2}\bigl(\|\partial_t^jg\|+\|\partial_t^{j+1}g\|\bigr),
\end{align*}
which involves only $\partial_t^ig$ with $i\le m+2$.
Summing over $j$, and noting that each $\|\partial_t^ig\|$ appears at most twice in the last term, we obtain $\mathcal D_m(0,q)\le C'\mathcal D_m^{\rm in}$ with $C'=1+2\beta C_{\ast}C_0(T)(1+T)^{1/2}$.
None of these constants depends on $B$ or on $\Bstar$.

Lastly, if $g=0$ on ${{I}}_{1}$, then $\phi_{\Bstar}=0$ on ${{I}}_{1}$ by Proposition~\ref{prop:forward}(a), hence $f=0$ there.
Thus $q=0$ on ${{I}}_{1}$, and $u_B=0$ on ${{I}}_{1}$ by Theorem~\ref{thm:wp}(c).
\end{proof}

\subsection{Regularity in space}\label{app:space}

Regularity in space is obtained at each fixed time from elliptic regularity. 
Since the arguments are standard, we only state the elliptic result for the mixed Robin--Dirichlet problem on $\varOmega_B$ and outline how Theorem~\ref{thm:space} follows.

\begin{lemma}
\label{lem:elliptic}
Let $\beta>0$, $\kappa=+1$, let the boundaries $\varGamma$ and $\varSigma$ be of class $C^{1,1}$, write $a=a_{+1}$, and let $G\in L^2(\varOmega_B)$, $h\in H^{1/2}(\varGamma)$. Then the problem: find $\zeta\in V_B$ with
\begin{equation}\label{eq:elliptic-weak-Robin}
a(\zeta,\phi)=(G,\phi)+\int_\varGamma h\,\overline\phi\,ds\qquad\forall\phi\in V_B
\end{equation}
has a unique solution $\zeta=\mathcal R(G,h)$, and $\mathcal R:L^2(\varOmega_B)\times H^{1/2}(\varGamma)\to H^2(\varOmega_B)$ is bounded and linear.
Moreover $-\Delta\zeta=G$ a.e.\ in $\varOmega_B$, $\partial_n\zeta+\ii\beta\zeta=h$ in $H^{1/2}(\varGamma)$, and
\[
\|\zeta\|_{H^2(\varOmega_B)}\le C_B\bigl(\|G\|+\|h\|_{H^{1/2}(\varGamma)}+\|\zeta\|_{H^1}\bigr).
\]
\end{lemma}

\begin{proof}
Well-posedness follows from (complex) Lax--Milgram lemma \cite[Thm.~1, p.~376]{DautrayLionsv21998}; see proof of \corr{Lemma~\ref{lem:stationary}}.
Meanwhile, the $H^2$-regularity is local, and $\varGamma$ and $\varSigma$ are disjoint.
Multiplying $\zeta$ by a smooth cut-off function equal to $1$ near $\varGamma$ and to $0$ near $\overline B$, and by its complement, splits $\zeta$ into a weak solution of a Neumann problem \fergy{for $-\Delta+1$} on $\varOmega_B$ with right-hand side in $L^2(\varOmega_B)$ and boundary datum equal to $h-\ii\beta\zeta|_\varGamma\in H^{1/2}(\varGamma)$ on $\varGamma$ and to $0$ on $\varSigma$, and a weak solution in $H^1_0(\varOmega_B)$ of a Dirichlet problem \fergy{for $-\Delta+1$} with right-hand side in $L^2(\varOmega_B)$; both right-hand sides are bounded in $L^2(\varOmega_B)$ by $C(\|G\|+\|\zeta\|_{H^1})$, and $\|\zeta|_\varGamma\|_{H^{1/2}(\varGamma)}\le\|\zeta\|_{H^1}$.
\fergy{On a bounded open set with $C^{1,1}$ boundary, such as $\varOmega_B$, these weak solutions are unique \cite[Thms.~2.2.1.2 and~2.2.1.3, p.~86]{Grisvard1985}, and the maps $w\mapsto\bigl(-\Delta w+w,\,w|_{\partial\varOmega_B}\bigr)$ and $w\mapsto\bigl(-\Delta w+w,\,\partial_\nu w|_{\partial\varOmega_B}\bigr)$ are isomorphisms from $H^2(\varOmega_B)$ onto $L^2(\varOmega_B)\times H^{3/2}(\partial\varOmega_B)$ and onto $L^2(\varOmega_B)\times H^{1/2}(\partial\varOmega_B)$, respectively \cite[Thm.~2.2.2.3 and Cors.~2.2.2.4 and~2.2.2.6, pp.~90--92]{Grisvard1985}; these results are stated for real-valued functions \cite[p.~84]{Grisvard1985} and are applied to the real and imaginary parts.}
This gives $\zeta\in H^2(\varOmega_B)$, the stated estimate, the boundedness of $\mathcal R$, and $-\Delta\zeta=G$ a.e.\ in $\varOmega_B$.
Finally, Green's formula and \eqref{eq:elliptic-weak-Robin} give $\int_\varGamma(\partial_n\zeta+\ii\beta\zeta-h)\,\overline\phi\,ds=0$ for all $\phi\in V_B$; since the traces on $\varGamma$ of functions in $V_B$ are dense in $L^2(\varGamma)$, $\partial_n\zeta+\ii\beta\zeta=h$ in $L^2(\varGamma)$, and hence in $H^{1/2}(\varGamma)$.
\end{proof}

\begin{proof}[Proof of Theorem~\ref{thm:space}]
The argument is standard; cf.\ the proof of \cite[Thm.~10.7, pp.~336--338]{brezis2010functional}, where the $H^2$-regularity in space of the solution of the wave equation is likewise obtained from elliptic regularity \cite[Thm.~9.25, p.~298]{brezis2010functional}. We therefore only outline it.

Let $0\le j\le m-1$, $u_j\coloneqq\partial_t^ju_B$ and $q_j\coloneqq\partial_t^j(g+\ii\beta f)$.
By Theorem~\ref{thm:ccbm}, $u_j\in C([0,T];V_B)$ is the energy solution with datum $q_j$, and $\partial_tu_j=u_{j+1}\in H^1(0,T;L^2(\varOmega_B))$; by Assumption~\ref{ass:datam} and Proposition~\ref{prop:forward}(c), $q_j\in H^{m-1-j}(0,T;H^{1/2}(\varGamma))$.
Taking $\theta\in C_c^\infty(\interval)$ in \eqref{eq:weak} and integrating by parts in $t$ shows that, for a.e. $t$ (with an exceptional null set independent of $\phi$, since $V_B$ is separable), $u_j(t)$ solves \eqref{eq:elliptic-weak-Robin} with $G=-\partial_tu_{j+1}(t)$ and $h=q_j(t)$, that is, $u_j(t)=\mathcal R\bigl(-\partial_tu_{j+1}(t),q_j(t)\bigr)$.
If $j\le m-2$, then $\partial_tu_{j+1}=u_{j+2}\in C([0,T];L^2(\varOmega_B))$ and $q_j\in H^1(0,T;H^{1/2}(\varGamma))\subset C([0,T];H^{1/2}(\varGamma))$, so the boundedness of $\mathcal R$ (Lemma~\ref{lem:elliptic}) gives $u_j\in C([0,T];H^2(\varOmega_B))$; if $j=m-1$, the same argument with square-integrable data gives $u_{m-1}\in L^2(0,T;H^2(\varOmega_B))$.
The bound then follows from the boundedness of $\mathcal R$, Theorem~\ref{thm:ccbm}(c) and Proposition~\ref{prop:forward}(c); its constant does not depend on $\Bstar$, because $\Bstar$ enters only through $f$, whose norms are bounded independently of $\Bstar$.

Finally, Lemma~\ref{lem:elliptic} with $j=0$ gives the equation and the Robin condition (the equation for every $t$ if $m\ge2$, by the continuity in time just established), and $u_B=0$ on $\varSigma$ because $u_B(t)\in V_B$.
\end{proof}

\begin{proof}[Proof of Corollary~\ref{cor:ccbm-reg}]
In light of Remark~\ref{rem:assumption_implies_assumption} and Theorem~\ref{thm:space} with $m=3$, we have $\partial_t^ju_B\in C([0,T];H^2(\varOmega_B))$ for $j=0,1$ and $\partial_t^2u_B\in L^2(0,T;H^2(\varOmega_B))$; hence $u_B\in H^2(0,T;H^2(\varOmega_B))$.
Theorem~\ref{thm:space} also gives the equations, the first one for every $t$ because $m\ge2$.
Since $g=0$ on $(0,t_0)$, Theorem~\ref{thm:ccbm}(d) gives $u_B=0$ on $(0,t_0)$, hence for $t\le t_0$ by continuity.
Finally, since $H^2(\varOmega_B)\hookrightarrow C(\overline{\varOmega_B})$ in 2D, evaluation at $z\in\overline{\varOmega_B}$ is a bounded linear functional on $H^2(\varOmega_B)$ and commutes with $\partial_t$.
Hence $u_B(z,\cdot)\in H^2(\interval)\subset C^1([0,T])$, which gives the last assertion.
\end{proof}

\bibliographystyle{alphaurl}
\bibliography{references}
\end{document}